\documentclass[11pt,reqno]{amsart}
\usepackage[T1]{fontenc}
\usepackage{mathtools,amssymb}
\usepackage{newtxtext,newtxmath}
\usepackage{microtype,booktabs,needspace}
\usepackage[shortlabels]{enumitem}
\usepackage{tikz-cd}
\usepackage[letterpaper,textwidth=6.04in,textheight=8.82in,centering,headsep=16pt]{geometry}
\usepackage[unicode,hidelinks,bookmarksnumbered]{hyperref}
\usepackage{bookmark}
\ifdefined\pdfglyphtounicode
  \pdfglyphtounicode{parenleftbig}{0028}
  \pdfglyphtounicode{parenrightbig}{0029}
  \pdfglyphtounicode{parenleftBig}{0028}
  \pdfglyphtounicode{parenrightBig}{0029}
  \pdfglyphtounicode{parenleftbigg}{0028}
  \pdfglyphtounicode{parenrightbigg}{0029}
  \pdfglyphtounicode{ceilingleftbigg}{2308}
  \pdfglyphtounicode{ceilingrightbigg}{2309}
  \pdfglyphtounicode{braceleftBigg}{007B}
  \pdfglyphtounicode{hatwide}{0302}
  \pdfglyphtounicode{tildewide}{0303}
  \pdfglyphtounicode{summationtext}{2211}
  \pdfglyphtounicode{producttext}{220F}
  \pdfglyphtounicode{barex}{007C}
  \pdfglyphtounicode{parenleftBigg}{0028}
  \pdfglyphtounicode{parenrightBigg}{0029}
  \pdfglyphtounicode{circleplustext}{2A01}
  \pdfglyphtounicode{circleplustext.1}{2A01}
  \pdfglyphtounicode{circleplusdisplay}{2A01}
  \pdfglyphtounicode{circleplusdisplay.1}{2A01}
  \pdfglyphtounicode{productdisplay}{220F}
  \pdfglyphtounicode{productdisplay.1}{220F}
  \pdfglyphtounicode{coproducttext}{2210}
  \pdfglyphtounicode{coproducttext.1}{2210}
  \pdfglyphtounicode{coproductdisplay}{2210}
  \pdfglyphtounicode{coproductdisplay.1}{2210}
  \pdfglyphtounicode{uniontext}{22C3}
  \pdfglyphtounicode{uniontext.1}{22C3}
  \pdfglyphtounicode{uniondisplay}{22C3}
  \pdfglyphtounicode{uniondisplay.1}{22C3}
  \pdfglyphtounicode{intersectiontext}{22C2}
  \pdfglyphtounicode{intersectiontext.1}{22C2}
  \pdfglyphtounicode{intersectiondisplay}{22C2}
  \pdfglyphtounicode{intersectiondisplay.1}{22C2}
  \pdfglyphtounicode{logicalanddisplay}{22C0}
  \pdfglyphtounicode{logicalanddisplay.1}{22C0}
  \pdfglyphtounicode{logicalandtext}{22C0}
  \pdfglyphtounicode{logicalandtext.1}{22C0}
\fi
\hypersetup{
  pdftitle={Belyi maps with bounded ramification and universal curves},
  pdfauthor={Federico Buonerba},
  pdfsubject={Bounded ramification and arithmetic transfer through universal curves},
  pdfkeywords={Belyi maps, universal curves, modular curves, Hurwitz curves, Galois representations}}
\newtheorem{main}{Theorem}

\newtheorem{thm}{Theorem}[section]
\newtheorem{prop}[thm]{Proposition}
\newtheorem{lem}[thm]{Lemma}
\newtheorem{cor}[thm]{Corollary}
\theoremstyle{definition}
\newtheorem{question}{Question}
\numberwithin{equation}{section}
\newcommand{\Q}{\mathbb Q}
\newcommand{\Z}{\mathbb Z}
\newcommand{\F}{\mathbb F}
\newcommand{\Pone}{\mathbb P^1}
\newcommand{\qb}{\overline{\mathbb Q}}
\newcommand{\B}{\mathcal B}
\newcommand{\OO}{\mathcal O}
\newcommand{\hh}{\widehat h}
\newcommand{\xto}[1]{\xrightarrow{\ #1\ }}
\newcommand{\xfrom}[1]{\xleftarrow{\ #1\ }}
\newcommand{\thref}[1]{Theorem~\ref{#1}}
\newcommand{\secref}[1]{\S\ref{#1}}
\newcommand{\secsref}[2]{\S\S\ref{#1}--\ref{#2}}
\newcommand{\partref}[1]{Part~\ref{#1}}
\DeclareMathOperator{\Tr}{Tr}
\DeclareMathOperator{\divisor}{div}
\DeclareMathOperator{\Hom}{Hom}

\DeclareMathOperator{\Pic}{Pic}
\DeclareMathOperator{\Br}{Br}
\DeclareMathOperator{\Gal}{Gal}
\DeclareMathOperator{\Jac}{Jac}
\DeclareMathOperator{\lcm}{lcm}
\DeclareMathOperator{\PSL}{PSL}
\DeclareMathOperator{\SO}{SO}
\DeclareMathOperator{\Sha}{Sha}
\DeclareMathOperator{\Res}{Res}
\DeclareMathOperator{\Ind}{Ind}
\setlist[enumerate]{label=\textup{(\roman*)},leftmargin=2em,itemsep=2pt,topsep=4pt}
\renewcommand{\arraystretch}{1.10}
\makeatletter
\renewcommand\part{\@startsection{part}{0}{\z@}%
  {1.4\linespacing\@plus.3\linespacing}{.65\linespacing}%
  {\normalfont\large\bfseries\centering\def\@secnumfont{\bfseries}}}
\makeatother
\begin{document}
\title[Bounded ramification and universal curves]{Belyi maps with bounded ramification\\ and universal curves}
\author{Federico Buonerba}
\renewcommand{\emailaddrname}{{\itshape Email addresses}}
\email{\href{mailto:federico.buonerba@gmail.com}{federico.buonerba@gmail.com},
  \href{mailto:fb831@nyu.edu}{fb831@nyu.edu}}
\dedicatory{To Fedor Bogomolov on his 80th birthday}
\date{}
\subjclass[2020]{Primary 14H30, 14H25. Secondary 11G18, 11G32, 14F20, 14G05, 14H40}
\keywords{Belyi maps, universal curves, modular curves, Hurwitz curves, Galois representations}

\begin{abstract}
We prove that every smooth projective connected curve over \(\qb\)
admits a Belyi map with ramification indices in \(\{1,2,3,4,6\}\),
answering a question of Bogomolov and Tschinkel. For a curve
defined over a number field \(K\), we construct a Belyi map
over \(K\) with index three above \(0\) and \(1\) and indices in
\(\{1,2,3,4,12\}\) above \(\infty\). In either construction we
may send a prescribed finite set of closed points to \(\infty\)
with arbitrary ramification indices, retaining the bounds
elsewhere. We may also restrict the composition factors of the
arithmetic and geometric monodromy groups and their sheet
stabilizers to \(\Z/2\Z\), \(\Z/3\Z\) and \(A_n\) for \(n\ge5\).

Bogomolov and Tschinkel asked whether there exists a curve
\(S/\qb\) such that every curve over \(\qb\) is dominated by a
connected finite étale cover of \(S\). They conjectured that
\(C_6\colon b^2=z^6-1\) is such a universal curve. We prove
their conjecture and show that every curve of genus at
least two admitting a Galois map to the projective line is
universal.

We construct a tower of Hurwitz curves over \(\Q\). For every
abelian variety over a number field, the Jacobians of all
sufficiently high levels contain it as an isogeny factor over
that field. Every number field \(F\) is the field of moduli
of a Hurwitz curve with a pointed model over \(F\). For every
smooth projective variety \(X\) over a number field and every
prime \(\ell\), the étale cohomology
\(H^*_{\mathrm{\acute et}}(X_{\qb},\Q_\ell)\) embeds
Galois-equivariantly, before semisimplification, in the space
of representative class functions on the profinite \((2,3,7)\)
triangle group. We also give applications to modular symbols,
the Tate and Hodge conjectures, \(p\)-curvature and Galois
semisimplicity.
\end{abstract}

\maketitle

\section*{Introduction}

Consider a correspondence between curves
\[
             S\xfrom{p}B\xto{q}X
             \qquad(p\text{ finite étale},\ q\text{ finite surjective}).
\]
Bogomolov and Tschinkel \cite[\S1]{BT1}, \cite{BT2} proposed
using such correspondences to transfer arithmetic information
between curves. Suppose the maps are defined over a number field
\(K\). By Chevalley--Weil, a single finite extension \(L/K\)
suffices to make every point of \(p^{-1}(S(K))\) rational.
Since \(q\) has finite fibers, finiteness of \(X(L)\) implies
finiteness of \(S(K)\). One can also transfer local systems
from \(X\) to \(S\). If \(\mathcal E\) is a local system on
\(X\), pulling \(p_*q^*\mathcal E\) back to \(B\) recovers
\(q^*\mathcal E\) as a direct summand.

Call \(S/\qb\) \emph{universal} if for every \(X/\qb\) such a
diagram exists with \(B\) connected. Bogomolov and Tschinkel
asked whether a universal curve exists and whether the ramification
indices in Belyi's theorem \cite{Bel} admit a uniform bound
\cite[Questions~1.3--1.4]{BT1}. Such a bound would give a universal
curve \cite[Remark~1.6]{BT1}. For a bound \(M\) set
\(d=\lcm(1,\ldots,M)\). The map \(x^d\) on the Fermat curve
\(x^d+y^d=1\) has index \(d\) at every point above \(0,1,\infty\).
Pull back the Belyi map of \(X\) along this map and normalize.
The projection to the Fermat curve is étale, since for \(b\mid d\)
each branch of \(u^d=v^b\) projects isomorphically to the
\(u\)-disk.

\subsection*{Bounded ramification}
\partref{part:belyi} (\secsref{sec:four}{sec:mono}) gives bounds of
six over \(\qb\) and twelve over the original number field
(Theorems~\ref{th:six} and~\ref{th:twelve}). Prescribing simple
poles lets us lift marked points over their residue fields.

Indices multiply under composition. Once the branch values are
rational, we distinguish four marks on the line. Multiplication
by an even integer on the elliptic double cover branched at
them induces a map of the line identifying all four without
ramification there. On a cyclic quartic cover, a linear combination
of two maps to one elliptic curve ramifies precisely over a chosen
fifth mark. A height comparison excludes further ramification at
the other marks on passage to the quotient. The last step uses a
cyclic sextic cover in \thref{th:six} and a trace on a cyclic cubic
cover in \thref{th:twelve}. We may also restrict the composition
factors of the monodromy groups and their sheet stabilizers (\thref{th:mono}).

\subsection*{Universal curves}
\partref{part:univ} (\secsref{sec:universal}{sec:modular}) proves
Bogomolov and Tschinkel's conjecture \cite[Conjecture~1.1]{BT2}
on \(C_6\). For every curve \(X\) over a number field \(K\), \thref{th:univ}
gives a geometrically connected finite étale cover of \(C_6\)
with a degree-\(24\) map to \(X\), both over \(K\). Replacing \(C_6\) by the
genus-four curve \(U\) of \secref{sec:universal} gives a geometrically
cyclic map of degree \(12\). The multiplicity criterion of \thref{th:weights}
applies to every curve of genus at least two with a Galois pencil,
including \(X(N)\) for \(N\ge7\).

\subsection*{Arithmetic transfer}
\partref{part:corollaries} (\secsref{sec:pi}{sec:sigma}) begins with
surjections of étale fundamental groups respecting sections at marked
points and quotients of Jacobians with connected kernel. We construct étale
covers of \(U/\Q\) with any prescribed number of rational points,
all in one cusp fiber. Even in the absence of rational points,
divisor classes over \(\Q\) supported on that fiber can generate
a group of arbitrarily large rank (\secref{sec:cusp}).
In \secref{sec:periods} we express each integral of a nonzero regular
differential over \(\qb\) between algebraic points as \(2\pi i\)
times one modular symbol of a form with unbounded denominators.

In \secref{sec:tower} we construct a tower over \(\Q\) for each
signature \((2,3,N)\), \(N\ge7\). For every abelian variety \(A\) over
a number field \(F\) and every \(r\ge1\), \(A^r\) is an \(F\)-isogeny factor
of the Jacobians of all sufficiently high levels over \(F\) (\thref{th:tower}).
This gives tests for finiteness of Tate--Shafarevich groups and
the Tate and Hodge conjectures for abelian varieties
(\secsref{sec:tower}{sec:cycles}). For \(N=7\) the levels are Hurwitz
curves. Given finitely many number fields, we realize them as the
exact fields of moduli of Hurwitz curves of a common genus, for
infinitely many genera (\thref{th:fields}).

A second Hurwitz tower (\secref{sec:klein}) dominates every curve
over \(\qb\) by maps inducing surjections on geometric pro-\(\ell\) fundamental
groups simultaneously for all \(\ell\ge5\). The Grothendieck--Katz
\(p\)-curvature conjecture and Galois semisimplicity each reduce to
a test on \(C_6/\Q\) (\secsref{sec:gk}{sec:ss}). \thref{th:class}
embeds smooth projective cohomology in class functions on the
geometric fundamental group of any geometrically universal curve
or on a fixed profinite triangle group. For triangle groups and certain curves,
\thref{th:sigma} gives characteristic quotients with faithful
outer Galois action. The embedding survives precisely at the primes
in a prescribed set containing two and three.

\partref{part:problems} asks about the optimal bound, universal
sources, common targets and rational points.

\smallskip
\noindent\textit{Conventions.}
Fix \(\qb\subset\mathbb C\). Unless otherwise stated, curves are
smooth, projective and geometrically connected. Affine equations denote smooth
projective models. Geometric universality means universality over
\(\qb\). A cover is a finite surjective morphism. A pencil \(f\)
is a cover of \(\Pone\), Belyi if its branch set \(\Br(f)\) lies in
\(\B=\{0,1,\infty\}\). Ramification indices \(e_P(f)\) and fiber
sizes are geometric.

\bookmarksetup{startatroot}
\section*{Use of artificial intelligence}
I asked OpenAI's GPT-6.3 Astra whether every curve over \(\qb\)
admits a Belyi map with ramification indices at most six. In a series
of conversations, the model proposed the constructions and proofs of
Theorems~\ref{th:six} and~\ref{th:twelve} and developed many
of the applications. It drafted the manuscript
and wrote code for symbolic and combinatorial checks. I reviewed the
arguments in several rounds and used separate AI agents to look for
gaps in the proofs and ambiguities in the exposition.

\clearpage
\part{Belyi maps with bounded ramification}\label{part:belyi}

Fix an effective divisor \(\mathfrak d=\sum_{P\in D}d_P P\)
on \(X\) with geometric support \(D\), possibly empty. In both
theorems we prescribe a pole of order \(d_P\) at each \(P\in D\)
and allow other poles. Over \(K\), orders specified at conjugate
points must agree. We include the full Galois orbits in \(D\).

\bookmark[dest=main.1,level=1]{Theorem A. Local indices at most six}
\begin{main}\label{th:six}
Every curve \(X/\qb\) admits a Belyi map \(f\colon X\to\Pone\)
with the prescribed poles, all zeros of order three, and
\[
               e_P(f)\in\{1,2,3,4,6\}\qquad(P\notin D).
\]
If \(X\) and \(\mathfrak d\) are defined over a number field \(K\),
one may define \(f\) over an extension of \(K\) of degree at most six.
\end{main}

\bookmark[dest=main.2,level=1]{Theorem B. Construction over a number field}
\begin{main}\label{th:twelve}
Let \(X\) and \(\mathfrak d\) be defined over a number field \(K\).
There is a Belyi map \(f\colon X\to\Pone\) over \(K\) with the
prescribed poles such that
\[
 \begin{aligned}
 e_P(f)&=3 &&\text{if } f(P)\in\{0,1\},\\
 e_P(f)&\in\{1,2,3,4,12\} &&\text{if } f(P)=\infty,\ P\notin D.
 \end{aligned}
\]
\end{main}

With \(D=\varnothing\) the optimal universal bound lies between four
and six. Indeed, for a degree-\(n\) Belyi map, Riemann--Hurwitz gives
\(2g(X)-2=n-\#f^{-1}(\B)\). If all indices are at most three, each
of the three fibers contains at least \(n/3\) points, so \(g(X)\le1\).
Bogomolov and Tschinkel \cite[Example~3.1]{BT1} obtained six for
simply ramified pencils whose branch values are images of torsion
points under a fixed elliptic quotient of degree three. Scherr and
Zieve \cite[Theorem~1.1]{SZ} constructed Belyi maps ramified at
each point of one finite set and taking a second set outside
\(\B\), provided no point of one is conjugate to a point of the other.

\section{Reduction to four rational values}\label{sec:four}

\begin{prop}\label{prop:four}
For \(X,\mathfrak d\) as in \thref{th:twelve}, there is a pencil
\(F\) over \(K\) with \(\Br(F)\) contained in a four-element set
\(A\subset\Pone(\Q)\). One may require \(F(D)\subseteq\{a\}\)
for some \(a\in A\) and
\[
 e_P(F)=d_P\quad(P\in D),\qquad e_P(F)\mid4\quad(P\notin D).
\]
\end{prop}

\subsection{The initial pencil}\label{sub:pencil}
Choose \(Z=Z_0+\mathfrak d\) of arbitrarily large degree
\(n\ge2g(X)+3\), where \(Z_0\) is a general hyperplane section
over \(K\) in a sufficiently ample embedding. Then \(Z_0\)
is reduced and disjoint from \(D\). Let \(s_0\) cut out \(Z\)
in \(\mathcal O_X(Z)\). For general \(s_1\) over \(K\) the pencil
\(j=s_0/s_1\) has zero divisor \(Z\). Outside this fiber every
branch fiber has exactly one ramified point, of index two.

Indeed, \(s_1\) is nonzero on the support of \(Z\). The other
fibers are cut out by \(s_1+c s_0\), including the pole fiber
at \(c=0\). By Riemann--Roch the line bundle separates subschemes
of length four. For fixed points and fixed \(c\), a triple
zero imposes three conditions on \(s_1\), and two distinct double
zeros impose four. The points together with \(c\) vary in dimensions
two and three, respectively. Both bad loci therefore have positive
codimension. In particular, \(j\) is simply branched if
\(\mathfrak d\) is reduced.

\subsection{Rational branch values}\label{sub:rational}
We use a variant of \cite[Theorem~4.4]{BT2} and
\cite[Theorem~19]{BQ}. We require rational critical values and
allow the critical points themselves to be nonrational.

\begin{lem}\label{lem:rational}
For every finite \(T\subset\Pone(\qb)\) there is a nonconstant
\(\varphi\in\Q(z)\) unramified on \(T\), with all indices at most
two and \(\varphi(T)\cup\Br(\varphi)\subset\Pone(\Q)\).
\end{lem}

\begin{proof}
Adjoin all Galois conjugates to \(T\) and induct on the number
of nonrational elements. If there are none, take the identity.
Otherwise choose a nonrational orbit with monic polynomial \(P\)
of degree \(d\). For \(\deg G<d\) put \(u=G/P\). Its derivative
has numerator \(W_G=G'P-GP'\).

The homogenized forms \(W_G\) span a \(d\)-dimensional subspace
of \(H^0(\Pone,\mathcal O(2d-2))\). Partial fractions give the
basis \((P/(z-\alpha))^2\) over \(\qb\), indexed by the roots
\(\alpha\) of \(P\). Thus the forms have no common zero, and
a general member has \(2d-2\) simple zeros outside
\(T\cup\{\infty\}\) by Bertini.

We may choose \(G\in\Q[z]\) so that at least \(d-1\) of these
zeros are rational. Indeed, evaluation at all the zeros of a
general \(W_G\) has kernel spanned by \(W_G\), since every
nonzero form in the kernel has the same zero divisor. Some
\(d-1\) evaluations are therefore independent. On the open set
of tuples giving independent evaluations, maximal minors give
the common kernel line. Requiring that its generator have simple
zeros outside \(T\cup\{\infty\}\) defines a nonempty open subset
of \(\mathbb A^{d-1}\) over \(\Q\). Choose a rational tuple there.

Nonvanishing of \(W_G\) at the roots of \(P\) and at infinity
gives \(\gcd(G,P)=1\) and \(\deg G=d-1\). Thus \(u\) has simple
poles, is unramified on \(T\), and has index two at each ramified
point. Replacing \(T\) by \(u(T)\cup\Br(u)\) removes the \(d\)
conjugates and adds at most \(d-1\) nonrational values. Each
subsequent map is unramified at all previous branch values, so
the indices stay at most two.
\end{proof}

\subsection{Four distinguished values}\label{sub:protect}
Apply Lemma~\ref{lem:rational} to \(\Br(j)\cup\{0\}\) and put
\(F=\varphi\circ j\). Choose a finite set \(S\subset\Pone(\Q)\)
containing \(\Br(F)\) and \(\varphi(0)\), with at least four elements.
At each step we keep all branch values in \(S\) and distinguish
four marks \(A\subseteq S\) containing the common image of \(D\)
when \(D\ne\varnothing\). Call the points of \(S\setminus A\)
the extra marks. We maintain
\begin{equation}\label{eq:invariant}
 e_P(F)=d_P\ (P\in D),\quad e_P(F)\mid4\ (P\notin D),\quad
 e_P(F)\le2\ (F(P)\notin A).
\end{equation}
Initially all indices off \(D\) are at most two.

Let \(\pi:E_A\to\Pone\) be the double cover branched at \(A\),
with origin \(O\) over \(a\in A\). Then \(\pi\) is the quotient
by negation and \(\pi(E_A[2])=A\). Multiplication by \(N\) induces
a map \(L_N\) of degree \(N^2\) on the line. Both \(\pi\) and
\(L_N\) may be defined over any field over which the four marks
are rational.

\begin{lem}\label{lem:move}
Let \(N>0\) be even and \(g\) a rational function unramified at
\(a\). Then \(g\circ L_N\) maps \(A\) to \(g(a)\) with index one
at each mark. Its branch values lie in \(g(A)\cup\Br(g)\).
For \(z\notin A\) and \(v=L_N(z)\) its index is \(2e_v(g)\)
if \(v\in A\), and \(e_v(g)\) otherwise. For \(N=2\) we have
\(L_2^{-1}(a)=A\).
\end{lem}

\begin{proof}
Since \([N]\) is étale, the square gives
\begin{equation}\label{eq:lattes}
\begin{tikzcd}[column sep=3em,row sep=1.4em]
 E_A\arrow[r,"{[N]}"]\arrow[d,"\pi"'] & E_A\arrow[d,"\pi"]\\
 \Pone\arrow[r,"L_N"'] & \Pone\arrow[r,"g"'] & \Pone
\end{tikzcd}
\qquad e_{\pi(R)}(L_N)=\frac{e_{[N]R}(\pi)}{e_R(\pi)}.
\end{equation}
Now \([N]\) kills \(E_A[2]\), so \(L_N\) carries \(A\) to \(a\)
without ramification. For \(N=2\) these four points exhaust the
fiber by degree. The other assertions follow from the formula.
\end{proof}

\subsection{A calculation on cyclic covers}\label{sub:cyclic}
In the three constructions below we use a cover
\(\pi_d:\mathcal V_d\to\Pone\) with equation \(w^d=R(z)\), where
\(R\) is squarefree of degree \(h>0\). A simple zero gives
geometric irreducibility by Eisenstein. Fix a primitive
\(d\)-th root of unity \(\zeta_d\). Let \(H:\mathcal V_d\to E\)
be a nonconstant map to an elliptic curve, equivariant for
\(w\mapsto\zeta_d w\) and an automorphism of \(E\) of order \(d\)
with quotient \(\rho_d:E\to\Pone\). We obtain
\begin{equation}\label{eq:quotient}
\begin{tikzcd}[column sep=3em,row sep=1.4em]
 \mathcal V_d \arrow[r,"H"] \arrow[d,"\pi_d"'] & E \arrow[d,"\rho_d"]\\
 \Pone_z\arrow[r,"G"'] & \Pone
\end{tikzcd}
\qquad
 e_{\pi_d(P)}(G)=\frac{e_P(H)e_{H(P)}(\rho_d)}{e_P(\pi_d)} .
\end{equation}
If \(H\) and \(\rho_d\) are defined over the ground field,
so is \(G\). Indeed, in the expansion of \(\rho_d\circ H\) in
\(1,w,\ldots,w^{d-1}\), invariance kills all terms involving \(w\),
even if \(\zeta_d\) lies in an extension. At a point fixed
by the full deck group both quotient indices are \(d\) and cancel.

For a nonzero invariant differential \(\omega\) on \(E\), we use
\begin{equation}\label{eq:ram}
 H^*\omega=L(z)\frac{dz}{w^{d-1}}
 \quad\Longrightarrow\quad
 \operatorname{Ram}(H)=\pi_d^*\bigl(\divisor L+j[\infty]\bigr)
\end{equation}
for \((d,h,j)=(4,3,1),(6,3,1),(3,5,2)\).
Indeed \(dz/w^{d-1}\) is regular and nonvanishing over the affine
line, since \(w\) is a parameter at each root of \(R\). Above
infinity \(z,w\) have pole orders \(d/e,h/e\), where \(e=\gcd(d,h)\).
The differential thus has order \(((d-1)h-d-e)/e=jd/e\).

\subsection{Removing a fifth mark}\label{sub:quartic}
Write \(A_x=\B\cup\{x\}\). If \(\#S>4\), choose a rational
coordinate in which \(A=A_r\) with \(0<r<1\). Set
\[
        s=\frac{1-r^2}{1+r^2},\qquad
        g(x)=\left(\frac{1-x^2}{1+x^2}\right)^2.
\]
The fibers of \(g\) over \(0,1,\infty\) are
\(\{\pm1\},\{0,\infty\},\{\pm i\}\), respectively, all of index
two. These account for all ramification, and \(g(r)=s^2\).

\emph{Moving the extra marks.}
Take the origin of \(E_A\) over \(r\). Let \(N\) run through the
even multiples of an integer annihilating every torsion lift of
a mark in \(S\). Put
\[
 F_1=g\circ L_N\circ F,\qquad A_1=A_{s^2},\qquad
 T_N=(g\circ L_N)(S)\setminus A_1 .
\]
By Lemma~\ref{lem:move}, \(g\circ L_N\) sends the four
distinguished marks to \(s^2\) with index one and the extra
marks with torsion lifts to \(s^2\) with index two. For a nontorsion lift \(R\), the
multiples \([N]R\) are distinct. Since \(g\circ\pi\) is finite, their images
eventually avoid any fixed finite set. In particular, for all
large \(N\) the remaining extra marks map to \(T_N\) with index
one and \(T_N\) avoids \(\pm s\). By Lemma~\ref{lem:move} all
branch values of \(g\circ L_N\) lie in \(A_1\) and all indices
divide four. Thus \(F_1\) satisfies \eqref{eq:invariant} with
distinguished marks \(A_1\) and extra marks \(T_N\).

\emph{Two maps to one elliptic curve.}
On \(\mathcal V_4:w^4=z(z-1)(z-s^2)\) put
\(U=w^2/z\) and \(V_\pm=w(z\pm s)/z\). Then
\[
 V_\pm^2=U^3+(1\pm s)^2U,\qquad
 \frac{dU}{V_\pm}=(z\mp s)\frac{dz}{2w^3}.
\]
Since \(1-s=r^2(1+s)\), both \(P=(U,V_+)\) and
\(Q=(U/r^2,V_-/r^3)\) map to \(E_4:Y^2=X^3+(1+s)^2X\).
For \(\mu\in T_N\) choose nonzero integers \(m,n\) with
\[
 \frac mn=r\frac{\mu+s}{\mu-s},\qquad
 H_\mu(R)=[m]P(R)-[n]Q(R)\quad (R\in\mathcal V_4).
\]
The difference is taken in the group law of \(E_4\) with origin
at infinity. Since
\[
 H_\mu^*(dX/Y)=\bigl(m(z-s)-nr(z+s)\bigr)\frac{dz}{2w^3}
              =(m-nr)(z-\mu)\frac{dz}{2w^3},
\]
formula \eqref{eq:ram} gives index two at the four points over
\(\mu\) and no other ramification.

The automorphism \(w\mapsto iw\) acts on both maps by
\((X,Y)\mapsto(-X,iY)\). The quotient \(\rho_4=-X^2/(1+s)^2\)
has indices \(4,2,4\) over \(0,1,\infty\), with
\(\rho_4^{-1}(\B)=E_4[2]\). By \eqref{eq:quotient}, \(H_\mu\)
induces \(G_\mu\in\Q(z)\) mapping \(A_1\) into \(\B\) without
ramification there.

\begin{proof}[Proof of Proposition~\ref{prop:four}]
If \(\#S=4\), the pencil \(F\) already suffices. Otherwise
we claim that for all sufficiently large \(N\) as above
\begin{equation}\label{eq:avoid}
                  G_\mu(z)\notin\B\qquad(z,\mu\in T_N).
\end{equation}
In fact only finitely many rational \(z\notin A_1\) have a
lift \(R=(z,w)\) on \(\mathcal V_4\) for which
\([m]P(R)-[n]Q(R)\) is torsion for some nonzero integers
\(m,n\). Write \(P_R=P(R)\), \(Q_R=Q(R)\). Since
\(X(Q_R)=X(P_R)/r^2\), the canonical height comparison
\cite[Theorem~VIII.9.3]{Sil} gives
\(\lvert\hh(P_R)-\hh(Q_R)\rvert=O(1)\) uniformly in \(R\).
Under such a relation \(Q_R=(m/n)P_R\) in
\(E_4(\qb)\otimes\Q\). With \(\varepsilon=\operatorname{sgn}(mn)\)
we obtain
\[
  \hh(P_R-\varepsilon Q_R)
     =\bigl(\sqrt{\hh(P_R)}-\sqrt{\hh(Q_R)}\bigr)^2
     \le\lvert\hh(P_R)-\hh(Q_R)\rvert .
\]
The difference is defined over \(\Q(w)\), of degree at most four.
Northcott's theorem leaves only finitely many possible differences.
Both maps \(P\pm Q\) are nonconstant by their differentials,
so there are only finitely many such \(z\). For all large \(N\)
the set \(T_N\) avoids them. Since \(\rho_4^{-1}(\B)=E_4[2]\),
this proves \eqref{eq:avoid}, including the case \(z=\mu\).

If \(T_N\) is empty, \(F_1\) suffices. Otherwise choose
\(\mu\in T_N\). By \eqref{eq:quotient} and
\eqref{eq:avoid}, \(G_\mu\) has index two at \(\mu\) and one at
every other extra mark. Away from \(A_1\cup T_N\) its ramification
comes only from \(\rho_4\), hence maps into \(\B\) with indices
dividing four. Thus \(G_\mu\circ F_1\) satisfies
\eqref{eq:invariant} with
\[
 A'=\B\cup\{G_\mu(\mu)\},\qquad
 S'=A'\cup G_\mu(T_N\setminus\{\mu\}).
\]
Indeed, the indices above \(\mu\) are initially one or two
and become two or four. Since \(\#S'\le3+\#T_N\le\#S-1\),
the number of marks drops. Induction proves the proposition.
\end{proof}

\emph{A local alternative.}
The following \(5\)-adic argument avoids heights.
Take \(N=j!\) and \(z_0=s^2\). The lifts of \(S\) belong to
\(E_A(L)\) for a finite extension \(L/\Q_5\). This compact group
has arbitrarily small open subgroups, all of finite index, so
\([j!]R\to O\) for each lift. Since \(g(r)=z_0\), the extra marks in \(T_N\) approach
\(z_0\) in the \(5\)-adic norm.
When \(T_N\ne\varnothing\), choose \(\mu\in T_N\) minimizing
\(|\mu-z_0|_5\).

At \((z_0,0)\) on the quartic both \(P,Q\) equal \((0,0)\in E_4[2]\).
Thus \([2]P,[2]Q\) map a fixed small disk there into a subgroup
on which the elliptic logarithm with differential \(dX/Y\) converges
\cite[IV, \S\S5--6]{Sil}. Since \([2]P,[2]Q\) vanish at its center, their logarithms
are the primitives of the pulled-back differential with zero
constant term. The disk is independent of \(m,n\).
For \(z\in T_N\), a point \(R\) above \(z\) lies in the disk for
large \(j\), since \(w^4=z(z-1)(z-z_0)\to0\).
If \(G_\mu(z)\in\B\), applying the logarithm to
\([2]H_\mu(R)=O\) and dividing by \(2(m-nr)\) gives
\[
 0=\int_0^w(z-\mu)\eta,\qquad
 \mu-z_0=\frac{\int_0^w(z-z_0)\eta}{\int_0^w\eta},
 \qquad \eta=\frac{dz}{2w^3}.
\]
Here \(z\) in the integrals is the local function of \(w\).
For \(c=1/(z_0(z_0-1))\) we have \(z-z_0=cw^4+O(w^8)\) and
\(\eta=(2c+O(w^4))\,dw\). The ratio is therefore
\((z-z_0)(1+O(w^4))/5\). Hence
\(|\mu-z_0|_5=5|z-z_0|_5\), contrary to minimality.
This proves \eqref{eq:avoid} for the chosen \(\mu\), which suffices.

\emph{Effectivity.}
Enumerate sections and rational tuples satisfying the open
conditions above. At each step test successive even \(N\), retaining only
those for which \(F_1\) satisfies \eqref{eq:invariant}. Stop if \(T_N\) is empty,
or if \(T_N\) avoids \(\pm s\) and \(G_\mu(T_N)\cap\B=\varnothing\)
for some \(\mu\in T_N\). These are exact computations over number
fields. Either argument proves termination, and the local one
also permits restricting the search to \(N=j!\).

\section{The bound of six}\label{sec:six}

We arrange that the four marks are the abscissae of the origin
and three pairs of nonzero three-torsion points. Tripling and
translation then send them to one finite branch value of the
abscissa map. A sextic cover supplies simple poles at all three
finite branch values.

\subsection{Abscissae of points of order three}\label{sub:flex}
Let \(\zeta\) be a primitive cube root of unity. Put
\(k=\Q(\zeta)\), \(\OO=\Z[\zeta]\) and \(\delta=1+2\zeta\),
so \(\delta^2=-3\). Write \(\OO_{(2)}\) for the localization
at the prime \(2\OO\), with residue field \(\F_4\). For \(t^3\ne1\) set
\[
 C=4(t^3-1),\qquad D_t(z)=z^3+(3tz+C)^2,\qquad
 \mathcal E_t\colon y^2=D_t(z).
\]
The discriminant of \(z^3+(3tz+B)^2\) is \(27B^3(4t^3-B)\),
so \(\mathcal E_t\) is smooth. For \(\xi^3=1\) put
\(p_\xi=C/(\xi-t)=-4(t^2+\xi t+\xi^2)\). Then
\begin{equation}\label{eq:flex}
 D_t(z)=(z-p_\xi)^3+
        \delta^2\bigl((t+2\xi)z-(t+\xi)p_\xi\bigr)^2.
\end{equation}
Indeed, with \(p=p_\xi\) and \(C=(\xi-t)p\), the difference
of the two sides factors as
\[
        \bigl(p+4(t^2+\xi t+\xi^2)\bigr)(3z^2-3pz+p^2)=0.
\]
In each expression \(D_t=(z-p)^3+\ell^2\), the line \(y=\ell\)
meets the curve triply at \(z=p\). Thus the four abscissae of
nonzero three-torsion points are
\(0,p_1,p_\zeta,p_{\zeta^2}\). The coordinate \(t+C/z\) takes
these four values to \(\infty,1,\zeta,\zeta^2\) and takes \(O\)
to \(t\).

Every elliptic curve over \(\qb\) has this form. In a model
\(y^2=F(z)\) with \(F\) a monic cubic, translate the abscissa
of a point of order three to zero.
Its tangent \(y=3tz+B\) has triple contact, so the equation is
\(y^2=z^3+(3tz+B)^2\). Substituting \(z=\lambda^2z'\),
\(y=\lambda^3y'\) with \(\lambda^3=t^3-B/4\ne0\) gives \(\mathcal E_{t/\lambda}\).

\subsection{A sextic cover}\label{sub:sextic}
Let \(E_0:Y^2=X^3+1\). On \(Y^2=X^3+c\), \(c\ne0\), the action
of \(\OO\) given by \([\zeta](X,Y)=(\zeta X,Y)\) satisfies
\([u]^*\omega=u\omega\) for \(\omega=dX/Y\) and \(u\in\OO\).

\begin{lem}\label{lem:beta}
Suppose \(t\in k\) belongs to \(2\OO_{(2)}\), and let \(\Delta\)
be the roots of \(D_t\). There is a Belyi map \(\beta\in k(z)\)
with simple poles at \(\Delta\), \(\beta(\infty)=1\) and
\(e_\infty(\beta)=3\). Every index divides six and every zero
has order three.
\end{lem}

\begin{proof}
On \(\mathcal V_6:w^6=D_t(z)\) put \(\eta=-dz/w^5\).
Each expression \(D_t=(z-p)^3+\ell^2\) gives a map to \(E_0\)
with
\[
 P_{p,\ell}=\left(\frac{p-z}{w^2},\frac{\ell}{w^3}\right),\qquad
 P_{p,\ell}^*\omega=\left(\ell-\tfrac23(z-p)\ell'\right)\eta.
\]
Let \(P_0,P_1\) correspond to \((0,3tz+C)\) and
\((p_1,\delta((t+2)z-(t+1)p_1))\) from \eqref{eq:flex}.
Their coefficients of \(\eta\) are \(tz+C\) and
\(\delta((t+2)z+C)/3\), respectively. Thus the pointwise difference
\(Q=[-\delta]P_1-P_0\) satisfies \(Q^*\omega=2z\eta\).

At each point \(R\) above infinity the two abscissae have the
same limit and both ordinates tend to zero. Thus
\(P_0(R)=P_1(R)=T_R\in E_0[2]\setminus\{O\}\). Since
\(-\delta\equiv1\bmod 2\), we have \(Q(R)=O\).
To cancel the linear term while preserving every \(T_R\),
write \(t=2a/b\) with \(a\in\OO\) and \(b\) an odd integer.
To obtain an integer denominator, multiply numerator and
denominator by the conjugate of a denominator prime to two.
Set
\[
              H_6=[b]P_0-[a]Q,\qquad H_6^*\omega=bC\eta.
\]
Then \(H_6(R)=[b]T_R=T_R\) over infinity. By \eqref{eq:ram},
\(H_6\) has index three there and is unramified elsewhere.

For a primitive sixth root \(\epsilon\), the generator
\(w\mapsto\epsilon w\) acts on \(P_0,P_1,H_6\) by
\((X,Y)\mapsto(\epsilon^{-2}X,-Y)\). The quotient
\(\rho_6=-X^3\) has indices \(3,2,6\) over \(0,1,\infty\).
Let \(\beta\) be the induced map in \eqref{eq:quotient}.
Over \(\Delta\) both \(P_i\) equal \(O\), since their abscissae
have poles. Here the two quotient indices are six, so \(\beta\)
has simple poles. Over infinity both quotient indices are two,
giving \(\beta(\infty)=1\) with index three. Elsewhere only
\(\rho_6\) can ramify. In particular, all zeros are triple.
\end{proof}

\subsection{Choosing the four marks}\label{sub:parameter}
We now arrange that \(t\in 2\OO_{(2)}\) and that the four marks
are \(A_*=\{\infty,0,p_1,p_\zeta\}\) in the coordinate of
\(\mathcal E_t\). Start with Proposition~\ref{prop:four} and
normalize \(A\) to \(A_\lambda\) with \(d=v_2(\lambda)>0\).
Use inversion if the valuation is negative and \(1-\lambda\)
if it is zero.

For each successive function \(g\) in the list
\[
 z^2,\qquad B(z)=1-\bigl(1+(\zeta^2-1)z\bigr)^3,\qquad
 d\text{ copies of }h(z)=27z(1-z)^2/4,
\]
replace \(F\) by \(g\circ L_2\circ F\) and \(A_\alpha\) by
\(A_{g(\alpha)}\), using the origin above \(1\) for the first
duplication and above \(0\) thereafter. Each \(g\) is unramified
at the selected value, sends \(\B\) into \(\B\) and branches only
over \(\B\) with indices at most three. For \(h\) the finite
critical points are \(1,1/3\). By Lemma~\ref{lem:move}, the
indices above the old marks persist. Each new index is either
an index of \(g\) or twice one, hence belongs to \(\{1,2,3,4,6\}\).

In the local ring \(\OO_{(2)}\) the rational unit \(\lambda/2^d\)
reduces to \(1\). Hence
\[
 \frac{B(\lambda^2)}{4^d}\equiv3(1-\zeta^2)\equiv\zeta\bmod 2,
 \qquad h(4^e v)=4^{e-1}\cdot27v(1-4^ev)^2.
\]
Each application of \(h\) lowers \(e\ge1\) by one without changing
the residue of the unit \(v\). All intermediate fourth marks have
positive finite valuation, and the last one, \(\lambda'\), reduces
to \(\zeta\). In particular none lies in \(\B\). Thus
\(t=1+(\zeta-1)\lambda'\) belongs to \(2\OO_{(2)}\).
The coordinate \(t+C/z\) takes \(\infty,0,p_1,p_\zeta\) to
\(t,\infty,1,\zeta\). Therefore the change of coordinate
\(x\mapsto C/(1+(\zeta-1)x-t)\) sends \(A_{\lambda'}\) to \(A_*\).
The duplication \(L_2\) below comes from the double cover branched
at \(A_*\), distinct from the abscissa map of \(\mathcal E_t\).

\begin{proof}[Proof of \thref{th:six}]
Write \(F\) for the resulting pencil. On \(\mathcal E_t\) choose
\(T_2=(q_2,0)\) with \(q_2\in\Delta\). The étale map
\(R\mapsto[3]R+T_2\) commutes with negation. With \(\pi\) the
abscissa map and \(L_2\) for \(A_*\) with origin over infinity,
define \(f\) by the bottom row of
\[
\begin{tikzcd}[column sep=1.75em,row sep=1.5em]
 & &\mathcal E_t\arrow[r,"{[3]+T_2}"]\arrow[d,"\pi"']&
 \mathcal E_t\arrow[d,"\pi"]&\\
 X\arrow[r,"F"']&\Pone\arrow[r,"L_2"']&
 \Pone\arrow[r,"J"']&\Pone\arrow[r,"\beta"']&\Pone .
\end{tikzcd}
\]
Tripling kills all points above \(A_*\) by \secref{sub:flex}.
Thus \(J\) takes \(A_*\) to \(q_2\), with index one at infinity
and two at the other marks. All branch values of \(J\) lie in
\(\Delta\cup\{\infty\}\), where \(\beta\) has indices one and
three, respectively. Hence \(\beta\circ J\) is Belyi with indices
dividing six and all zeros triple. It has a simple pole at infinity
and double poles at the three finite marks.

By Lemma~\ref{lem:move}, \(f\) has a pole of order \(e_P(F)\)
at each \(P\in F^{-1}(A_*)\). Ramification of \(L_2\) contributes
only poles of order four. This proves the index assertions.
The map is defined over \(K(\zeta,q_2)\), with
\([K(\zeta,q_2):K]\le 2\cdot3=6\).
\end{proof}

\section{A Belyi map over the original field}\label{sec:field}

A cubic cover will give index three throughout both fibers over
\(0\) and \(1\).
Retain \(k=\Q(\zeta)\) and \(\delta=1+2\zeta\) from
\secref{sub:flex}. A bar denotes conjugation over \(\Q\).

\begin{lem}\label{lem:three}
Let \(B\subset\Pone(\Q)\) have three elements and let
\(x_*\in\Pone(\Q)\setminus B\). There is a Belyi map \(b_0\in\Q(x)\)
with simple poles at \(B\) and a pole of order one or four at
\(x_*\). All indices belong to \(\{1,3,4\}\), and every point
over zero or one has index three.
\end{lem}

\begin{proof}
Normalize \(B\) to \(\B\) over \(\Q\), keeping \(x_*\) for the
image of the fourth point. Put
\[
 w(x)=\frac{x+\zeta}{x+\zeta^2},\qquad
 q(x)=\frac{1-w(x)^3}{\delta(1+w(x)^3)} .
\]
Since \(\bar w=w^{-1}\) and \(\bar\delta=-\delta\), we have
\(q\in\Q(x)\). The values of \(w\) on \(\B\) are the three cube
roots of unity. Thus \(q\) has simple zeros at \(\B\). Its only
branch values are \(\pm1/\delta\), both with index three.

Take \(x_0=x_*\) if \(q(x_*)\) is finite and \(x_0=3\) otherwise.
Put \(m=q(x_0)\in\Q^\times\). It suffices to construct
\(h\in\Q(u)\) branched only over \(\infty,\pm1\), with simple poles
at \(0,\infty,\pm1/\delta\), poles of order four at \(\pm m\), and
index three at every other point over these three values. Indeed,
\(q(x_*)\in\{m,\infty\}\) and both branch values of \(q\) are then
simple poles of \(h\), so we can take \(b_0=(1+h\circ q)/2\).

Write \(x_0=p/\ell\) in lowest terms and put \(a=p+\ell\zeta\),
\(c=(a^3+\bar a^3)/2\). From \(w(x_0)=a/\bar a\) and finiteness
of \(m\) we get \(c\ne0\) and \(\bar a^3=c(1+\delta m)\). On
\[
 \mathcal V_3\colon v^3=-u(3u^2+1)(u^2-m^2)
\]
put \(W=v/u\) and \(T=\delta u+m/u\). Then
\[
 T^2=W^3+(1+\delta m)^2,\qquad
 \frac{dW}{T}=\frac23(\delta u^2-m)\frac{du}{v^2}.
\]
Hence \(P=(W/\bar a^2,T/\bar a^3)\) maps to
\(E_3:Y^2=X^3+c^{-2}\) and \(P^*(dX/Y)=\bar a\,dW/T\).
The pointwise sum
\(H_3=[\delta\bar a^2]P+[\bar\delta a^2]\bar P\) is fixed by
conjugation, so it descends to \(\Q\). Its differential is
\[
 H_3^*(dX/Y)=\tfrac{2c}{3}\Tr_{k/\Q}\!\left(\delta(1+\delta m)
              (\delta u^2-m)\right)\frac{du}{v^2}
           =-4c(u^2-m^2)\frac{du}{v^2}.
\]
By \eqref{eq:ram} its ramification divisor is
\(\pi_3^*([m]+[-m])\), where \(\pi_3\) is projection to \(u\).
Thus \(H_3\) has index four at the two points above \(\pm m\)
and no other ramification.

The action \(v\mapsto\zeta v\) induces \([\zeta]\) on \(P,\bar P\).
At each of the six fixed points their values lie in
\(\ker[1-\zeta]\), which \(\delta=\zeta(1-\zeta)\) kills.
Thus \(H_3=O\) there. The quotient \(\rho_3=cY\) on \(E_3\)
has index three over \(\infty,\pm1\). Let \(h\) be the map
induced by \(H_3\) in \eqref{eq:quotient}. Over
\(0,\infty,\pm1/\delta,\pm m\) the quotient indices cancel,
giving the required poles. Elsewhere only \(\rho_3\) can ramify.
\end{proof}

\begin{proof}[Proof of \thref{th:twelve}]
Take \(F\) from Proposition~\ref{prop:four}. Normalize its marks
to \(A_\lambda\), \(0<\lambda<1\), and then apply the coordinate
\(z\mapsto z/(3-2z)\). Now \(A=\{0,1,-1/2,t\}\) with \(0<t<1\).
The cubic
\[
 j_0(z)=z^2(3-2z),\qquad j_0(z)-1=-(z-1)^2(2z+1)
\]
has critical points \(0,1,\infty\) of indices \(2,2,3\).
Thus \(B=j_0(A)=\{0,1,j_0(t)\}\) consists of three finite rational
values. Apply Lemma~\ref{lem:three} to \(B\) and \(x_*=\infty\).
The composite \(g=b_0\circ j_0\) is Belyi. It has simple poles at
\(-1/2,t\), double poles at \(0,1\), and a pole of order three
or twelve at infinity. The other poles have order one, three
or four, and every point over zero or one has index three.

Take \(L_2\) for \(A\) with origin over \(-1/2\).
By Lemma~\ref{lem:move}, \(g\circ L_2\circ F\) has poles at
\(F^{-1}(A)\) of orders \(e_P(F)\). Ramification of \(L_2\) gives
poles of order two or four. At every remaining point the index
is that of \(g\). All maps are defined over \(K\).
\end{proof}

\emph{An independent reduction.}
One can also prove \thref{th:twelve} without the quartic construction.
Start with \(F=\varphi\circ j\) and \(S,A\) from \secref{sub:protect}.
Construct \(g\) as above and use the origin over \(-1/2\).
Take even \(N\) killing all torsion lifts of extra marks and
moving the remaining extra marks outside \(g^{-1}(\B)\) under
\(L_N\). This is possible since the positive multiples of a
nontorsion point have distinct images modulo sign. In
\(g\circ L_N\circ F\) the four marks go to poles with indices
unchanged. Extra marks with torsion lifts give poles of order
two or four. The others retain indices at most two outside \(\B\).
Off the marked fibers the same calculation as above applies.
The new marks are \(\B\) and the surviving extras. If any remain,
repeat with \(\B\) and one of them. Each step removes at least
one mark and preserves the prescribed orders on \(D\).

\Needspace{14\baselineskip}
\section{Arithmetic and geometric monodromy}\label{sec:mono}

For a cover \(Y\to X\), the Galois group of its Galois closure
over \(X\) acts on the sheets of the cover. The stabilizer of
a sheet is the Galois group of the closure over \(Y\).
We impose the same restriction on the composition factors
of both groups.

Let \(A_n\subset S_n\) be the alternating group of even
permutations of \(n\) letters. Write \(\mathcal D\) for the
class of finite groups whose composition factors belong to the list
\[
                \Z/2\Z,\quad \Z/3\Z,\quad A_n\quad(n\ge5).
\]
We call \(2^a3^b\), with \(a,b\ge0\), a \(\{2,3\}\)-number.
By Burnside's theorem every group of \(\{2,3\}\)-order belongs
to \(\mathcal D\). Groups in \(\mathcal D\) can have orders
divisible by arbitrarily large primes.

\begin{thm}\label{th:mono}
Let \(X,\mathfrak d\) be defined over a number field \(K\).
The maps of Theorems~\ref{th:six} and~\ref{th:twelve} can be
chosen, with the prescribed poles, so that the arithmetic and
geometric monodromy groups and their respective sheet stabilizers
belong to \(\mathcal D\). The constant field of the Galois
closure has \(\{2,3\}\)-degree over the field of definition
\(F\) of the map. Here \(F=K(\zeta,q_2)\) as in the proof of
\thref{th:six}, and \(F=K\) for \thref{th:twelve}.
\end{thm}

Let \(K^\dagger\subset\qb\) be the compositum of the finite
Galois extensions of \(K\) of \(\{2,3\}\)-degree. Finite composita
still have such degree. If \(K\subseteq F\subseteq K^\dagger\)
and \(F/K\) is finite, then \(F^\dagger=K^\dagger\).
Base change gives \(K^\dagger\subseteq F^\dagger\).
Conversely, let \(E/F\) be Galois of \(\{2,3\}\)-degree.
Enlarge \(F\) to a finite Galois subextension \(F'/K\) of
\(K^\dagger/K\). The compositum of the \(K\)-conjugates of
\(EF'\) has \(\{2,3\}\)-degree over \(F'\), hence over \(K\).
This proves the equality. In particular \(K(\zeta,q_2)\subset K^\dagger\),
since \(q_2\) is a root of a cubic over \(K(\zeta)\).

Put \(L=K^\dagger\). There is no nontrivial finite Galois
extension of \(L\) of \(\{2,3\}\)-degree. Such an extension
would descend with its Galois action to a finite subextension
\(F/K\) and be contained in \(F^\dagger=L\).
In particular, every continuous finite quotient of \(\Gal(\qb/L)\)
in \(\mathcal D\) is perfect, by considering its abelianization.

\subsection{Monodromy under composition}\label{sub:blocks}
For a cover let \(A\) and \(G\) be the images of the arithmetic
and geometric fundamental groups of the complement of the branch
values on a geometric fiber. Thus \(G\triangleleft A\) and
\(A/G\) is the Galois group of the constants of the Galois
closure over the ground field. Call \([A:G]\) the arithmetic
index. Over \(L\) we will prove
\begin{equation}\label{eq:regular}
             A=G,\qquad G,G_s\in\mathcal D
\end{equation}
for a sheet \(s\). This suffices over \(F\). Indeed the constants
then lie in \(L\), and the arithmetic stabilizer modulo the
geometric stabilizer embeds in the Galois group of the constants.

The class \(\mathcal D\) is closed under normal subgroups,
quotients, extensions and finite subdirect products. For the last
assertion, the kernel of projection to all but one factor is
normal in the omitted factor. Closure fails for general subgroups,
as the cyclic subgroups of order five in \(A_5\) illustrate.

\begin{lem}\label{lem:blocks}
Consider covers \(Z\to Y\to X\). If both geometric monodromy
groups belong to \(\mathcal D\), so does that of the composite.
If the geometric group of \(Z\to Y\) and both geometric sheet
stabilizers belong to \(\mathcal D\), so does the geometric
sheet stabilizer of the composite.

Over \(L\), equality of arithmetic and geometric groups for both
maps implies equality for the composite whenever the group
of \(Z\to Y\) belongs to \(\mathcal D\).
\end{lem}

\begin{proof}
Call \(Z\to Y\) the inner cover and \(Y\to X\) the outer cover.
The sheets above each sheet of \(Y\) form a block. Its setwise
stabilizer induces the inner group on that block, both
arithmetically and geometrically. Indeed, after deleting all
branch values this stabilizer corresponds to the punctured
intermediate curve, and deleting further points does not change
the image. The geometric kernel \(B_0\) on blocks is a subdirect
product of its images on the blocks, each normal in the inner
group. Thus \(B_0\in\mathcal D\) if the inner group belongs to
\(\mathcal D\). The quotient is the outer group.

On the block containing \(s\), the image of \((B_0)_s\) is
the intersection of the image of \(B_0\) with the inner sheet
stabilizer, hence normal in that stabilizer. The kernel fixes
this block pointwise and is normal in \(B_0\). Finally the
full geometric stabilizer of \(s\) surjects onto the outer sheet
stabilizer by transitivity within the block. This proves the
geometric assertions.

For the last assertion take \(A,G\) for the composite and let
\(B\) be the arithmetic kernel on blocks. The actions on blocks
coincide, so \(A/G=B/B_0\). As above \(B\in\mathcal D\), whence
\(D=B/B_0\) is perfect. On block \(i\) write \(B_i,B_{0,i}\)
for the two images and \(M_i\) for the common inner group.
Since \([B,G]\subseteq B_0\), commuting with the geometric
block stabilizer gives \([B_i,M_i]\subseteq B_{0,i}\).
Thus \(B_i/B_{0,i}\) is an abelian quotient of \(D\), hence
trivial. Each kernel \(J_i=\ker(B\to B_i)\) therefore maps
onto \(D\). Their iterated commutator subgroup maps onto \(D\)
by perfectness and lies in \(\bigcap_i J_i=1\) by normality.
For one block \(J_1=1\) directly. Hence \(A=G\).
\end{proof}

\emph{Base change.}
Pull back a cover along a second cover whose geometric
monodromy has \(\{2,3\}\)-order. On the entire fiber the new
geometric group \(G'\) contains a normal subgroup \(J\) of
\(G\) with \(G/J\) of \(\{2,3\}\)-order. Take for \(J\) the
image in \(G\) of the kernel of the second action on a common
punctured base. If \(G,G_s\in\mathcal D\), then \(G',G'_s\)
also belong to \(\mathcal D\), by intersecting with \(J\).
Over \(L\), if \(A=G\), the new arithmetic group lies between
\(G'\) and \(G\). Its quotient by \(G'\) has order dividing
\(|G/J|\), hence is trivial. Every geometric orbit is therefore
preserved by arithmetic monodromy, so each component descends to
\(L\). The group and the stabilizer on an orbit are quotients of
\(G'\) and \(G'_s\). Thus \eqref{eq:regular} passes to each component.

In the cyclic diagram \eqref{eq:quotient}, pulling the map of
lines back along \(\rho_d\) and normalizing gives \(H\).
Indeed the deck group acts transitively on a general
\(\pi_d\)-fiber and freely on its image, and the vertical degrees
agree. The geometric monodromy upstairs is normal in that
downstairs with quotient of order dividing \(d\). This also
holds for the sheet stabilizers. Equality of arithmetic and
geometric groups upstairs implies equality downstairs.
Indeed, the arithmetic fundamental group of the punctured elliptic
curve surjects onto the absolute Galois group, hence onto the
arithmetic quotient downstairs. Its monodromy already lies in
the geometric group. Thus it suffices to
prove \eqref{eq:regular} for \(H\).

\subsection{The rational maps and elliptic multipliers}\label{sub:mult}
The pencil of \secref{sub:pencil} has symmetric geometric
monodromy. The branch permutations away from zero are
transpositions, and their product in a suitable order is
inverse to the permutation at zero. A transitive group
generated by transpositions is symmetric. In Lemma~\ref{lem:rational}
we may also require distinct critical values for each \(G/P\).
For \(d\ge4\), two fixed distinct points off the poles impose
three independent linear conditions on the numerator to be
critical with equal values. Sections of \(\OO(d)\) separate
their first jets, and adding a multiple of \(P\) preserves
the conditions. The pair varies in dimension two. In smaller
degrees such a collision is impossible. Distinctness is open,
as one sees by requiring \(\operatorname{Res}_z(W_G,G-yP)\)
to be squarefree in \(y\). Impose this condition on the general
numerator and hence in the construction by maximal minors.
Each resulting \(G/P\) has symmetric monodromy.

Covers of degree at most four satisfy \eqref{eq:regular} over
\(L\). The same holds for isogenies of \(\{2,3\}\)-degree,
since all torsion of such order on elliptic curves over \(L\)
is rational over \(L\). Indeed \(\operatorname{GL}_2(\Z/2^a3^b\Z)\)
has \(\{2,3\}\)-order by reduction modulo two and three.
The maps on the line induced by such isogenies and translations
in our construction have monodromy of \(\{2,3\}\)-order. They
are intermediate covers of the composite with the double
quotient.

In \secref{sub:quartic} we may take \(N=24\cdot2^j\) for all
large \(j\). Indeed each extra mark is rational and its lifts
on \(E_A\) differ by negation. Such a lift is rational on a
quadratic twist over \(\Q\), still with full rational two-torsion.
Mazur's theorem \cite[Theorem~(8)]{Maz} therefore shows that
\(24\) kills every torsion lift. The proof of \eqref{eq:avoid}
applies to this sequence, and the degrees \(N^2\) have no
prime factors other than two and three.

\subsection{The isogenies in the cyclic constructions}\label{sub:outer}
For \(H=H_\mu,H_6,H_3\) in \eqref{eq:quotient} write
\(H=\lambda\circ H'\), where \(\lambda:E'\to E\) is the
maximal étale factor. Base \(\mathcal V_4,\mathcal V_6,\mathcal V_3\) at the unique
points above \(0,q_2,0\), respectively. These points are
rational over \(F\) and map to the origin. The image of \(H_*\) on geometric fundamental groups
is open, as one sees by deleting the branch values.
It is Galois stable, so together with the point section it
defines a pointed étale cover of \(E\) over \(F\) to which
\(H\) lifts. This is the desired isogeny \(\lambda\), since
every étale factor corresponds to a subgroup containing the image.

We compute degrees and divisibility over \(\qb\). For two maps \(P,Q\) to
\(E\) from the same curve, identify \(E\) with its Jacobian.
Then
\(P_*P^*=[\deg P]\), and \(Q_*P^*\) is the Rosati adjoint of
\(P_*Q^*\). On the Eisenstein endomorphisms the adjoint is
complex conjugation. We call \(P,Q\) orthogonal if \(P_*Q^*=0\).
We say \(\lambda\) divides an endomorphism of \(E\) if the
endomorphism factors through \(\lambda\). This holds for every
\(H_*P^*\), and is preserved by addition and precomposition.
For orthogonal \(P,Q\) and \(H=[a]P+[b]Q\) the two composites
\(H_*P^*,H_*Q^*\) are
\([a\deg P],[b\deg Q]\).

\emph{The quartic.}
Choose the slope \(m/n\) in lowest terms. The involution
\((z,w)\mapsto(s^2/z,sw/z)\) fixes \(P\) and negates \(Q\).
Thus \(P_*Q^*=-P_*Q^*\), giving orthogonality since
\(\operatorname{End}(E_4)\) is torsion-free.
Both maps have degree two, since \(U^2=(z-1)(z-s^2)/z\)
determines \(z\) up to a quadratic equation and the ordinate
then recovers \(w\) generically. For \(Q\) the nontrivial deck involution is the above
involution followed by \(w\mapsto-w\). Hence \(\lambda\) divides
\([2m]\) and \([2n]\), and so divides \([2]\).

\emph{The sextic.}
Write \(t/2=a/b\) in lowest terms in the Euclidean ring
\(\OO=\Z[\zeta]\). The denominator is prime to two. Multiplying
by a unit, take \(b\equiv1\bmod2\), since \(\zeta\) generates
\(\F_4^\times\) after reduction. The proof of Lemma~\ref{lem:beta}
uses only this congruence and \(bt=2a\), so still applies to
\(H_6=[b]P_0-[a]Q\).

For \(\xi^3=1\) let \(P_\xi\) come from \eqref{eq:flex} as
\(P_1\) did. Each of \(P_0,P_\xi\) has degree three, since
its abscissa has three double poles. Substitution gives
\[
 P_\xi^*\omega=\tfrac{\delta}{3}((t+2\xi)z+C)\eta,\qquad
                  P_0+[\xi]Q=[-\delta]P_\xi .
\]
The maps in the second identity have equal differentials and
agree over infinity. Put \(s_0=Q_*P_0^*\). Taking degrees yields
\[
                  [9]=[3+\deg Q]+[\xi]s_0+s_0^\vee[\bar\xi].
\]
Summing over \(\xi\) gives \(\deg Q=6\). Taking \(\xi=1,\zeta\)
in turn gives \(s_0^\vee=-s_0\) and
\([\zeta]s_0=s_0[\bar\zeta]\), where \({}^\vee\) denotes the
adjoint. The latter identity forces \(s_0\) to have zero
differential, hence to vanish. Thus \(\lambda\) divides
\([3b]\) and \([6a]\), hence \([3]\) by coprimality of \(b\)
and \(2a\).

\emph{The cubic.}
Choose the parameter in the proof of \thref{th:twelve} with
\(v_3(\lambda_{\!0})\le0\), writing \(\lambda_{\!0}\) for its
initial fourth mark in \((0,1)\). Replace it by \(1-\lambda_{\!0}\)
if necessary. Then
\[
 t=\frac1{3/\lambda_{\!0}-2}\equiv1\pmod3,\qquad
 b=j_0(t),\qquad 1-b=(1-t)^2(1+2t)\in27\Z_{(3)} .
\]
Normalize \(B\) by \(z\mapsto b(z-1)/(z-b)\), taking
\(x_*=\infty\) to \(b=p/\ell\) in lowest terms. Hence
\(0<p<\ell\), \(3\nmid\ell\), and \(27\mid\ell-p\). For
\(a=p+\ell\zeta\), both \(a,\bar a\) reduce to \(2\ell\ne0\)
modulo \(\delta\). Thus \(a^3+\bar a^3\ne0\), so \(x_0=b\)
in Lemma~\ref{lem:three}. Also \(a,\bar a\) are coprime since
\(a-\bar a=\ell\delta\).

The involution \(u\mapsto m/(\delta u)\) preserves \(W\),
since \(W^3=-(3u^2+1)(u^2-m^2)/u^2\) is unchanged and we
choose the lift fixing \(W\). It fixes \(T\) and negates
\(\bar T\). Thus \(P,\bar P\) are orthogonal
of degree two, since \(T\) determines \(u\) up to a quadratic
equation. It follows that \(\lambda\) divides both
\([2\delta\bar a^2]\) and \([2\bar\delta a^2]\), hence
\([2\delta]\). In particular
\[
    \deg\lambda\mid12,\qquad
    \deg H_3=12(a\bar a)^2,\qquad
    a\bar a=(\ell-p)^2+p\ell>729 .
\]

\subsection{The ramified factors}
\begin{proof}[Proof of \thref{th:mono}]
It remains to verify \eqref{eq:regular} for \(H'\) in each case.
Over \(\qb\) write \(H'=v\circ u_0\) with \(v\) indecomposable.
The map \(v\) is ramified by maximality of \(\lambda\).
Its monodromy is primitive since a nontrivial block system
would give a proper intermediate cover.

For \(H_\mu\) the four simple ramification points have distinct
images. Indeed \eqref{eq:avoid} makes their images a free orbit
of order four. For \(H_6\) the three points of index three have
distinct images, since the deck generator cycles the three
nonzero two-torsion points. Above a ramification point of \(v\)
the inner map \(u_0\) must be unramified, since the total index
is prime. Distinctness forces \(\deg u_0=1\). The primitive group
therefore contains a transposition or a three-cycle and hence
the alternating group \cite[\S3]{Mar}. Its arithmetic index is
at most two, hence one over \(L\). In either case the group
and its sheet stabilizers belong to \(\mathcal D\).

For \(H_3\) the source of \(v\) has genus at least two.
Riemann--Hurwitz on the genus-four source of \(H_3\) gives
\(e=\deg u_0\le3\). Thus \(n=\deg v\ge(a\bar a)^2/3>289\).
Each ramification point of \(v\) has a ramified lift for
\(H_3\), with index divisible by that of \(v\). As \(H_3\)
has only two ramification points of index four, a nontrivial
inertia generator of \(v\) moves at most eight letters. Babai's minimal degree bound
\cite[Theorem~3.1]{Mar} for a primitive group not containing \(A_n\)
is greater than \((\sqrt n-1)/2>8\). Thus the geometric
action on the \(n\) blocks of size \(e\) contains \(A_n\).

This block system is unique among invariant partitions of
that size. Another such partition could join any one block
to at most \(e(e-1)\) others by parts meeting both.
Double transitivity on the blocks forces this number to be
zero, since \(n-1>e(e-1)\). Arithmetic monodromy normalizes
geometric monodromy, so preserves the partition. Its kernel
on blocks embeds in \(S_e^n\), and on the blocks the arithmetic
index is at most two. Hence the arithmetic index for \(H'\)
is a \(\{2,3\}\)-number, so equals one over \(L\). The geometric
group and sheet stabilizers belong to \(\mathcal D\) by
Lemma~\ref{lem:blocks} applied to \(v\circ u_0\), since
\(e\le3\) and the group of \(v\) is alternating or symmetric.

The three maximal étale factors have \(\{2,3\}\)-degree.
Composition, the cyclic diagrams and the remaining factors of
\secref{sub:mult} give \eqref{eq:regular} for the two
Belyi maps.
\end{proof}

\clearpage
\part{Universal curves}\label{part:univ}

Over \(\qb\), write \(S\Rightarrow X\) if a connected finite étale
cover of \(S\) dominates \(X\). This relation is transitive by
base change. Thus \(S\) is universal if \(S\Rightarrow T\) for
one universal \(T\).

\section{A universal curve of genus two}\label{sec:universal}

We normalize fiber products. At points of indices \(a,b\) over
one value, \(u^a=v^b\) has \(d=\gcd(a,b)\) branches. On each,
\(u,v\) are powers of a parameter up to roots of unity, so
\begin{equation}\label{eq:local}
 e(\operatorname{pr}_1)=b/d,\qquad e(\operatorname{pr}_2)=a/d .
\end{equation}
Thus the first projection is étale if \(b\mid a\) at every pair.

Let \(c\) be the rational point at infinity on \(C_6:b^2=z^6-1\)
where \(b/z^3=1\). We deduce \(C_6\Rightarrow X\) from \thref{th:six},
proving \cite[Conjecture~1.1]{BT2}. The same construction with
\thref{th:twelve} gives an arithmetic refinement.

\bookmark[dest=main.3,level=2]{Theorem C. A universal curve of genus two}
\begin{main}\label{th:univ}
For every curve \(X\) over a number field \(K\) there is a diagram
over \(K\)
\[
           C_6 \xfrom{\text{finite étale}} W
                     \xto{\deg\,24} X
\]
with \(W\) geometrically connected. Given finitely many closed points
\(x\) of \(X\), one can require two distinct lifts \(w_+,w_-\)
of each \(x\), both above \(c\), with \(K(x)\simeq K(w_\pm)\)
via the projection to \(X\).
\end{main}

\subsection{Two pullbacks}\label{sub:pullbacks}
On \(U:6y^3=t(1-9t^4)\) put \(x=1-9t^4\). Since \(t=6y^3/x\),
the map \(x:U\to\Pone\) has equation
\begin{equation}\label{eq:kummer}
                       y^{12}=(x/6)^4(1-x)/9 .
\end{equation}
It is geometrically cyclic of degree twelve, with indices
\(3,12,12\) over \(0,1,\infty\), respectively. Thus \(g(U)=4\)
and the unique point \(u_\infty\) over infinity is rational.

On \(E_0:Y_E^2=X_E^3+1\), the tangent \(Y_E=1\) shows that
\(R=(0,1)\) has order three. Put \(v=y/t,\ w=(1+9t^4)/(6t^2)\)
on \(U\). We use two maps to \(E_0\),
\[
 \alpha:C_6\to E_0,\quad (z,b)\mapsto(-1/z^2,b/z^3),
 \qquad \theta:U\to E_0,\quad (t,y)\mapsto(v^2,w).
\]
The double cover \(\alpha\) branches at \(\pm R\) and takes
\(c\) to \(R\). The map \(\theta\) factors through \(w^2=v^6+1\)
by two double covers. The first, \(3t^2=w-v^3\), branches at the
two points at infinity, since \((w-v^3)(w+v^3)=1\) and the
orders of \(w-v^3\) there are \(3,-3\). The second, \(X_E=v^2\),
branches at \(\pm R\). Thus \(\theta\) has index two over
\(O,\pm R\) and no other ramification. Consequently
\(\psi=[3]\circ\theta+R\) has degree \(36\) and every ramified
point has index two and maps to \(R\).

\begin{proof}[Proof that \(C_6\Rightarrow X\)]
Take \(f\) from \thref{th:six} with \(D=\varnothing\) and form
the normalized pullbacks over \(\qb\)
\begin{equation}\label{eq:univdiag}
\begin{tikzcd}[column sep=3.7em,row sep=1.55em]
 W \arrow[r]\arrow[d,"\text{étale}"'] &
 Y \arrow[r]\arrow[d,"\text{étale}"'] & X\arrow[d,"f"]\\
 Z \arrow[r]\arrow[d,"\text{étale}"'] &
 U \arrow[d,"\psi"]\arrow[r,"x"']&\Pone\\
 C_6 \arrow[r,"\alpha"'] & E_0 .
\end{tikzcd}
\end{equation}
The zeros of \(f\) are triple and all other indices divide twelve.
Thus \(Y\to U\) is étale by \eqref{eq:local}. So is \(Z\to C_6\),
since \(\alpha\) has index two over \(R\). By base change
\(W\to Z\) is étale. Each component of \(W\) therefore gives
the required correspondence.
\end{proof}

\subsection{Degrees and residue fields}
\begin{prop}\label{prop:cyclic}
For every curve \(X/K\) over a number field and finite set \(D\)
of closed points there is a diagram over \(K\)
\[
            U\xfrom{\text{finite étale}}Y\xto{\deg\,12}X
\]
with \(Y\) geometrically connected and \(Y\to X\) cyclic Galois
over \(\qb\). Each point of \(D\) has a unique lift to \(Y\), with
unchanged residue field, lying over \(u_\infty\).
\end{prop}

\begin{proof}
Enlarge \(D\) if necessary to make it nonempty. Take \(f\) from
\thref{th:twelve} with simple poles at \(D\) and use the upper
right square of \eqref{eq:univdiag}. Again \(Y\to U\) is étale.
At each marked geometric point \eqref{eq:local} gives a single
point of index twelve above \(X\). This accounts for the full
degree, so \(Y\) is geometrically connected. Uniqueness preserves
the Galois stabilizer and hence the residue field. All twelve
geometric deck transformations of \(x\) act on \(Y\) over \(X\).
\end{proof}

\begin{lem}\label{lem:bridge}
For any geometrically connected finite étale cover \(Y\to U\),
the curve \(W\) in the left column of \eqref{eq:univdiag} is
geometrically connected. It has degree two over \(Y\) and degree
\(36\deg(Y/U)\) over \(C_6\). Both points of \(Z\) over
\(u_\infty\) are rational over \(\Q\) and lie above \(c\).
\end{lem}

\begin{proof}
The map \(Y\to U\xto{\psi} E_0\) is unramified over \(-R\),
where \(\alpha\) branches. Hence \(W=Y\times_U Z\) is a ramified
double cover of \(Y\), thus geometrically connected. The degree
over \(C_6\) follows by base change.

At \(O\) put \(s=-X_E/Y_E\). The invariant differential
\(dX_E/(2Y_E)\) has leading terms \(ds\) at \(O\) and \(dX_E/2\)
at \(R\). Thus \(X_E([3]P+R)\sim6s(P)\) as \(P\to O\), where
\(\sim\) denotes equality of leading terms. At \(u_\infty\) we
have \(\theta(u_\infty)=O\), and \(t,y\) have pole orders \(3,5\),
so \(\tau=y/t^2\) is a parameter. Since \(w\sim3t^2/2\),
\[
 (1/z)^2=-X_E\circ\psi\sim 6v^2/w\sim4\tau^2 .
\]
The two branches have distinct rational residues \(2,-2\) for
\((1/z)/\tau\). Thus both points are rational and lie above
\(\alpha^{-1}(R)=\{c\}\).
\end{proof}

\begin{proof}[Proof of \thref{th:univ}]
Use \(Y\) from Proposition~\ref{prop:cyclic} in Lemma~\ref{lem:bridge}.
The map \(W\to X\) has degree \(2\cdot12=24\). Pair each prescribed
lift in \(Y\) with the two rational lifts in \(Z\).
\end{proof}

Riemann--Hurwitz gives
\(\deg(W\to C_6)=g(W)-1\ge24(g(X)-1)\).

\subsection{Hyperelliptic curves}
We keep track of degrees in Bogomolov and Tschinkel's construction
of \(S\Rightarrow C_6\) \cite[Proposition~2.4]{BT2}.

\begin{prop}\label{prop:hyp}
Let \(S/\qb\) be hyperelliptic of genus at least two. There is a connected
étale cover of \(S\) of degree at most \(216\) mapping to \(C_6\)
with degree at most four. There is also a connected étale cover
\(T\to S\) with a map \(h\colon T\to U\) of degree at most four.
Given a Weierstrass point of \(S\), one can arrange that a point of
\(T\) above it maps to \(u_\infty\). In particular, for any \(X/\qb\)
some connected étale cover of \(S\) maps to \(X\) with degree at most \(48\).
\end{prop}

\begin{proof}
Let \(s:S\to\Pone\) be the hyperelliptic map and \(P\) the chosen
Weierstrass point. Take the double cover \(u:E\to\Pone\) branched
at four branch values of \(s\) other than \(s(P)\). Choose
\(O\in u^{-1}(s(P))\) as origin. Write \(\pi:E\to\Pone\) for
the quotient by negation for this origin. At \(O\) the map \(u\)
is unramified and \(\pi\) is ramified.

In each normalized product retain a component through the indicated
pair. Start with the left square through \((P,O)\).
\[
\begin{tikzcd}[column sep=3em,row sep=1.6em]
 S_1\arrow[r,"v"]\arrow[d,"\text{étale}"']&E\arrow[d,"{u\circ[3]}"]\\
 S\arrow[r,"s"']&\Pone
\end{tikzcd}
\qquad
\begin{tikzcd}[column sep=3em,row sep=1.6em]
 S_2\arrow[r]\arrow[d,"\text{étale}"']&E_0\arrow[d,"2"]\\
 S_1\arrow[r,"{\pi\circ v}"']&\Pone
\end{tikzcd}
\]
The cover \(S_1\to S\) is étale of degree at most \(18\) by
\eqref{eq:local}. The map \(v\) has degree at most two and index
two above every point of \(E[3]\), since \(u\circ[3]\) maps these
points to \(s(P)\) without ramification. Thus \(f=\pi\circ v\)
has even indices over \(A=\pi(E[3]\setminus\{O\})\) and index
four at the chosen point above \(\pi(O)\). As \(\deg f\le4\),
this point accounts for the whole fiber.

By \secref{sub:flex}, \(A\) is projectively equivalent to
\(\{\infty,1,\zeta,\zeta^2\}\). The double cover branched at
\(A\) is therefore isomorphic to \(E_0\). The right square gives
an étale cover \(S_2\to S_1\) of degree at most two. Choose either
lift of the distinguished point. The map \(S_2\to E_0\) still has
index four there since \(\pi(O)\notin A\), and degree at most
four. Translate the image of this point to the origin of \(E_0\).

The isogeny \([1-\zeta]\) on \(E_0\) kills \(O,\pm R\).
Thus \([1-\zeta]\circ\alpha\) and \([1-\zeta]\circ\theta\), of
degrees six and twelve, ramify only over \(O\), with index two
at each ramified point. Pulling either back to \(S_2\) gives an étale cover by
\eqref{eq:local}, mapping to \(C_6\) or \(U\) with degree at most
four. The cover obtained from \(\alpha\) has degree at most
\(18\cdot2\cdot6=216\) over \(S\). In the second pullback pair the chosen point with
\(u_\infty\), since \(\theta(u_\infty)=O\). Finally pull back
\(Y\to U\) from Proposition~\ref{prop:cyclic} along the resulting
map to \(U\). Any connected component maps to \(X\) with degree
at most \(4\cdot12=48\).
\end{proof}

\section{Pencils with multiple fibers}\label{sec:multiple}

Poonen \cite[Theorem~1.7 and Remark~4.1]{Poo} proved that many
Galois covers of the line dominate a hyperelliptic curve after
étale base change. In characteristic zero he reduced the general
case to three distinct prime inertia orders. We treat these triples
by a plane dessin and give a criterion that applies to arbitrary
pencils.

For a pencil \(p\colon S\to\Pone\) let \(m_t\) denote the
largest integer dividing every coefficient of the geometric
fiber \(p^*[t]\). Put
\begin{equation}\label{eq:weights}
 m_t=\gcd_{P\in p^{-1}(t)}e_P(p),\qquad
 \kappa(p)=-2+\sum_t(1-1/m_t),\qquad L(p)=\lcm_t m_t .
\end{equation}
Only finitely many \(m_t\) exceed one, and \(L(p)\mid\deg p\).

\bookmark[dest=main.4,level=2]{Theorem D. A criterion for universality}
\begin{main}\label{th:weights}
If a curve \(S/\qb\) admits a pencil \(p\) with \(\kappa(p)>0\),
then \(S\) has a connected étale cover of degree at most \(2L(p)\)
mapping to a curve of genus two with degree at most \(\deg p\).
In particular \(S\) is universal.
\end{main}

For a Galois pencil all indices over \(t\) equal \(m_t\), so
Riemann--Hurwitz gives \((\deg p)\kappa(p)=2g(S)-2\).
Thus every curve of genus at least two over \(\qb\) with a
Galois pencil is universal. The criterion also applies to a map from
\(S\) to an elliptic curve with a fiber of multiplicity \(m>1\).
Take its value as origin and compose with the quotient by negation.
The four fibers over the branch values of the quotient have
multiplicities divisible by \(2m,2,2,2\), respectively. Hence
\(\kappa\ge (1-1/m)/2>0\).

\begin{prop}\label{prop:weighted}
Give distinct points \(t_1,\ldots,t_s\in\Pone(\qb)\) integer
weights \(m_i\ge2\). Put \(L=\lcm_i m_i\) and
\(\kappa=-2+\sum_i(1-1/m_i)\). If \(\kappa>0\), there is a cover
\(h\colon T\to\Pone\) of degree at most \(2L\) with \(g(T)=2\),
unramified outside the \(t_i\), such that every index above
\(t_i\) divides \(m_i\).
\end{prop}

\begin{proof}[Proof of \thref{th:weights} assuming Proposition~\ref{prop:weighted}]
Use the weights \(m_t>1\) in \eqref{eq:weights}. For any component
\(B\) of the normalized pullback, \eqref{eq:local} gives
\[
\begin{tikzcd}[column sep=4.6em,row sep=1.4em]
 B\arrow[r,"{\le\deg p}"]\arrow[d,"\text{étale}"',"{\le\deg h}"]&
 T\arrow[d,"h"]\\
 S\arrow[r,"p"']&\Pone .
\end{tikzcd}
\]
Every genus-two curve is hyperelliptic. Proposition~\ref{prop:hyp}
therefore gives universality and, by pullback, an étale cover of
\(S\) of degree at most \(432L(p)\) mapping to \(C_6\) with degree
at most \(4\deg p\).
\end{proof}

\subsection{Reduction of the weights}
We prove Proposition~\ref{prop:weighted} in this and the next
two subsections. Call a cover \emph{admissible} if it is unramified off the
marks and every index over \(t_i\) divides \(m_i\). Suppose
\(u\colon\Pone_z\to\Pone_t\) is admissible of degree \(d\).
For a second cover \(v\colon T\to\Pone_z\) we have
\[
           e_Q(u\circ v)=e_Q(v)e_{v(Q)}(u).
\]
Thus \(u\circ v\) is admissible precisely when \(v\) is admissible
for the following weights on the \(z\)-line. Give each
\(P\in u^{-1}(t_i)\) weight \(m_i/e_P(u)\), omitting weights
equal to one. The new invariants satisfy
\begin{equation}\label{eq:split}
 \kappa'=d\kappa,\qquad L'\mid L .
\end{equation}
Indeed the contribution over \(t_i\) is
\(\#u^{-1}(t_i)-d/m_i\), and the total ramification of \(u\)
is \(2d-2\).

If the proposition fails, choose a counterexample minimizing \((L,\prod_i m_i)\) lexicographically.
Replacing any weight by a proper divisor, including \(1\), must
give \(\kappa\le0\). Also no admissible \(u\) of degree \(d>1\)
can satisfy \(dL'\le L\). Otherwise \(L'<L\) and \(\kappa'>0\),
so minimality would give \(v\) of degree at most \(2L'\) from
a genus-two curve, with \(\deg(u\circ v)\le2L\).

\emph{The power map.}
Place marks of weights \(a,b\) at \(0,\infty\) and take
\(d\mid\gcd(a,b)\). The map
\[
      P_d\colon\Pone_z\longrightarrow\Pone_t,\qquad t=z^d
\]
is totally ramified at \(0,\infty\), so the new weights there
are \(a/d,b/d\). Every other mark of weight \(c\) has \(d\)
distinct preimages, each of weight \(c\) \cite[\S3.3]{Poo}.
Write \(c^{[d]}\) for these \(d\) copies. For example, starting
with \((4,4,4)\), one application of \(P_2\) gives \((2,2,4,4)\).
Now put the two marks of weight four at \(0,\infty\).
A second application of \(P_2\) gives six marks of weight two.

If a prime \(\ell\) divides at least two weights, the maximum
of \(v_\ell(m_i)\) must occur at least three times. Otherwise
choose two divisible weights including all those attaining the
maximum. Applying \(P_\ell\) gives \(L'=L/\ell\), contradicting
minimality.

Any five weights give \(\kappa>0\), as do four unless all are
two. Thus for \(s\ge5\) minimality leaves only \(2^{[5]}\).
For \(s=4\), replacing a composite weight by any proper divisor
greater than one must leave four twos. This forces
\((2,2,2,4)\), excluded by the valuation condition. This condition also rules
out exactly two even weights. If at least three entries are odd,
they must all be three, since \((3,3,5)\) already has positive
\(\kappa\).

For \(s=3\) a repeated prime divides all entries to equal order.
A repeated \(p\ge5\) leaves \((p,p,p)\). A repeated \(3\) forces
\((3,3,3q)\) for a prime \(q\). Equal valuations exclude \(q=3\),
and \(q\ge5\) allows \((3,3,q)\), so \(q=2\). If \(4\) divides
all entries, minimality gives \((4,4,4)\). If all three have \(2\)-adic
valuation one, at least two must exceed two by positivity.
Minimality gives \((2,2p,2q)\) for odd primes \(p\le q\).
For \(p=q\) only two entries attain the maximum \(p\)-valuation,
and for \(p<q\) already \((2,p,2q)\) has positive \(\kappa\).

\subsection{Covers for repeated primes}\label{sub:repeat}
The table treats all remaining lists except pairwise coprime
triples. Read the second column from left to right. For each
\(P_d\) choose two marks with weights divisible by \(d\).
Let \(D_2\) be a double cover branched at six marks of weight
two and \(D_3\) a cyclic triple cover with exponents \(1,1,-1,-1\)
at four marks of weight three. Both have genus two and are
unramified at unused marks. We describe \(u_4\) and \(D_p\) below.

\begin{center}\small
\renewcommand{\arraystretch}{1.21}
\begin{tabular}{@{}lllc r@{}}
\toprule
Weights & Rational maps & New weights & Last cover & Total degree\\
\midrule
\(2^{[5]}\)& \(P_2\) & \(2^{[6]}\) & \(D_2\)&4\\
\((2,2,2,q)\)& \(P_2,P_q\) & \((2,2,q,q)\to 2^{[2q]}\)&\(D_2\)&\(4q\)\\
\(3^{[4]}\)& --- & \(3^{[4]}\)&\(D_3\)&3\\
\((2,3,3,3)\)&\(u_4\)&\(3^{[6]}\)&\(D_3\)&12\\
\((3,3,6)\)&\(u_4\)&\(3^{[4]}\)&\(D_3\)&12\\
\((4,4,4)\)&\(P_2,P_2\)&\((2,2,4,4)\to2^{[6]}\)&\(D_2\)&8\\
\((p,p,p)\)& --- & \((p,p,p)\)& \(D_p\)&\((3p-5)/2\)\\
\bottomrule
\end{tabular}
\end{center}
Here \(q\) is an odd prime and \(p\) is prime with \(p\ge5\).
For \(u_4,D_p\) and the next construction we use the correspondence
between connected dessins and Belyi pairs over \(\qb\) \cite{GG},
moving the three values by a projective transformation. The rotations
at vertices of each color permute the edges. The inverse of their
product gives the faces. Each face contributes a cycle of half its
boundary length, counting bridges twice. This is the local degree
over the third value, so a bigon gives an unramified point.

Take \(u_4\) with permutations \((123),(124),(13)(24)\), composed
right to left. They act transitively with product one and total
ramification six, so the source is rational. Assign the last
permutation to the weight two or six. The first two fibers each
leave one weight three. The unused mark contributes four more
in the fourth row, and the fiber of weight six contributes two
more in the fifth.

For \(D_p\) join two vertices of opposite colors by five edges
with identical cyclic order at the ends. The product of rotations
is a five-cycle, so there is a single face. Add \(k=(p-5)/2\)
edges parallel to one edge, cutting off \(k\) empty bigons.
In the original face add \(k\) leaves at each of the two vertices.
Its half-boundary length is now \(5+2k=p\). Thus each of the
three permutations has one \(p\)-cycle and \(k\) fixed points.
In degree \(d_p=p+k\) this gives \(3(p-1)-2d_p=2\), hence genus
two. All total degrees in the table are at most \(2L\).

\subsection{Pairwise coprime triples}\label{sec:tree}
Choose prime divisors \(p<q<r\), one from each weight after
reordering. Put \(P=p-1,\ Q=q-1\) and divide
\begin{equation}\label{eq:tree}
 r-q=b(P+Q)+u,\quad 0\le u<P+Q,\quad
 a=\lceil u/P\rceil,\quad 2k=aP-u .
\end{equation}
For \(p=2\) we have \(k=0\) and \(a<q\). Otherwise \(u\) is even,
so \(k\) is integral and \(0\le k<P/2\). Also
\(u\le P+Q-2\le PQ/2\), hence \(a\le Q/2\). In both cases
\(1+a+k\le q\) and \(2+k\le p\).

Start with a path of \(b+1\) white vertices separated by \(b\)
black vertices, allowing a single white vertex. Attach \(a\) new
black vertices to the first white vertex. If \(k>0\), then \(a>0\),
so put \(k\) parallel edges beside one of these new edges to form
\(k\) empty bigons. The inequalities above allow us to add leaves
in the outer face until all designated black and white vertices
have valencies \(p,q\), respectively. Summing these valencies
counts the \(2b+a+k\) edges between designated vertices twice.
Thus the degree is
\[
 d=(b+a)p+(b+1)q-(2b+a+k)=q+b(P+Q)+aP-k=r+k .
\]
The \(k\) bigons have degree one each, leaving degree \(r\) for
the outer face. The dessin is connected and planar, so the source
is a projective line.

\begin{center}
\begin{tikzpicture}[x=0.89cm,y=0.89cm,
 dot/.style={circle,draw,fill=black,inner sep=0pt,minimum size=5.4pt},
 ring/.style={dot,fill=white},line width=.55pt]
\draw (-2.62,0)--(1.12,0) (-.74,0)--(-.74,.92)
      (1.12,0)--(1.89,.69) (1.12,0)--(1.89,-.69);
\foreach \x/\y in {-2.62/0,-.74/0,1.12/0} \node[ring] at (\x,\y) {};
\foreach \x/\y in {-1.68/0,.19/0,-.74/.92,1.89/.69,1.89/-.69}
 \node[dot] at (\x,\y) {};
\node[font=\small] at (-.36,-1.45) {\((2,3,7)\qquad d=7,\ k=0\)};
\begin{scope}[xshift=5.45cm]
 \draw (-1,0)--(1,0) (-1,0) to[bend left=48] (1,0)
                      (-1,0) to[bend right=48] (1,0);
 \foreach \a in {75,105,...,285}
    \draw (-1,0)--++(\a:1.06) node[dot]{};
 \foreach \a in {-75,-25,25,75}
    \draw (1,0)--++(\a:1.06) node[ring]{};
 \node[ring] at (-1,0) {}; \node[dot] at (1,0) {};
 \node[font=\small] at (0,-1.45) {\((7,11,13)\qquad d=15,\ k=2\)};
\end{scope}
\end{tikzpicture}
\end{center}

If \(k=0\), the mark whose weight is divisible by \(r\) has
just one preimage, of index \(r\). Pairwise coprimality gives
\(L'\mid L/r\), contrary to minimality by \eqref{eq:split}.
If \(k>0\), then \(p\ge5\) and there are
\[
       d-(b+1)q=b(p-2)+aP-k\ge P-k\ge3
\]
simple preimages of the mark whose weight is divisible by \(q\).
Use \(D_q\) at three of them with weight \(q\). The degree is
\(d\,d_q<(3r/2)(3q/2)<2L\). This proves
Proposition~\ref{prop:weighted}.\hfill\(\square\)

The bound \(2L\) in Proposition~\ref{prop:weighted} is sharp. Riemann--Hurwitz gives
\(2\le(\deg h)\kappa\). For \((2,3,7)\) one has \(\kappa=1/42\),
forcing \(\deg h\ge84=2L\).

\section{Universal modular curves}\label{sec:modular}

For any finite-index subgroup \(\Gamma\subset\PSL_2(\Z)\), let
\(X(\Gamma)\) be the compactification of the quotient of the upper
half-plane by \(\Gamma\). Its cusps are the poles of the normalized
modular invariant \(j_*=j/1728\), and their widths are the pole
orders. We view these covers of \(X(1)=\Pone\) over \(\qb\) by
Belyi's theorem, also for noncongruence subgroups. Let \(\Gamma(N)\)
be the image of the principal congruence subgroup of level \(N\)
in \(\PSL_2(\Z)\), and put \(X(N)=X(\Gamma(N))\).

\begin{cor}[Cusp widths]\label{cor:modular}
Every \(X/\qb\) is isomorphic to \(X(\Gamma)\) for a torsion-free
finite-index \(\Gamma\subset\PSL_2(\Z)\) whose cusp widths divide
twelve. Any finite set of points may be made cusps with individually
prescribed widths dividing twelve.
\end{cor}

\begin{proof}
Take \(f\) from \thref{th:twelve} over a field of definition of the
prescription. On the target line of \(f\) put
\[
 v=\frac{4(z-1)}{z^2},\qquad
 J(z)=\frac{(4v-1)^3}{27v},\qquad
 J(z)-1=\frac{(v-1)(8v+1)^2}{27v}.
\]
Since \(v-1=-(z-2)^2/z^2\), the degree-six map \(J\) has indices
three over zero and two over one, and poles of orders \(4,1,1\)
at \(0,1,\infty\). These account for all its ramification.
Thus \(J\circ f\) has the same indices over zero and one, with
pole orders \(12,3,e_P(f)\) over \(f=0,1,\infty\), respectively.

The branch permutations over one and zero give a transitive action
of \(\PSL_2(\Z)=C_2*C_3\), the free product of cyclic groups of
orders two and three. A sheet stabilizer is torsion-free,
since the generators have no fixed points and every torsion element
is conjugate into a factor. Its modular cover is \(J\circ f\) by
monodromy, with the required pole orders.
\end{proof}

Manin observed that for each \(X/\qb\) there exists a level \(N\)
with \(X(N)\Rightarrow X\) \cite[Proposition~1.2]{BT1},
\cite[Theorem~1.3]{Poo}. Every level \(N\ge7\) works for all
\(X\).

\begin{cor}[Universal modular curves]\label{cor:univmod}
For \(\Gamma\) torsion-free of finite index, \(X(\Gamma)\) is
universal if the gcd \(w\) of its cusp widths exceeds six.
In particular \(X(N)\) is universal precisely for \(N\ge7\).
\end{cor}

\begin{proof}
The pencil \(j_*\) has indices three over zero and two over one,
so \(\kappa(j_*)=1/6-1/w\). Apply \thref{th:weights}. For
\(N\ge3\), \(\Gamma(N)\) is torsion-free and all cusp widths are
\(N\) \cite[Example~2.23]{Mil}. The levels \(N\le6\) have genus
at most one, which precludes universality by Riemann--Hurwitz.

For \(12\mid w\), in particular for \(X(12)\), one can pull
back \(J\circ f\) from Corollary~\ref{cor:modular} along \(j_*\)
directly. The indices divide those of \(j_*\) in each fiber,
so every component is étale over \(X(\Gamma)\) by
\eqref{eq:local} and dominates \(X\).
\end{proof}

Over \(\qb\), \(X(7)\) is the Klein quartic
\(a^3b+b^3c+c^3a=0\) \cite[\S4]{Elk}. For examples with a cusp
of width one, write \(X_i(N)=X(\Gamma_i(N))\) for \(i=0,1\),
where \(\Gamma_0(N),\Gamma_1(N)\) are the stabilizers modulo
\(N\) of the line generated by \((1,0)\) and of
\(\{\pm(1,0)\}\), respectively. The coset sets for \(X_0(23)\)
and \(X_1(13)\) are
\(\Pone(\F_{23})\) and \((\F_{13}^2\setminus\{0\})/\{\pm1\}\).
Neither \(z\mapsto-1/z\) nor \(z\mapsto-1/(z+1)\) fixes
a point of either set. The polynomials \(z^2+1,z^2+z+1\)
have no root in \(\F_{23}\), and neither matrix has eigenvalue
\(\pm1\) in \(\F_{13}\). Translation by one has cycle types
\((1,23)\) and \((1^6,13^6)\). Thus
\(2g-2=24/6-2=84/6-12=2\). Both curves are universal by
Proposition~\ref{prop:hyp}, as are \(X_0(23m)\) and \(X_1(13m)\)
by the natural projections for \(m\ge1\). Both stabilizers contain
\(z\mapsto z+1\), so the cusp at infinity has width one.

\Needspace{23\baselineskip}
\subsection{A congruence model for the genus-four curve}

\begin{prop}\label{prop:modU}
Let \(\chi\) be the composite
\[
 \PSL_2(\Z)\longrightarrow\PSL_2(\F_3)\simeq A_4
                     \longrightarrow A_4/V_4\simeq C_3 ,
\]
where \(V_4\) is the Klein four group. Over \(\qb\),
\(U\simeq X(\Gamma(4)\cap\ker\chi)\). Its modular map \(J\circ x\)
is Galois of degree \(72\) with indices \(3,2,12\) over \(0,1,\infty\),
respectively. The map \(X(12)\to U\) is étale Galois with group
\(Q_8\), the quaternion group of order eight.
\end{prop}

\begin{proof}
For \(x=1-9t^4\) the degree-\(24\) pencil \(J(x)\) on the
\(t\)-line has indices \(3,2,4\) over \(0,1,\infty\) by the pole
orders of \(J\). These are the indices on \(X(4)\), also of
degree \(24\). Pulling \(X(4)\) back to the \(t\)-line gives an
étale cover by \eqref{eq:local}. Every component maps isomorphically
to the line, hence also to \(X(4)\) by equality of degrees.

The cubic cover \(r^3=j_*\) corresponds to \(\ker\chi\) since
\(\chi\) kills the order-two generator and is nontrivial on the
order-three generator. On \(U\) the equation \(6y^3=tx\) gives
\[
 v=\frac{4(x-1)}{x^2}=\frac{-36t^4}{x^2}
  =\left(\frac{-t^2}{y^2}\right)^3,\qquad
 J(x)=\frac{(4v-1)^3}{27v}.
\]
Hence \(J(x)\) is a cube on \(U\), whereas its poles of order
four prevent it from being a cube on \(X(4)\). Its cube root
therefore generates \(\qb(U)/\qb(t)\). This identifies the
normalized pullback in
\[
\begin{tikzcd}[column sep=3em,row sep=1.5em]
 X(12)\arrow[r]& U\arrow[r]\arrow[d,"3"']&
 X(\ker\chi)\arrow[d,"{r\mapsto r^3}"]\\
 & X(4)\arrow[r,"{J(x)}"']& X(1).
\end{tikzcd}
\]
The subgroup for \(U\) is thus normal of index \(72\) and has
cusp width \(\lcm(4,3)=12\).

By the Chinese remainder theorem each class of
\((\Gamma(4)\cap\ker\chi)/\Gamma(12)\) has a unique representative
modulo twelve equal to \(I\) modulo four. Its component modulo three
ranges over the inverse image of \(V_4\) in \(\mathrm{SL}_2(\F_3)\).
The six elements outside \(\{\pm I\}\) have order four, since
\(-I\) is the only involution in \(\mathrm{SL}_2(\F_3)\).
This identifies the group with \(Q_8\). Equal cusp widths and
the absence of elliptic stabilizers give étaleness.
\end{proof}

For every \(X/\qb\), the étale map \(Y\to U\) of
Proposition~\ref{prop:cyclic} makes \(Y\) a compact modular curve
with all cusp widths twelve. In particular \(u_\infty\) is a pole
of \(J(x)\) of order twelve and étale pullback preserves this order.
The cyclic group of \(Y\to X\) has
order twelve and fixes the cusps lifting the marked points.
Prescribing at least nine simple poles gives
\(\deg(Y\to U)=\deg f\ge9\). In this modular presentation the
subgroup defining \(Y\) is then noncongruence. Indeed a congruence
subgroup with these widths would contain \(\Gamma(12)\) by
Wohlfahrt's theorem \cite[Theorem~2]{Woh}, forcing
\(\deg(Y\to U)\) to divide eight.

\clearpage
\part{Corollaries}\label{part:corollaries}

\section{Étale fundamental groups and Jacobians}\label{sec:pi}

We use continuous homomorphisms and automorphisms of profinite
groups. For a geometrically connected \(V/K\), with \(K\)
a subfield of \(\qb\), write
\(\Pi_V=\pi_1^{\mathrm{\acute et}}(V_{\qb})\),
\(P_V=\pi_1^{\mathrm{\acute et}}(V)\) and \(G_K=\Gal(\qb/K)\).
Suppressing geometric base points, we have
\cite[Exp.~IX, 6.1 and 6.4]{SGA1}
\[
        1\longrightarrow\Pi_V\longrightarrow P_V
                   \longrightarrow G_K\longrightarrow1 .
\]
A \(K\)-point gives a section up to geometric conjugacy, hence an
action of \(G_K\) on the based group \(\Pi_V\).

For a smooth projective geometrically connected variety \(V/K\)
of positive dimension, choose a smooth complete-intersection
curve \(X/K\) through any prescribed finite set of closed points.
Use successive sufficiently ample cuts, separating first jets at
these points and applying Bertini elsewhere. Each cut remains
ample on every connected finite étale cover of the preceding
variety over \(\qb\). By connectedness of ample divisors in
dimension at least two, every connected finite étale cover of
\(V_{\qb}\) stays connected on \(X_{\qb}\). Equivalently,
\(\Pi_X\to\Pi_V\) is surjective. In dimension one take \(X=V\).

\begin{prop}\label{prop:pi}
Let \(S/K_0\) be a curve over a number field with \(S_{\qb}\)
universal. There are a finite extension \(L/K_0\) and \(s\in S(L)\)
such that for every number field \(K\supseteq L\) and every smooth
projective geometrically connected variety \(V/K\) there exist a
geometrically connected finite étale cover \(B\to S_K\) and a
morphism \(q\colon B\to V\) over \(K\) inducing surjections
\[
             \Pi_B\twoheadrightarrow\Pi_V,\qquad
             P_B\twoheadrightarrow P_V\quad\text{over }G_K.
\]
For any prescribed finite set of closed points \(v\) of \(V\)
one can require a point of \(B\) over each pair \((s,v)\) with
residue field \(K(v)\). For each marked \(v\in V(K)\) this gives a
\(G_K\)-equivariant surjection from an open \(G_K\)-stable subgroup
of \(\Pi_S\) onto \(\Pi_V\), with actions based at \(s,v\).

For \((S,s)=(C_6,c)\) or \((U,u_\infty)\) one may take \(K_0=L=\Q\).
\end{prop}

\begin{proof}
Fix a connected finite étale cover \(T\to S_{\qb}\) with a
nonconstant map \(h\colon T\to U_{\qb}\) by universality.
Choose \(t\in h^{-1}(u_\infty)\) and let \(s\) be its image in \(S\).
Define all these data over one finite extension \(L/K_0\).
For \(C_6\) use \(T=Z\) and either rational lift of
Lemma~\ref{lem:bridge}. For \(U\) use the identity.

If \(\dim V=0\), take \(B=S_K\). Otherwise choose a curve
\(X\subset V\) through the prescribed points with
\(\Pi_X\twoheadrightarrow\Pi_V\) as above. It suffices to
prove the assertion for \(X\).

\emph{Construction.}
Put \(a=x\circ h\colon T_K\to\Pone\) with \(x\) as in
\eqref{eq:kummer}. Apply \thref{th:twelve} to \(X\) with simple
poles at the prescribed points, adding a closed point if the set
is empty. By \secref{sub:pencil} we can take
\[
 f=r\circ j,\qquad
 X\xto{j}\Pone_z\xto{r}\Pone,\qquad n=\deg j>\max\{2,\deg a\},
\]
where \(j\) is simply branched and has a simple zero at each
prescribed point. Hence \(r\) has a simple pole at zero.

In the lower pullback, \((t,0)\) has a unique lift since \(r\)
is unramified at zero. The lift is \(K\)-rational, so its
geometric component \(D\) descends to \(K\). Take the whole
normalized pullback in the upper square.
\[
\begin{tikzcd}[column sep=3.4em,row sep=1.5em]
 B \arrow[r,"q"]\arrow[d] & X\arrow[d,"j"]\\
 D \arrow[r,"b"]\arrow[d] & \Pone_z\arrow[d,"r"]\\
 T_K \arrow[r,"a"'] & \Pone .
\end{tikzcd}
\]
Writing \(e_j,e_r,\ldots\) for local degrees at corresponding
points, we have \(e_j e_r\mid e_x\mid e_a\) by \thref{th:twelve}.
Formula \eqref{eq:local} makes \(D\to T_K\) étale with
\(e_b=e_a/e_r\). Since \(e_j\mid e_b\), it also makes \(B\to D\)
étale. Each prescribed point of \(X\) lifts over \(t\)
with unchanged residue field because \(j\) is unramified there.

\emph{Connectedness and surjectivity.}
Delete the branch values of \(j,b\) from the \(z\)-line to obtain
\(Z^\circ\) and put \(X^\circ=j^{-1}(Z^\circ)\). Consider the
geometric monodromy actions
\[
 \alpha:\Pi_{Z^\circ}\twoheadrightarrow S_n,\qquad
 \beta:\Pi_{Z^\circ}\twoheadrightarrow G\subseteq S_{\deg b}.
\]
The first image is \(S_n\) because it is transitive and generated
by transpositions. Since \(\deg b\le\deg a<n\), we have
\(|G|<n!\). Thus \(\alpha\) cannot factor through \(\beta\),
and \(\alpha(\ker\beta)\) is a nontrivial normal subgroup of
\(S_n\). It acts transitively, since its orbits give an
\(S_n\)-invariant partition and cannot all be singletons.
We may therefore adjust any lift of an element of \(G\) by
\(\ker\beta\) to fix a chosen \(j\)-sheet. Its stabilizer
\(\Pi_{X^\circ}\) maps onto \(G\), so the upper pullback is
geometrically connected.

Every fiber of \(j\) contains an unramified point by simple
branching and \(n>2\). Hence the image in \(G\) of
\(\ker(\Pi_{X^\circ}\to\Pi_X)\) contains a conjugate of each
inertia group of \(b\). This image is normal and the inertia
groups normally generate \(G\), since \(\Pone_{\qb}\) has no
nontrivial connected étale cover. Thus the kernel maps onto
\(G\). We can multiply any element of \(\Pi_{X^\circ}\) by
an element of the kernel to fix a given \(b\)-sheet. The sheet
stabilizer therefore surjects onto \(\Pi_X\), and this
surjection factors through \(\Pi_B\).

The exact sequences over \(G_K\) give arithmetic surjectivity.
For each marked \(v\in V(K)\) take compatible geometric base points above a
rational lift over \((s,v)\) and its two images. The section at
the lift identifies \(\Pi_B\) with an open subgroup of \(\Pi_S\)
stable under the action at \(s\), and \(q_*\) is equivariant
for the action at \(v\).
\end{proof}

The extension in the marked assertion can be necessary. The
genus-two curve \(y^2=-(x^6+1)\) over \(\Q\) is geometrically
universal but has no real point, so no cover over \(\Q\)
has a \(\Q\)-point.

\begin{cor}\label{cor:abelian}
Let \(A\) be an abelian variety over a number field \(K\) and
let \(a_1,\ldots,a_n\in A(K)\). There is a geometrically connected
finite étale cover \(W\to C_6\) over \(K\) and a surjective
\(K\)-homomorphism \(\Phi\colon\Jac(W)\to A\) with connected
kernel such that
\[
          \Phi([w_i-w_0])=a_i\qquad(1\le i\le n)
\]
for points \(w_0,\ldots,w_n\in W(K)\) above \(c\).
In particular \(A\) is a \(K\)-isogeny factor of \(\Jac(W)\).
\end{cor}

\begin{proof}
Apply Proposition~\ref{prop:pi} to \(C_6\) and \(A\), marking
\(0,a_1,\ldots,a_n\). Since \(q(w_0)=0\), the map \(q\colon W\to A\) factors
through Abel--Jacobi at \(w_0\) and induces \(\Phi\) with the
stated values. The composite \(W\to A\to A/\operatorname{im}\Phi\)
is constant and surjective on geometric fundamental groups, since
the quotient has connected fibers. A positive-dimensional abelian
variety has nontrivial multiplication covers. Thus \(\Phi\) is onto. If its kernel were disconnected,
the Abel--Jacobi map based at \(w_0\) would lift \(q\) through
the nontrivial connected finite étale cover
\(\Jac(W)/(\ker\Phi)^0\to A\), again contradicting surjectivity
on geometric fundamental groups. Now apply Poincaré reducibility
over \(K\).
\end{proof}

\section{Rational points and divisor classes in one cusp fiber}\label{sec:cusp}
\subsection{Prescribing the images of rational points}\label{sub:rationalpoints}

Poonen \cite[Theorem~1.1]{PooPts} prescribed the number of rational
points over a global field. Santicola \cite[Theorem~1]{San}
prescribed finite sets of rational points in \(\mathbb P^n\)
over \(\Q\) for \(n\ge2\). We prescribe the images of all rational points
under a map of degree \(24\) to a given curve.

\begin{thm}\label{th:points}
Given a curve \(X/\Q\) and a finite set \(S\subset X(\Q)\),
one can effectively construct over \(\Q\)
\[
       U\xfrom{\text{finite étale}}Y\xto{q,\ \deg\,24}X
\]
with \(Y\) geometrically connected, \(q|_{Y(\Q)}\) a bijection
onto \(S\), and every rational point of \(Y\) lying over \(u_\infty\).
\end{thm}

\begin{proof}
Choose \(h\in\Q(X)\) with nonempty reduced zero divisor \(Z\)
and \(Z(\Q)=S\). To do so, enlarge \(\sum_{P\in S}P\) by disjoint
fibers of a pencil above closed points of degree greater than
one, away from the branch values and the images of \(S\).
Take the divisor sufficiently large and choose a denominator
as in \secref{sub:pencil}.

The elliptic curve \(E:y^2=x^3-3\) has \(E(\Q)=\{O\}\)
\cite[\S8.6.2, p.~249]{PooBook}. The function \(1/x\) on \(E\)
has zero divisor \(2[O]\). Form the normalized pullback
\[
                       D=X\times_{h,\,\Pone,\,1/x}E .
\]
Above each geometric point of \(Z\) the double cover \(D\to X\)
has one point of index two. Thus \(D\) is geometrically connected
and each point of \(S\) has a unique rational lift. Conversely,
every rational point of \(D\) maps to \(O\), hence lies above
\(S\). Apply Proposition~\ref{prop:cyclic} to \(D\), marking
\(D(\Q)\). This gives the required bijection and degree
\(2\cdot12=24\). The construction takes only \(X,S\) as input
and is effective also for \(S=\varnothing\).
\end{proof}

\subsection{Divisors and Tate--Shafarevich groups}
We can prescribe the number of rational points while imposing
conditions on the Jacobian of the same cover. For an abelian
variety \(A/K\) put
\[
 \Sha(A/K)=\ker\left(H^1(K,A)\longrightarrow
                        \prod_v H^1(K_v,A)\right),
\]
where \(v\) runs over all places of \(K\). For a cover \(p\colon Y\to U\)
over \(\Q\), let \(D_p\subset\Jac(Y)(\Q)\) be the group of classes
of rational divisors of degree zero supported on \(p^{-1}(u_\infty)\).
The divisors may involve entire Galois orbits of nonrational points.

\begin{thm}\label{th:cusp}
Given integers \(m,r\ge0\) and finite abelian groups \(F,G\), there
is a geometrically connected finite étale cover \(p\colon Y\to U\)
over \(\Q\) such that
\[
 \#Y(\Q)=m,\qquad Y(\Q)\subset p^{-1}(u_\infty),\qquad
 \Z^r\oplus F\hookrightarrow D_p,\qquad
 G\hookrightarrow\Sha(\Jac(Y)/\Q).
\]
All cusps of \(Y\) in the modular presentation of \secref{sec:modular}
have width twelve.
\end{thm}

In particular \(\operatorname{rank} D_p\) is unbounded even among
covers with \(Y(\Q)=\varnothing\).

\begin{proof}
Let \(e\ge1\) be a common multiple of the exponents of \(F,G\)
and put \(M=24e\). The factor \(24\) accounts for possible
torsion in the kernel of pullback by the final map of degree \(24\).
On \(E\colon y^2=x^3-2\) the point \(P=(3,5)\) has infinite
order by Nagell--Lutz. By Clark and Sharif
\cite[Theorem~3]{CS} there is a finite extension
\(L/\Q(E[M])\) such that \(\Sha(E/L)\) has an element of
order \(M\). Choose \(t\ge\max(1,r)\) with \(2^t\ge m\) so large
that \(F\) and \(G\) both embed in \((\Z/e\Z)^t\). Set
\[
 A=(\Res_{L/\Q}E_L)^t,\qquad D=t[L:\Q].
\]
Then \(A(\Q)=E(L)^t\) has rank at least \(t\), and both \(A(\Q)\)
and \(\Sha(A/\Q)\) contain \((\Z/M\Z)^t\). Here we use the
identification
\begin{equation}\label{eq:shapiro}
 \Sha(\Res_{L/\Q}B\,/\,\Q)\simeq\Sha(B/L)
\end{equation}
for an abelian variety \(B/L\), by Shapiro's lemma globally and at
each completion \cite[proof of Theorem~1]{MilSha}.

\emph{A curve with maps to the elliptic factors.}
Put
\[
      d=M+1,\qquad h=y\bigl(x^{M/2-1}-3^{M/2-1}\bigr).
\]
Its only pole is \(O\), of order \(d\), prime to \(M\).
The polynomial factor has simple roots of absolute value three.
They avoid the branch abscissae \(x^3=2\), where \(y\) itself has
simple zeros. Thus the zero fiber is reduced and contains \(\pm P\).

For \(a_i\in L^\times\), \(1\le i\le t\), take the product
over \(\Q\) of the Weil restrictions of \(a_i h:E_L\to\Pone_L\). Pull it
back along the diagonal
\(\Pone\to(\Res_{L/\Q}\Pone_L)^t\) and normalize to obtain \(X\).
Geometrically, this is the normalized fiber product of the \(D\)
maps
\[
 h_{i,\sigma}=\sigma(a_i)h\colon E\longrightarrow\Pone,\qquad
 1\le i\le t,\quad \sigma\colon L\hookrightarrow\qb .
\]
Choose the \(a_i\) so the branch sets away from \(\infty\)
are pairwise disjoint. None contains zero. In the split coordinates
\(\sigma(a_i)\) on \((\Res_{L/\Q}\mathbb A^1)^t\) each forbidden
equality cuts out a proper hyperplane. Rational points are Zariski dense.

The Galois closure of each function field extension intersects
the compositum of the other Galois closures in an extension unramified away
from infinity, hence trivial by Riemann--Hurwitz. Thus \(X\) is geometrically connected.
The fiber over zero is étale. For each \(i\) choose \(P\) or
\(-P\) independently and use that choice for every \(\sigma\). This gives \(2^t\) distinct rational points of \(X\).

Write \(\pi_j\) for the projections to \(E\), with \(j=(i,\sigma)\).
The sum of their pullbacks and the product of their norms descend to
\[
        A\xto{\iota}\Jac(X)\xto{\nu}A,\qquad
        \nu\iota=[d^{D-1}].
\]
Each \(\pi_j\) has degree \(d^{D-1}\), giving the asserted
diagonal entries. For \(j\ne k\), on
divisors away from the branch fibers we have
\((\pi_j)_*\pi_k^*=d^{D-2}h_j^*(h_k)_*\), by counting the choices
in the other factors. This correspondence vanishes on degree-zero
classes since \(\Jac(\Pone)=0\).

\emph{The prescribed fiber.}
Select \(m\) of the rational points just constructed. Use the double
cover \(D'\to X\) in the proof of \thref{th:points} to retain exactly
these points on \(D'\). Since \(X(\Q)\ne\varnothing\), the
images under \(\iota\) of generators of \(A(\Q)\) are represented
by rational divisors of degree zero. By Mordell--Weil we can
choose finitely many such divisors. Apply Proposition~\ref{prop:cyclic} to
\(D'\), marking all its rational points and the supports of the
pullbacks of these divisors. Each mark has a unique lift above
\(u_\infty\) with unchanged residue field. The resulting \(Y\)
therefore has exactly the required rational points. For the
composite \(a\colon Y\to X\) we have \(a^*\iota(A(\Q))\subset D_p\)
and
\[
                (\nu a_*)(a^*\iota)=[24d^{D-1}].
\]
Thus \(a^*\iota\) has finite kernel and preserves rank. On the
subgroup \(B=(\Z/M\Z)^t\) of rational points or of the
Tate--Shafarevich group its kernel lies in \(B[24]\), since
\(\gcd(M,24d^{D-1})=24\). The image therefore has a quotient
\(B/B[24]\simeq(\Z/e\Z)^t\), hence also contains a copy of
\((\Z/e\Z)^t\) by finite abelian duality. This proves both
subgroup assertions.
The cusp widths follow from Proposition~\ref{prop:modU} and étaleness.
\end{proof}

\section{Abelian integrals as modular symbols}\label{sec:periods}

For a weight-two form \(f\) and a cusp \(\sigma\infty\)
of width \(w\), with \(\sigma\in\PSL_2(\Z)\), expand \(f|_2\sigma\)
in \(Q_w=\exp(2\pi i\tau/w)\).
Algebraic coefficients have \emph{bounded denominators} if one
nonzero integer makes them all algebraic integers.

\begin{thm}\label{th:period}
Let \(X/\qb\) be a curve, \(\omega\ne0\) a regular differential
over \(\qb\) and \(\gamma\) a piecewise smooth path on \(X(\mathbb C)\)
with endpoints in \(X(\qb)\). There are a torsion-free subgroup
\(\Gamma'\subset\PSL_2(\Z)\) of finite index, a weight-two cusp
form \(f\) on \(\Gamma'\) and distinct \(\alpha,\beta\in\Pone(\Q)\) such that
\[
                  \int_\gamma\omega
                    =2\pi i\int_\alpha^\beta f(\tau)\,d\tau .
\]
All cusp widths of \(X(\Gamma')\) are twelve. Both ends of the
modular symbol lie over \(u_\infty\) under an étale modular map
\(X(\Gamma')\to U\). At each cusp the coefficients of \(f\)
lie in a number field and have unbounded denominators.
\end{thm}

\begin{proof}
Take \(F:X\to\Pone_x\) from \thref{th:twelve} with simple
poles at the endpoints of \(\gamma\). Use \(F\) in both
Corollary~\ref{cor:modular} and Proposition~\ref{prop:cyclic}.
On \(X=X(\Gamma)\) the marked poles give width-one cusps.
Move one to infinity. Since the same function \(J\) occurs in
\(J\circ F\) and \(J\circ x\), both projections of the normalized
product \(Y\) are modular. Thus \(Y=X(\Gamma')\) for a subgroup
\(\Gamma'\subseteq\Gamma\) with all widths twelve. On the upper
half-plane the expression \(\omega=2\pi i f(\tau)\,d\tau\)
represents the differential on \(X\) and its pullback to \(Y\).

At a cusp of width \(w\) on \(X\), \(1/j\) is the \(w\)-th power
of a formal parameter over a number field, after extracting the
\(w\)-th root of a unit. The expansion \(1/j=Q_w^w+\cdots\) has
rational coefficients. The parameter therefore has a series in
\(Q_w\) over a number field. Expanding \(\omega\) there and using
\(dQ_w=(2\pi i/w)Q_w\,d\tau\) gives the asserted algebraicity and
cuspidality, also after passage to \(\Gamma'\).

Suppose \(f\) had bounded denominators at one cusp of \(\Gamma'\).
Move that cusp to infinity and apply the unbounded denominators
theorem of Calegari, Dimitrov and Tang
\cite[Theorem~1.0.1 and Remark~6.3.1]{CDT}. Conjugating back,
\(f\) is modular for a congruence subgroup \(\Lambda\). It is
then cuspidal on the congruence group generated by \(\Gamma\)
and \(\Lambda\). Its widths divide twelve, so by Wohlfahrt's
theorem \cite[Theorem~2]{Woh} it contains \(\Gamma(12)\).
It contains \(T:\tau\mapsto\tau+1\) as well, hence contains
\(\langle\Gamma(12),T\rangle=\Gamma_1(12)\).

To see that \(X_1(12)\) has genus zero, consider the \(48\)
primitive pairs \((a,b)\) modulo twelve up to sign. Neither elliptic
generator fixes such a pair even modulo four, since the square
of the order-two lift is \(-I\) and the order-three lift has
irreducible characteristic polynomial modulo two. For
\(d=\gcd(b,12)\) a translation orbit has length \(12/d\).
The sign cannot shorten it, since \(2b=2a+nb=0\) modulo twelve
would give \(a=b=0\) modulo three. Thus the cusp count is
\(\tfrac12\sum_{d\mid12}\varphi(d)\varphi(12/d)=10\), and
\(g=1+48/12-10/2=0\). This forces \(f=0\), a contradiction.

Finally, deform the interior of \(\gamma\) off the branch locus of
\(Y\to X\) and lift it. Total ramification at the marked points
gives the required endpoints. Deform the lift off the other cusps
with radial ends in cusp coordinates, and lift its interior to the
upper half-plane. The ends tend to rational boundary points.
If these coincide, insert a loop about a different cusp of \(Y\),
which exists since \(U\) has six cusps. The loop has zero integral
on the compact curve. Its parabolic transformation fixes only
a lift of the other cusp, so it changes the terminal lift. Holomorphicity and
decay at the cusps allow replacement by the geodesic with the
same ends. The distinct boundary points \(\alpha,\beta\) may
represent the same cusp on the quotient.
\end{proof}

The denominator assertion concerns the differentials pulled
back from \(X\). The same \(Y\) carries congruence forms pulled
back from \(U\).

\section{Towers of fixed signature and fields of moduli}\label{sec:tower}

Fix \(N\ge7\). We say that a Belyi map has \emph{full indices}
\(3,2,N\) if every local degree above \(0,1,\infty\) is respectively
\(3,2,N\). A geometrically Galois map with these indices has
signature \((2,3,N)\). For \(N=7\), Riemann--Hurwitz
gives \(84(g-1)\) deck transformations in genus \(g\), the
maximum possible number of geometric automorphisms. A curve
of genus \(g\ge2\) attaining this bound is a \emph{Hurwitz curve}.

\begin{thm}\label{th:tower}
There is a tower of pointed curves \((H_j,w_j)/\Q\), \(j\ge1\),
with geometrically Galois Belyi maps of signature \((2,3,N)\)
and finite étale transition maps over the line preserving the
points. Each \(w_j\) lies over \(1\).
\begin{enumerate}
\item There is a number field \(L\) such that for every number
field \(K\supseteq L\) and every pointed curve \((X,x_0)/K\)
with \(x_0\in X(K)\), all sufficiently high \(H_{j,K}\) admit a
nonconstant \(K\)-map to \(X\) taking \(w_j\) to \(x_0\).
\item For every number field \(F\), every abelian variety \(A/F\)
and every \(r\ge1\), the power \(A^r\) is an \(F\)-isogeny factor
of \(\Jac(H_j)_F\) for all sufficiently large \(j\).
\end{enumerate}
\end{thm}

In \textup{(i)} one auxiliary pointed cover determines \(L\)
for the chosen \(N\). In \textup{(ii)} the field \(F\) need
not contain \(L\). For descent we choose the target curve in
\textup{(i)} so that the trace of the resulting map to an
abelian variety has image of prescribed minimum dimension
on Jacobians (Lemma~\ref{lem:trace}).

Abelian étale covers of a single level allow us to prescribe
fields of moduli. The \emph{field of moduli} of \(Y/\qb\) is
the fixed field of the stabilizer of its geometric isomorphism
class in \(G_\Q\).
González-Diez and Jaikin-Zapirain proved that the Galois action
on regular dessins of fixed hyperbolic type is faithful. They
asked whether every number field occurs as the field of moduli
of a quasiplatonic curve, that is, a curve of genus at least
two admitting a Galois Belyi map
\cite[Theorem~29 and Question~33, long version]{GJ}.
For Hurwitz curves the faithfulness result also appears in
\cite[Corollary~3]{Kuc}.

\begin{thm}\label{th:fields}
For every \(N\ge7\) and every finite continuous \(G_\Q\)-set
\(\Omega\), there are infinitely many genera \(g\) for which
\(\Omega\) embeds \(G_\Q\)-equivariantly in the set of geometric
isomorphism classes of genus-\(g\) curves whose full automorphism
quotient has signature \((2,3,N)\). Each curve in the image has
a model over its field of moduli with a point rational over
that field. Over \(\qb\) one may require every curve in the
image to dominate every member of a prescribed finite list
of curves.
\end{thm}

In particular, take \(N=7\) and
\(\Omega=\coprod_i\Hom_{\Q}(F_i,\qb)\) for a finite list of
number fields \(F_i\subset\qb\). The stabilizer of the inclusion
\(F_i\hookrightarrow\qb\) is \(G_{F_i}\). Thus the corresponding
Hurwitz curve has field of moduli exactly \(F_i\) and admits
a pointed model over \(F_i\).

\subsection{The triangle group and its tower}\label{sub:triangle}
Let \(D=\Pone\setminus\B\), with coordinate \(z\). For \(a\in\B\)
let \(I_a\subset\Pi_D\) be a geometric inertia group. Define
\begin{equation}\label{eq:delta}
 R_N=\overline{\langle\!\langle I_0^3,I_1^2,I_\infty^N
          \rangle\!\rangle},\qquad
 \Delta_N=\Pi_D/R_N,\qquad P_{N,K}=P_{D_K}/R_N ,
\end{equation}
where the double brackets denote normal closure in \(\Pi_D\).
Conjugation by the arithmetic group preserves each inertia
conjugacy class of subgroups. Thus \(P_{N,K}\) is an extension of
\(G_K\) by \(\Delta_N\). By comparison, \(\Delta_N\) is the
profinite completion of the triangle group
\(\langle x,y\mid x^3=y^2=(xy)^N=1\rangle\).

A Belyi map \(T\to\Pone\) with full indices defines an open
subgroup of \(\Delta_N\) isomorphic to \(\Pi_T\). To see this,
let \(H\subset\Pi_D\) correspond to the punctured cover.
The inertia groups at the punctures upstairs are precisely the
\(\Pi_D\)-conjugates of the three powers in \eqref{eq:delta}.
Their closed normal closure in \(H\) is therefore \(R_N\).
Filling the punctures gives \(\Pi_T=H/R_N\). In particular \(\Pi_{X(N)}\) is such an open subgroup.
Further covers corresponding to open subgroups of \(\Pi_T\)
are étale over the compact \(T\).

Use the rational tangential base point at \(1\) given by \(z-1\).
It splits \(P_{N,\Q}\) as \(\Delta_N\rtimes G_\Q\)
\cite[\S10]{Pet}. In terms of Puiseux series, Galois acts on
the coefficients of expansions in fractional powers of \(z-1\). Put
\[
       B_j=\bigcap_{[\Delta_N:H]\le j}H ,
\]
where \(H\) ranges over open subgroups. Since \(\Delta_N\) is
topologically finitely generated, the \(B_j\) are open,
characteristic and cofinal. Compactify the covers corresponding
to \(B_j\rtimes G_\Q\). Their distinguished sheets over the
tangential point are Galois fixed and specialize to compatible
rational points over \(1\). The geometric covers are connected
and Galois over the line. Discard the initial terms until
\(B_j\subseteq\Pi_{X(N)}\). Reindex the remaining subgroups and
curves together, writing them as \(B_j\) and \(H_j\).
The maps have full indices and the transitions are étale.

\subsection{A fixed pointed cover}\label{sub:fixedpoint}
We need a Belyi map \(T\to\Pone\) over \(\qb\) with full indices,
a point \(t\) over \(1\), and a nonconstant \(h\colon T\to U\)
taking \(t\) to \(u_\infty\).

Use the path of \secref{sec:tree} with \(p=2,\ q=3,\ r=N\)
and the white vertices above zero. This construction works for
every integer \(N\ge7\). Write \(N=3s+u\), \(0\le u\le2\).
There are \(s\) designated white vertices, \(u\) white leaves
and \(b=s+2-u\) black leaves. There are no bigons. The single face
gives a polynomial of degree \(N\) with remaining weights
\(3^{[u]},2^{[b]}\) at the leaves.

\emph{Completing the indices.}
If \(u<2\), take a quadratic power map branched at two simple
points over \(1\). If there are now two simple points over
\(0\), take a cubic power map branched at them. Only weights
two remain, all above \(1\). Their number \(m\) is
\(2(b-2),6(b-2),3b\) for \(u=0,1,2\), respectively, so \(m\ge6\).
If \(m\) is odd, a quadratic power map branched at two of
these points replaces \(m\) by \(2(m-2)\).

The double cover branched at all remaining points is
hyperelliptic of genus at least two. Its map to the original
line has full indices, with all Weierstrass points above \(1\).
Apply Proposition~\ref{prop:hyp} at any one of them. The
resulting étale cover \(T\) retains the full indices and admits
\(h\colon T\to U\) of degree at most four taking a point \(t\)
over \(1\) to \(u_\infty\).

\begin{proof}[Proof of \thref{th:tower}(i)]
Take \(L\) defining \(T,t,h\), the map to the line and one lift
of the tangential point specializing to \(t\). The tangential
fiber is finite, so one finite extension suffices. Given
\((X,x_0)/K\) as in (i), mark \(x_0\) in Proposition~\ref{prop:cyclic}.
The resulting \(Y\to U_K\) has a rational point above \(u_\infty\)
mapping to \(x_0\). In \(T_K\times_{U_K}Y\) the geometric component through
this rational pair is Galois fixed, hence defined over \(K\).
It is étale over \(T_K\) and dominates \(X\).

At this pair the map to \(T_K\) induces an isomorphism of completed
local rings by étaleness and equality of residue fields. Hence the
chosen tangential point on \(T_K\) has a \(K\)-rational lift to
the component. Its based subgroup \(H\subset P_{N,K}\) therefore
contains the chosen copy of \(G_K\). Cofinality gives
\(B_j\rtimes G_K\subseteq H\) for all large \(j\). The resulting
maps of based covers over \(K\) extend to the compactifications,
and their composites with the map to \(X\) take the distinguished
points to \(x_0\).
\end{proof}

\Needspace{11\baselineskip}
\subsection{Traces of maps to an abelian variety}

\begin{lem}\label{lem:trace}
Let \(L/k\) be an extension of number fields of degree \(d\),
\(m\ge1\), and \(B/k\) an abelian variety of dimension
\(b\ge d(m+1)\).
There is a curve \(X\subset B\) over \(k\) through \(0\) with
the following property. For every curve \(V/k\) and nonconstant
\(L\)-map \(f\colon V_L\to X_L\), the sum in \(B\)
\[
         \sum_{\sigma:L\hookrightarrow\qb\ \mathrm{over}\ k}
                    {}^\sigma f\colon V\longrightarrow B
\]
induces a \(k\)-homomorphism \(\Jac(V)\to B\) of image dimension
at least \(m\).
\end{lem}

\begin{proof}
Put \(s=dm\). We choose \(X\) so that no distinct nonzero
geometric points \(x_1,\ldots,x_t\) on it satisfy
\[
   \sum_{i=1}^t n_i x_i=0,\qquad
   1\le t\le s+d-1,\qquad n_i\in\Z,\quad 1\le |n_i|\le s .
\]
For fixed coefficients this relation cuts out a locus of
dimension \((t-1)b\) in \(B^t\) since the weighted sum is
surjective. In a fixed projective embedding, take \(b-1\)
hypersurfaces of degree \(s+d\) through \(0\). Passing through
the \(t\) points imposes \(t\) independent conditions on each
hypersurface. Indeed a product of hyperplanes separates any one
point from the others and the origin. The incidence variety of
such tuples and hypersurfaces therefore has dimension at most
\[
       \dim\mathcal H+(t-1)b-t(b-1)=\dim\mathcal H+t-b
                                     <\dim\mathcal H ,
\]
where \(\mathcal H\) parametrizes the hypersurface tuples.
There are only finitely many coefficient lists. Bertini with
independent differentials at \(0\), connectedness by ampleness
and density of \(\mathcal H(k)\) give the required smooth
complete intersection over \(k\).

Write \(f_\sigma={}^\sigma f\) and \(u=\sum_\sigma f_\sigma\),
which descends to \(k\). Choose one embedding \(\sigma_0\) and
\(v_0\in V(\bar k)\) with \(f_{\sigma_0}(v_0)=0\).
Consider the fiber in \(V^m\) given by
\[
        \sum_{j=1}^m u(v_j)=m u(v_0).
\]
The left side has \(s\) summands in \(X\), the right at most
\(d-1\) distinct nonzero summands. After cancellation any
remaining nonzero points would give a forbidden relation.
Thus each \(f_{\sigma_0}(v_j)\) lies in the fixed finite set
\(\{f_\sigma(v_0)\}_\sigma\), which contains \(0\). The fiber
is finite since \(f_{\sigma_0}\) is finite, and contains
\((v_0,\ldots,v_0)\). The image of the sum map therefore has
dimension \(m\). It lies in a translate of the image of the
homomorphism \(\Jac(V)\to B\) induced by \(u\).
\end{proof}

\begin{proof}[Proof of \thref{th:tower}(ii)]
First let \(A/\Q\) be simple over \(\Q\), and set \(m=r\dim A\).
Apply Lemma~\ref{lem:trace} with \(k=\Q\), the fixed \(L\) of (i)
and a power \(B=A^u\) of dimension at least \([L:\Q](m+1)\).
The resulting \(X\) contains \(0\), so (i) supplies maps
\(H_{j,L}\to X_L\) for all large \(j\). The trace gives a quotient
of \(\Jac(H_j)\) inside \(A^u\) of dimension at least \(m\).
By Poincaré reducibility over \(\Q\) this quotient is isogenous
to \(A^v\) with \(v\ge r\). Apply this to each simple isogeny
type with the required multiplicity to get (ii) over \(\Q\).

For \(A/F\) apply the rational case to \(\Res_{F/\Q}A\).
After base change to \(F\), multiplication
\(F\otimes_\Q F\to F\) selects a direct factor of this étale
algebra. The corresponding factor of \((\Res_{F/\Q}A)_F\)
is \(A\).
\end{proof}

Taking powers of \(E\colon y^2=x^3-2\) as in \secref{sec:cusp}
gives \(\operatorname{rank}\Jac(H_j)(\Q)\to\infty\).

\smallskip
\noindent\textit{Finiteness of Tate--Shafarevich groups.}
Finiteness of \(\Sha(A/F)\) for all abelian varieties over
number fields is equivalent to finiteness of
\(\Sha(\Jac(H_j)/\Q)\) for an unbounded set of \(j\).
Indeed, put \(B=\Res_{F/\Q}A\). At any sufficiently high such
level, \thref{th:tower}(ii) gives maps
\(B\to\Jac(H_j)\to B\) over \(\Q\) with composite \([n]\)
for some \(n>0\), by clearing denominators. On \(\Sha\) the
first map has kernel killed by \(n\), hence finite by finiteness
of the \(n\)-Selmer group. Now apply \eqref{eq:shapiro}.
Conversely, the Jacobians of all levels are abelian varieties
over \(\Q\).

\subsection{Distinguishing isogeny classes}\label{sub:types}
To prove \thref{th:fields} we distinguish covers by elliptic
isogeny classes. We work over any number field \(k\) for use
in \secsref{sec:class}{sec:sigma}.

\begin{lem}\label{lem:labels}
For any finite continuous \(G_k\)-set \(\Omega\) there are pairwise
geometrically nonisogenous elliptic curves \(E_\omega/\qb\)
with \({}^\sigma E_\omega\simeq E_{\sigma\omega}\) for
\(\sigma\in G_k\).
\end{lem}

\begin{proof}
Write the orbits as sets of \(k\)-embeddings of fields \(F_i\)
into \(\qb\). Choose distinct finite places \(v_i\) of \(k\)
splitting completely in a common normal closure, by Chebotarev.
By weak approximation choose \(j_i\in F_i\) of negative valuation
at one place over \(v_i\), integral at every other place above
any of the selected places. Take an elliptic curve over \(F_i\)
of invariant \(j_i\) and all its conjugates.

At any prolongation of \(v_i\) to \(\qb\) exactly one embedding
of \(F_i\) gives negative valuation, by complete splitting.
All other orbits are integral there. Varying the prolongation
distinguishes every pair of embeddings in this orbit. Integrality
of \(j\) at a place is preserved by isogeny, by the monic modular
equations \cite[Theorem~6.1]{Mil} and factorization into cyclic
isogenies.
\end{proof}

For a curve \(W/\qb\) whose Jacobian contains the \(E_\omega\)
up to isogeny, let \(A_\omega\) be the quotient of \(\Jac(W)\)
by the sum of all simple abelian subvarieties not isogenous to
\(E_\omega\). Write \(\pi_\omega\) for the quotient map. Its
kernel is connected. This \emph{full isotypic quotient} is
preserved by every automorphism of the Jacobian as a group
variety. Isomorphisms between Galois conjugates of \(W\) and
\(W\) permute the quotients according to the isogeny classes.

Put \(T_\omega=T_2 A_\omega\) and \(r_\omega=2\dim A_\omega\).
Abel--Jacobi identifies the maximal abelian pro-\(2\) quotient
of \(\Pi_W\) with \(T_2\Jac(W)\) independently of the base point
\cite[Proposition~9.1]{MilJac}. Each map \(\Pi_W\to T_\omega\)
is onto because \(\ker\pi_\omega\) is connected. The product
\(\Jac(W)\to\prod_\omega A_\omega\) is surjective by Poincaré
reducibility, so its map on Tate modules is surjective after
tensoring with \(\Q_2\). Thus the joint image contains
\(2^a\prod_\omega T_\omega\) for some \(a\ge0\).

Choose a common multiple \(b\) of the \(r_\omega\) with
\(b/r_\omega>a\) for every \(\omega\). The subgroups
\begin{equation}\label{eq:types}
 K_\omega=\ker\bigl(\Pi_W\longrightarrow
                         T_\omega/2^{b/r_\omega}T_\omega\bigr)
\end{equation}
all have index \(2^b\) and are pairwise distinct. Indeed the
joint image contains vectors with just one nonzero coordinate
in \(2^aT_\omega\setminus2^{a+1}T_\omega\). Every automorphism
of \(W\) preserves each \(K_\omega\), and isomorphisms from
Galois conjugates of \(W\) to \(W\) transport the kernels
according to the action on \(\Omega\).

\subsection{Forgetting the covering maps}

\begin{lem}\label{lem:intrinsic}
For a geometrically Galois Belyi map of signature \((2,3,N)\),
\(N\ge7\), the geometric deck group is the full automorphism
group of the source. An isomorphism between two such curves
respects their maps with branch orders \(3,2,N\) at \(0,1,\infty\).
\end{lem}

\begin{proof}
Let \(G\) be the deck group, \(A\) the full automorphism group,
and \(g_0\) the genus of the quotient by \(A\). One stabilizer
in \(A\) has order at least \(N\). We claim
\[
  \frac{2g-2}{|A|}=2g_0-2+\sum_i(1-1/e_i)
               \ \ge\ 1/6-1/N=\frac{2g-2}{|G|},
\]
where \(e_i\) are the branch orders for \(A\).
For \(g_0\ge1\) the stabilizer alone contributes at least \(1-1/N\).
For \(g_0=0\) with at least four branch points the expression
is at least \(1/2-1/N\). In the remaining case there are three
orders, and the two smaller ones have reciprocal sum at most
\(1/2+1/3\) by positivity. This proves the claim and hence
\(A=G\). The three distinct orders determine the normalized
quotient map.
\end{proof}

\begin{proof}[Proof of \thref{th:fields}]
If \(\Omega\) is empty, adjoin a fixed point. Apply
Lemma~\ref{lem:labels} with \(k=\Q\). By \thref{th:tower}(i)
a single level \((W,w)/\Q\) dominates all these elliptic curves
and the prescribed curves geometrically, after taking a finite
extension containing \(L\) over which they have pointed models.
In particular every \(A_\omega\) above is nonzero.

View \(\Pi_W\) as an open normal subgroup of \(\Delta_N\).
Conjugation by \(\Delta_N\) on the abelianization of \(\Pi_W\)
factors through the deck group. Thus the subgroups \(K_\omega\)
of \eqref{eq:types} are normal in \(\Delta_N\). The corresponding
étale covers \(Y_\omega\to W\) are geometrically Galois over
the line with the same signature and have common genus
\(1+2^b(g(W)-1)\).

Let \(F_\omega\) be the fixed field of the stabilizer of \(\omega\).
The section at \(w\) identifies \(P_{W_{F_\omega}}\) with
\(\Pi_W\rtimes G_{F_\omega}\). The subgroup
\(K_\omega\rtimes G_{F_\omega}\) gives a geometrically connected
model of the cover with an \(F_\omega\)-rational lift of \(w\).
By Lemma~\ref{lem:intrinsic} an abstract isomorphism would respect
the normalized maps to the line, hence conjugate the corresponding
subgroups in \(\Delta_N\). Distinct normal subgroups cannot be
conjugate. Since conjugation sends \(K_\omega\) to \(K_{\sigma\omega}\)
for \(\sigma\in G_\Q\), the map \(\omega\mapsto[Y_\omega]\) is an
equivariant injection. Its stabilizers give the fields of moduli
\(F_\omega\).
All the curves dominate \(W\), hence the prescribed list.
Let \(b\) grow through the common multiples.
\end{proof}

If the signature may vary, classical Belyi theory already supplies
a common \(W\) for the argument. Compose the Belyi maps of the
finite list, including the elliptic curves, with \(X(2)\to X(1)\),
identifying the three marked values with the cusps of \(X(2)\).
Choose \(N\ge7\) divisible by all the resulting cusp widths.
These covers factor through the triangle group in the sense of
\eqref{eq:delta}, so a high level of its characteristic tower
dominates them geometrically. Universality permits fixing \(N\)
before choosing the fields or the curves.

\section{Cycle classes in the tower}\label{sec:cycles}

Fix \(N\ge7\) in \thref{th:tower} and a prime \(\ell\).
Unless otherwise indicated, write \(H^i(Z)\) for
\(H^i_{\mathrm{\acute et}}(Z_{\qb},\Q_\ell)\) with its Galois
action and \((s)\) for a Tate twist. By the Tate conjecture we
mean surjectivity of the cycle class map with \(\Q_\ell\)
coefficients onto Galois invariants.

\begin{thm}\label{th:cycles}
The Tate conjecture in every codimension for all abelian varieties
over number fields is equivalent to the following assertion for
an unbounded set of indices \(j\). The space
\[
              H^{2j}(H_j^{\,2j})(j)^{G_\Q}
\]
is spanned by classes of codimension-\(j\) cycles over \(\Q\).

Likewise the Hodge conjecture for all abelian varieties defined
over \(\qb\) is equivalent to algebraicity of all rational Hodge
classes in the middle degree of \(H_j^{\,2j}\) for an unbounded
set of \(j\), using the fixed embedding \(\qb\subset\mathbb C\) and complex
algebraic cycles with rational coefficients.
\end{thm}

\begin{proof}
In either cohomology theory put \(C=H_j,\ w=w_j\). Let
\(\Jac(C)\to A\) be a quotient with \(0<a=\dim A\le j\).
The image of \(C\) under Abel--Jacobi at \(w\) followed by this
quotient generates \(A\) and contains zero. Its successive sums
increase in dimension until they fill \(A\), since equality at
any step implies stability under translation by the generating
curve. Thus the sum \(u:C^a\to A\) is surjective and generically
finite.

The external cup product is
\(\alpha\boxtimes\beta=\operatorname{pr}_1^*\alpha
\smile\operatorname{pr}_2^*\beta\), where \(\operatorname{pr}_1\)
and \(\operatorname{pr}_2\) are the two projections. Write
\([w]\in H^2(C)(1)\) for the point class and \(1\in H^0(C)\)
for the unit. Omitting factors of exponent zero, we obtain
for \(0\le i\le a\) the map to middle degree
\[
 \begin{aligned}
 H^{2i}(A)(i)&\longrightarrow H^{2j}(C^{2j})(j),\\
 \xi&\longmapsto u^*\xi\boxtimes[w]^{\boxtimes(j-i)}
                          \boxtimes1^{\boxtimes(j-a+i)} .
 \end{aligned}
\]
This respects Galois actions or Hodge structures. A left inverse
preserving algebraicity restricts the last \(j-a+i\) factors to
\(w\), integrates over the \(j-i\) point-class factors and applies
\(u_*/\deg u\).

Assume the stated Tate condition. For \(A/F\) apply the
construction to \(B=\Res_{F/\Q}A\), taking \(j\ge\dim B\)
among the given indices large enough for \thref{th:tower}(ii).
All Tate classes on \(B\) are then algebraic. For a Tate class
of positive codimension on \(A\), sum the pullbacks of its
conjugates along the projections of \(B_{\qb}\) to the conjugate
factors. This \(G_\Q\)-invariant sum restricts to the original
class on \(A\hookrightarrow B_F\), since all other projections
are zero there. In codimension zero the unit is algebraic.

For the Hodge test choose a field of definition \(F\) for
\(A/\qb\) and a sufficiently large test index. Use
\thref{th:tower}(ii) directly over \(F\), then base change to
\(\mathbb C\) and apply the same left inverse.

Conversely, Abel--Jacobi pullback is an isomorphism in degrees
zero and one. Lift the point class by an ample class over \(\Q\)
divided by its degree on \(C\). By Künneth the tensor power of
this section lifts Tate or Hodge classes on \(C^{2j}\) to classes
of the same kind on \(\Jac(C)^{2j}\). Their algebraicity implies
that of their pullbacks.
\end{proof}

\Needspace{17\baselineskip}
\section{A Hurwitz tower over the Klein quartic}\label{sec:klein}

Fix a number field \(K\) and put \(L=K^\dagger\) as in
\secref{sec:mono}. Since \([\Q(\zeta_7):\Q]=6\), we may take
\(X(7)_L\) with Weil pairing fixed at a primitive seventh root
\(\zeta_7\). Write \(P^{(\ell)}\) for the maximal pro-\(\ell\)
quotient of a profinite group \(P\).

The \emph{period} of a curve \(V/F\) is the order of the class of
\(\Pic^1_{V/F}\) in \(H^1(F,\Jac(V))\). It divides the \emph{index},
the greatest common divisor of the degrees of its closed points.

\begin{thm}\label{th:klein}
There is a tower of geometrically connected finite étale Galois
covers \(V_j\to X(7)_L\) whose composites with the normalized
modular map are Galois of signature \((2,3,7)\).
Every geometric automorphism of \(V_j\) is defined over \(L\).
Writing \(D_j=\Gal(V_j/X(7)_L)\), we have an exact sequence
\[
  1\longrightarrow D_j\longrightarrow
      \operatorname{Aut}(V_{j,\qb})\longrightarrow
      \PSL_2(\F_7)\longrightarrow1,\qquad D_j\in\mathcal D .
\]
For every finite extension \(F/L\) the following hold.
\begin{enumerate}
\item Given a smooth projective geometrically connected variety
\(X/F\), there are \(F\)-maps \(V_{j,F}\to X\) at all sufficiently
high levels, compatible with the transitions and nonconstant
if \(\dim X>0\). The same maps induce surjections
\[
                   \Pi_{V_j}^{(\ell)}
                     \twoheadrightarrow\Pi_X^{(\ell)}
                     \qquad\text{for every prime }\ell\ge5 .
\]
\item For each \(n\ge1\) prime to six, \(n\) divides the period
and the index of \(V_{j,F}\) for all sufficiently large \(j\).
For each fixed \(\ell\ge5\), eventually the arithmetic fundamental
group sequence of \(V_{j,F}\) has no section even after
passing to the maximal abelian pro-\(\ell\) quotient
\(T_\ell\Jac(V_j)\) of its geometric kernel.
\end{enumerate}
\end{thm}

The tower of \secref{sec:tower} has compatible rational points.
Here, for each finite \(F/L\), all sufficiently high levels have
no \(F\)-points, by \textup{(ii)} with \(n=5\). Nevertheless a
single tower over \(\Q^\dagger\) dominates every curve over
\(\qb\) after base change. For an abelian variety
\(X/F\), part \textup{(i)} gives \(G_F\)-equivariant surjections
\(T_\ell\Jac(V_j)\twoheadrightarrow T_\ell X\) simultaneously
for all \(\ell\ge5\), by geometric abelianization. The maps on
arithmetic groups with geometric pro-\(\ell\) kernel are also
onto by exactness.

\subsection{A degree-seven quotient}\label{sub:seven}
Changes of symplectic basis of the seven-torsion act on
\(X(7)\) over \(\Q(\zeta_7)\), with kernel \(\{\pm I\}\).
Thus \(X(7)\to\Pone\) has constant Galois group
\(M=\PSL_2(\F_7)\) over \(L\)
\cite[\S4]{PSS}. In \(M\) the images of
\[
               \begin{pmatrix}0&-1\\1&0\end{pmatrix},
               \qquad \begin{pmatrix}2&4\\1&6\end{pmatrix}
\]
have orders two and three and their product has order four.
They generate \(S_4\), since the spherical triangle group of
these orders is \(S_4\) and no proper quotient retains order four.
Put \(B=X(7)/S_4\). The action on the seven cosets is
faithful by simplicity, so the Galois closure of \(B\to\Pone\)
is \(X(7)\). Inertia at infinity acts by a seven-cycle.
The involution over \(1\) is even and hence has two transpositions.
Riemann--Hurwitz forces two three-cycles over \(0\) and genus
zero. Thus the profiles over \(0,1,\infty\) are
\[
                       3^2\,1,\qquad 2^2\,1^3,\qquad 7 .
\]
The unique simple point over zero is rational, so \(B\simeq
\Pone_L\). The three simple points over \(1\) are also rational
since their splitting group
embeds in \(S_3\) and \(L=K^\dagger\).

Take a quadratic power map branched at two of these last three
points, then a cubic power map branched at the two lifts of the
simple point over zero. Just six simple points over \(1\) remain.
The double cover branched at them is a genus-two curve \(C\).
Its composite of degree \(84\) with the map to the original line
has full indices \(3,2,7\). Apply Proposition~\ref{prop:hyp} to
obtain
\[
        B\xleftarrow{\ \deg\,12\ } C
              \xleftarrow{\ \text{étale}\ } T
              \xrightarrow{\ \deg\,\le4\ } U .
\]

All these maps may be taken over \(L\), with monodromy of
\(\{2,3\}\)-order for \(T\to B\). Over \(L\) every
quadratic or cubic polynomial splits. In the proof of
Proposition~\ref{prop:hyp} the chosen branch points, the origin
and the three-torsion are rational over \(L\). The change of
coordinate matching the four branch points is determined by
three rational pairs, and the two double covers are then
identified using a square root. The remaining choices of lifts
for the translation on \(E_0\) are on double covers. The maps
used for pullback are composites of double covers and isogenies
of \(\{2,3\}\)-degree. Their arithmetic groups have
\(\{2,3\}\)-order by \secref{sub:mult} and the block argument
of Lemma~\ref{lem:blocks}. On the full fiber of each pullback
the arithmetic group is a subgroup of the original one.
Its quotient by geometric monodromy is therefore trivial over
\(L\). Every geometric component therefore descends, with monodromy
of \(\{2,3\}\)-order.

\subsection{Galois closures and their composita}\label{sub:composita}
First take a curve \(X/L\). It descends to a finite subextension
\(F_0/K\) of \(L/K\), with \(F_0^\dagger=L\). Over \(F_0\)
choose \(Y\) in Proposition~\ref{prop:cyclic}, using
\thref{th:mono} for the Belyi map with prescribed simple poles. The cover \(Y\to U\) satisfies \eqref{eq:regular} over
\(L\), by base change along the geometrically cyclic cover
\eqref{eq:kummer}. Take a geometric component \(Z\) of the
following pullback.
\[
\begin{tikzcd}[column sep=2.8em,row sep=1.5em]
 & Z\arrow[d,"\text{étale}"']\arrow[r,"\le4"] & Y\arrow[d,"\text{étale}"]\arrow[r,"12"] & X\\
 B & T\arrow[l]\arrow[r,"\le4"'] & U &
\end{tikzcd}
\]
Since \(T\to U\) has degree at most four, \secref{sub:blocks}
applied to the entire fiber shows that \(Z\) descends to \(L\)
and \(Z\to T\) satisfies \eqref{eq:regular}. Thus so does
\(Z\to B\). For the composite \(Z\to\Pone\), the outer group
\(M\) has sheet stabilizer \(S_4\in\mathcal D\), although
\(M\) itself lies outside \(\mathcal D\). By Lemma~\ref{lem:blocks}
the arithmetic and geometric groups coincide, the kernel on
the seven blocks belongs to \(\mathcal D\), and so does the
stabilizer of a sheet of \(Z\).

The Galois closure \(V\to\Pone\) is therefore geometrically
connected over \(L\), with every deck transformation defined
over \(L\). It contains \(X(7)\) and has full indices, since
inertia acts on the sheets with cycles of the specified lengths.
It is étale over \(X(7)\), and its deck group is the full
automorphism group by the Hurwitz bound. Moreover the geometric
monodromy of \(V\to X\) belongs to \(\mathcal D\). Indeed
\(V\to Z\) is Galois with group the sheet stabilizer just
computed, \(Z\to Y\) has degree at most four, and \(Y\to X\)
is geometrically cyclic of degree twelve. Apply the block
argument to these three maps.

Enumerate the curves over the countable field \(L\) and take
successive composita of the Galois closures over the line.
They all contain the same \(X(7)\). To check the constants,
take two covers at a time over \(X(7)\). The arithmetic and
geometric groups \(A,G\) of their compositum project onto both
deck groups. Thus \(A\in\mathcal D\). Since \(G\) projects onto
each factor, each projection kernel in \(A\) surjects onto
\(A/G\). The two kernels commute, so
\(A/G\) is abelian, hence trivial over \(L\). Each compositum
is still Galois over the line and étale over \(X(7)\).
Since the constituent covers are Galois over \(X(7)\),
the groups of the new level over its constituents are normal
in its group over \(X(7)\), hence lie in \(\mathcal D\). It follows that for each
curve \(X/L\), the compatible maps \(V_j\to X\) still have
geometric monodromy in \(\mathcal D\) at all later levels.

\begin{proof}[Proof of \thref{th:klein}\textup{(i)}]
For a curve \(X/L\), the action of \(\Pi_X\) on the cosets
of the image of \(\Pi_{V_j}\) is a quotient of the monodromy
just computed. Indeed, filling in the branch values takes
the stabilizer of a sheet onto that image. Thus the image
contains a normal subgroup of \(\Pi_X\) with quotient in
\(\mathcal D\). The latter has no nontrivial \(\ell\)-group
quotient for \(\ell\ge5\), proving the simultaneous surjections.

For \(X/F\) of positive dimension take a smooth ample
complete-intersection curve over \(L\) in \(\Res_{F/L}X\).
Its geometric fundamental group surjects onto that of the
product of the conjugates by \secref{sec:pi}. The projection of
this curve over \(F\) to \(X\) is nonconstant. Indeed the pullback
of a nonzero effective ample divisor on the factor has positive
intersection with the complete intersection curve.
Composition gives \textup{(i)}. In dimension zero \(X\) is
a point.
\end{proof}

\subsection{Period and index}
\begin{proof}[Proof of \thref{th:klein}\textup{(ii)}]
Let \(d\) be the largest divisor of \([F:L]\) prime to six.
By the Brauer--Hasse--Noether theorem there is a class \(\alpha\)
of order \(nd\) in the Brauer group \(\Br(K)\), with invariants
\(1/(nd),-1/(nd)\) at two finite places and zero elsewhere.
At every finite stage of \(L/K\), restriction preserves its
order by corestriction, since the degree is prime to \(nd\).
The order is still \(nd\) over \(L\), as any splitting of a
multiple descends to a finite stage.
Now \(\operatorname{cor}_{F/L}(\alpha_F)=[F:L]\alpha_L\)
has order \(nd/\gcd(nd,[F:L])=n\). Thus \(\alpha_F\) has
order divisible by \(n\). Some multiple has order \(n\) in
\(H^2(F,\mu_n)=\Br(F)[n]\).

Represent this class by an extension of \(G_F\) by \(\mu_n(\qb)\)
with the cyclotomic action. By Rungtanapirom
\cite[Theorem~A]{Run} this extension is the fundamental group
sequence of a smooth projective geometrically connected variety
over \(F\). Apply \textup{(i)} to that variety.
Since \(n\) is prime to six, surjectivity at every prime
dividing \(n\) gives a surjection \(\Pi_{V_j}\to\mu_n(\qb)\).
Consequently our extension is a pushout of the arithmetic
sequence of \(V_{j,F}\) with geometric kernel
\(\Pi_{V_j}^{\mathrm{ab}}/n=\Jac(V_j)[n](\qb)\).
The class before pushout also has order \(n\), since its
coefficient module is killed by \(n\).

That class is, up to sign, the Kummer boundary of
\([\Pic^1_{V_{j,F}/F}]\) under multiplication by \(n\)
\cite[Proposition~2.2 and Lemma~2.3]{HS}. Indeed the map
\(v\mapsto[v]\) to the Picard torsor induces an isomorphism on
geometric abelianizations. After trivializing the torsor, lifting
its translation cocycle through \([n]\) gives the same
two-cocycle as the group extension. Thus \(n\) divides the
period and the index. Taking \(n=\ell\) rules out a section
already modulo \(\ell\).
\end{proof}

\emph{The sources \(U\) and \(C_6\).}
For either \(S=U\) or \(S=C_6\) there is a tower of geometrically
connected finite étale Galois covers of \(S_L\) with constant
deck groups in \(\mathcal D\) satisfying \textup{(i)} and
\textup{(ii)}. For \(U\) take the Galois closure of \(Y\to U\)
directly. For \(C_6\) take that of \(W\to C_6\) in
\eqref{eq:univdiag}. The fixed cover \(Z\to C_6\) in that diagram
has monodromy of \(\{2,3\}\)-order by the two double covers
and tripling, and \(Z\to U\) has degree two. Hence \eqref{eq:regular}
holds for \(W\to C_6\) by \secref{sub:blocks}. Here \(W\to Y\) is a double cover. In both cases the same stabilizer and
compositum arguments apply.

\emph{A finite version.}
Given \(X/K\) a curve and \(n\) prime to six, one obtains a
Hurwitz curve dominating \(X\) over a finite Galois extension
of \(K\) of \(\{2,3\}\)-degree, with all automorphisms defined
there, period and index divisible by \(n\), and surjections on
geometric pro-\(\ell\) fundamental groups for every \(\ell\ge5\). Descend the map, curve
and automorphisms of a sufficiently high level to a finite
Galois subextension of \(L/K\). Period and index over \(L\)
divide their counterparts over that subextension.

\emph{The outer action.}
For \(\Pi=\Pi_{X(7)}\) the outer \(G_L\)-action on
\(\Pi/\bigcap_j\Pi_{V_j}\) is trivial. Indeed, compatible
geometric base points identify this quotient with
\(\varprojlim D_j\). Since the covers are Galois over \(L\),
the compatible quotient maps extend to the arithmetic group
\(P_{X(7)_L}\). Conjugation by a lift of a Galois element acts
on the limit by conjugation by its image.

\section{The \texorpdfstring{\(p\)}{p}-curvature conjecture on one curve}\label{sec:gk}

The linear Grothendieck--Katz conjecture predicts that an integrable
algebraic connection on a smooth quasi-projective complex variety
becomes trivial on a finite étale cover if its \(p\)-curvature
vanishes almost everywhere \cite[Conjecture~2.8]{Esn}. Here one
spreads out the variety and the connection over an integral
scheme of finite type over \(\Z\) and requires vanishing on the
fibers at all closed points of a dense open of this base. For regular singular connections the
conclusion is equivalent to finite analytic monodromy.

Fix a geometrically universal curve \(S/k\) over a number field.
For any curve \(C\) over a number field choose a common finite
extension \(L\) and maps
\begin{equation}\label{eq:transfer}
       S\xfrom{\ } S_L\xfrom{p} B\xto{q} C_L,
             \qquad a\colon B\xto{p} S_L\longrightarrow S ,
\end{equation}
with \(p\) finite étale and \(q\) finite surjective. In both the topological and étale settings, \(q\) induces a
map of geometric fundamental groups with finite-index image.
This follows by deleting its branch values and then using
surjectivity on fundamental groups when filling punctures.

\begin{thm}\label{th:gk}
The linear Grothendieck--Katz \(p\)-curvature conjecture is
equivalent to the following assertion for this single \(S/k\).
Every vector bundle with an everywhere defined algebraic
connection over \(k\) on \(S\) whose \(p\)-curvature vanishes at
all but finitely many finite places of \(k\) has finite geometric
monodromy. In particular one may take \(C_6/\Q\) or the Klein
quartic over \(\Q\).

For any fixed \(N\ge7\), an equivalent test uses regular singular
connections over \(\Q\) on \(\Pone\setminus\B\) with the same
vanishing hypothesis. One need only consider local monodromies
of orders \(3,2,N\) respectively at \(0,1,\infty\). At a puncture
of order \(e\), one can require each \(e\)-th root of unity to
occur with multiplicity \(n/e\), where \(n>0\) is the rank.
\end{thm}

\begin{proof}
By the reductions of Katz and André it suffices to treat
nonsingular connections on projective curves over number fields
\cite[Claims~2.9--2.12]{Esn}. For regularity and finite local
monodromy see \cite[Theorem~13.0]{Kat}, and for extension
across the boundary after a finite cover and reduction to
number fields see \cite[Proposition~3.2.7, Remark~3.3.2 and
Corollary~7.1.3]{And}.

For such a connection \(\mathcal E\) on \(C\) form
\(a_*q^*\mathcal E_L\) on \(S/k\) using \eqref{eq:transfer}.
Outside finitely many places pullback preserves zero \(p\)-curvature
by functoriality, and finite étale direct image does so because
étale locally it is a direct sum. Pulling back by \(a\) recovers
\(q^*\mathcal E_L\) as a summand by the open and closed diagonal
in \(B\times_S B\). Thus finite monodromy on \(S\) implies finite
monodromy on \(C\) by the finite-index assertion above.

For the three-point test take \(S=X(N)\) over a field defining
its modular map, using Corollary~\ref{cor:univmod}. Restrict the
modular map to the preimage of \(\Pone\setminus\B\) and push
the connection forward to this open line over \(\Q\), including
the change of constants. The same argument applies there.
In local parameters above the three punctures the map has
the form \(z=t^e\), with \(e=3,2,N\) respectively. Multiplying the
vectors of a local horizontal frame upstairs by
\(1,t,\ldots,t^{e-1}\) gives a logarithmic frame downstairs
with residues \(0,1/e,\ldots,(e-1)/e\). Thus inertia acts by
\(n/e\) copies of the regular representation of the cyclic
group of order \(e\). The rank \(n\) includes the change of
constants. Conversely, the conjecture implies both assertions. These
reductions allow the rank to increase.
\end{proof}

\section{Galois semisimplicity on one curve}\label{sec:ss}

For a lisse \(\Q_\ell\)-sheaf \(\mathcal M\) on a curve \(S/k\)
write \(H^1(S,\mathcal M)\) for geometric étale cohomology with
its \(G_k\)-action. By \emph{orthogonal} we mean equipped with
a perfect symmetric pairing into the constant sheaf, invariant
under \(P_S\). An orientation is an invariant nonzero volume form.

\begin{thm}\label{th:ss}
Fix \(\ell\) and a geometrically universal curve \(S/k\) as in
\secref{sec:gk}. The following assertions are equivalent.
\begin{enumerate}
\item For every number field \(F\), every smooth projective
\(X/F\) and every \(i\), \(H^i(X)\) is semisimple under \(G_F\).
\item The \(G_k\)-representation \(H^1(S,\mathcal M)\) is
semisimple for every orthogonal \(\Q_\ell\)-sheaf \(\mathcal M\)
lisse on all of \(S\) satisfying the following condition.
On some dense open \(V\subset S\), the restriction
\(\mathcal M|_V\) is a direct summand of \(R^{2m}g_*\Q_\ell(m)\)
as a lisse sheaf on \(V\) over \(k\), for some \(m\ge0\) and
some smooth projective \(g\) over \(V\) with possibly disconnected
fibers. In particular the projector commutes with the arithmetic
fundamental group.
\end{enumerate}
\end{thm}

For the application to class functions in \secref{sec:class},
we construct coefficient systems of odd rank whose geometric
monodromy has connected Zariski closure.

\subsection{Primitive middle cohomology in odd dimension}\label{sub:odd}
Let \(h\) be the class of an ample line bundle on a smooth
projective geometrically connected \(X\) of dimension \(n\)
over a number field. For \(i\le n\) let
\(P^i(X)=\ker(h^{n-i+1}\cup-)\subset H^i(X)\), using
\(h\in H^2(X)(1)\).

\begin{lem}\label{lem:pencil}
If \(n=2m+1\ge3\), then after a finite extension there are a
curve \(C\), an oriented orthogonal system \(\mathcal L\) lisse
on all of \(C\), and a Galois-equivariant injection
\[
                   P^n(X)(m)\hookrightarrow H^1(C,\mathcal L).
\]
The system satisfies the summand condition of \thref{th:ss}(ii)
on \(C\). Its rank \(r\) is odd and at least nine, and the
geometric monodromy is Zariski dense in the special orthogonal
group of the fiber.
\end{lem}

\begin{proof}
\emph{Choice of a pencil.}
We may make \(h\) very ample by scaling. If \(b_{2m}(X)\) is even, blow up
a geometric point, increasing \(b_{2m}\) by one. After a finite
extension use the very ample class \(ah-E\), where \(a\) is
sufficiently large, \(h\) now denotes the pullback of the original class and \(E\) is
the exceptional divisor. Pullback preserves primitivity in
degree \(n\), since every pulled-back class of positive degree
restricts trivially to \(E\). Retain the notation \((X,h)\)
for the resulting polarized variety.

Take a general Lefschetz pencil of quartic sections. Write
\[
      X\xleftarrow{\ \beta\ }\widetilde X
              \xrightarrow{\ f\ }\Pone,\qquad j\colon V\hookrightarrow\Pone
\]
for the blow-up of the base locus, the pencil and the inclusion
of the smooth locus in the base. Work over a finite extension
defining the choices. A smooth fiber \(F\) maps isomorphically
to the corresponding section of \(X\), since the base locus
is Cartier on that section. By adjunction
\[
              \chi(F)=\int_X c(T_X)\frac{4h}{1+4h}\equiv0\pmod2.
\]
Poincaré duality makes \(b_{2m}(F)\) even. The restriction
of \(H^{2m}(X)\) is nondegenerate on \(F\) by hard Lefschetz.
Its orthogonal complement \(\mathcal V\) in
\(R^{2m}f_*\Q_\ell|_V\) has odd rank
\(r=b_{2m}(F)-b_{2m}(X)\).

The vanishing cohomology \(\mathcal V(m)\) is orthogonal.
Katz and Pandharipande \cite[Corollaries~2 and~3]{KP} give
\(r>8\) and Zariski-dense geometric monodromy in the orthogonal
group for the universal family of smooth quartic sections.
The same holds for a general pencil. Its parameter line with
the singular members removed surjects on the fundamental group
of the discriminant complement by \cite[proof of~(5.4)]{Del}
applied to the fourth Veronese embedding, followed by comparison.

\emph{The Leray filtration.}
Local monodromy at each singular value is a reflection. The
Picard--Lefschetz specialization sequence
\cite[(4.1)--(4.4) and (5.8)]{Del} gives
\[
 R^{2m}f_*\Q_\ell=j_*j^*R^{2m}f_*\Q_\ell,\qquad
 R^{2m+1}f_*\Q_\ell\ \text{geometrically constant}.
\]
Indeed, the vanishing cycle has nonzero self-pairing, so the
map from the middle cohomology of a nearby fiber to the
one-dimensional vanishing quotient is onto, with kernel the
invariants. Specialization in degree \(2m+1\) is then an
isomorphism. On \(V\) this higher cohomology is geometrically
constant by weak Lefschetz and duality.

Let \(L^\bullet\) denote the \(G_K\)-stable Leray filtration for
the proper pencil over the geometric line, with \(K\) the field
of definition, and put \(P=\beta^*P^n(X)\). For \(i:F\hookrightarrow X\),
dual weak Lefschetz makes \(i_*:H^n(F)\to H^{n+2}(X)(1)\) an
isomorphism. Since \(i_*i^*=4h\cup-\), primitive classes restrict
trivially to \(F\). Evaluation on \(F\) detects global sections
of the geometrically constant \(R^nf_*\Q_\ell\), so the Leray
edge map kills \(P\). Thus \(P\subset L^1H^n(\widetilde X)\).

Multiplicativity and the cohomological dimension of the base give
\[
 L^2H^n(\widetilde X)\smile L^1H^n(\widetilde X)
                        \subset L^3H^{2n}(\widetilde X)=0 .
\]
Indeed for \(K_f=Rf_*\Q_\ell\), the product on
\(\tau_{\le a}K_f\otimes^{\mathbf L}\tau_{\le b}K_f\) factors
through \(\tau_{\le a+b}K_f\) by the degree bound on the tensor
product. The pairing on \(P\) is nondegenerate by hard Lefschetz
and \(\beta_*\beta^*=1\). Thus \(P\cap L^2=0\) and \(P\) embeds
in \(\operatorname{gr}^1_L\). No differential enters or leaves
column one. The geometrically constant summand in degree \(2m\)
contributes no \(H^1\) on \(\Pone\), giving
\[
              P^n(X)(m)\hookrightarrow
                  H^1(\Pone,j_*(\mathcal V(m))).
\]

\emph{Passage to a compact curve.}
Take the double cover of \(V\) defined by the determinant of the
\emph{arithmetic} system \(\mathcal V(m)\), and complete it to
\(\pi\colon C\to\Pone\). Each reflection has determinant \(-1\),
so \(C\) is geometrically connected and the cover branches at
every missing point. Squaring each reflection kills local
monodromy. The pullback therefore extends to a lisse system
\(\mathcal L\) on \(C\) with arithmetic determinant one. Its
geometric image is the intersection of the original dense
image with the determinant-one component, hence dense in the
special orthogonal group.
On \(\pi^{-1}(V)\) it is the orthogonal summand of the pulled-back
smooth family cut out by the complement to \(H^{2m}(X)(m)\).

Let \(\iota\) be the deck involution. Over \(V\) the invariant
summand of \(\pi_*\mathcal L\) is \(\mathcal V(m)\) by descent.
Since \(\mathcal L\) is lisse on \(C\), it is the direct image of
its restriction under \(\pi^{-1}(V)\hookrightarrow C\). Taking
invariants commutes with \(j_*\), so
\((\pi_*\mathcal L)^\iota=j_*(\mathcal V(m))\). Finiteness of
\(\pi\) and the projector \((1+\iota)/2\) give the claimed
injection, also for \(\ell=2\).
\end{proof}

\subsection{Reduction to first cohomology}

\begin{lem}\label{lem:degrees}
Let \(X\) be smooth projective over a number field. After a
finite extension each \(H^i(X)\) embeds equivariantly into a finite direct sum of tensor
products of groups \(H^1(C,\mathcal L)\). Each \(\mathcal L\)
is the constant sheaf \(\Q_\ell\) or a system as in
Lemma~\ref{lem:pencil}. The empty tensor product is allowed.
\end{lem}

\begin{proof}
The class of representations admitting such an embedding after
finite extension is closed under subrepresentations, finite sums,
tensor products and nonpositive Tate twists. For the last
assertion use
\[
                 \Q_\ell(-1)\simeq\bigwedge\nolimits^2 H^1(E)
                   \ \subset\ H^1(E)^{\otimes2}
\]
for a fixed elliptic curve \(E\). The empty tensor product supplies
the unit.

Separate geometric components after a finite extension and induct on
\(n=\dim X\). Dimension zero is immediate. For \(i<n\) weak
Lefschetz embeds \(H^i(X)\) in the cohomology of a smooth hyperplane
section. For \(i>n\) use \(H^{2n-i}(X)(n-i)\) by hard Lefschetz. In
middle degree the Lefschetz decomposition leaves only \(P^n(X)\),
since the other summand is \(H^{n-2}(X)(-1)\).

For \(n=1\) use the constant system on \(X\). For \(n=2m+1\ge3\) use
Lemma~\ref{lem:pencil} and twist by \(-m\). For \(n=2m\ge2\), the
product polarization gives
\[
        P^{2m}(X)\otimes H^1(E)\ \subset\ P^{2m+1}(X\times E),
\]
since each term of the polarization kills this subspace. Apply
Lemma~\ref{lem:pencil} to \(X\times E\) and tensor the injection by
\(H^1(E)\). The alternating summand in the two elliptic factors
gives
\[
          P^{2m}(X)(m-1)\ \hookrightarrow\
                         H^1(C,\mathcal L)\otimes H^1(E).
\]
Twist by \(1-m\le0\) to conclude.
\end{proof}

\begin{proof}[Proof of \thref{th:ss}]
Assume (ii). For each factor in Lemma~\ref{lem:degrees} choose
the diagram \eqref{eq:transfer} over a sufficiently large common
extension \(L\) containing \(k\) and \(F\). The sheaf
\(\mathcal M=a_*q^*\mathcal L\) is lisse on \(S\), orthogonal
by the sum pairing on the sheets. It satisfies the summand
condition in (ii). Indeed, pull back the smooth projective family and its
projector, then compose with \(a\), removing the images of the
finitely many excluded points. Finite étale direct image is exact
and the resulting family is smooth projective. For the constant
sheaf use the identity family in degree zero.

Over \(\qb\), the components of \(B\) viewed as a \(k\)-scheme
are indexed by the \(k\)-embeddings of \(L\) into \(\qb\). Hence
\[
 H^1(S,\mathcal M)\simeq
       \Ind_{G_L}^{G_k} H^1(B,q^*\mathcal L).
\]
Restriction to \(G_L\) contains \(H^1(B,q^*\mathcal L)\), which
contains \(H^1(C,\mathcal L)\) by pullback. Indeed, duality
pairs two pulled-back classes by \(\deg q\) times their original
pairing. Semisimplicity is preserved under restriction to finite
index and descends from finite index in characteristic zero,
as one sees by passing to the normal core. For restriction,
the translates of a simple submodule for the core inside an
irreducible representation span the whole representation,
which is therefore semisimple over the core. For descent,
average a projection over the finite quotient. For the tensor
product, the Zariski closure of the action on the direct sum of
semisimple factors is reductive, so its tensor representations
are semisimple. Lemma~\ref{lem:degrees} now gives (i).

Conversely assume (i) and let \(j\colon V\hookrightarrow S\)
be as in (ii). Compactify the family and resolve to obtain
\(\bar g\colon Z\to S\) projective with \(Z\) smooth projective,
unchanged over \(V\). The natural map
\[
       R^{2m}\bar g_*\Q_\ell\longrightarrow j_* R^{2m}g_*\Q_\ell
\]
has kernel and cokernel supported at finitely many points.
Factoring through its image shows that it is surjective on
geometric \(H^1\), since \(H^2\) of the kernel and \(H^1\) of
the cokernel vanish. The source in cohomology is the Leray term
\(E_2^{1,2m}=E_\infty^{1,2m}\). Twisting by \(m\), applying the arithmetic projector
on the right and using \(\mathcal M=j_*j^*\mathcal M\) realizes
\(H^1(S,\mathcal M)\) as a subquotient of
\(H^{2m+1}(Z)(m)\). This proves (ii).
\end{proof}

\smallskip
\noindent\textit{The arithmetic summand condition.}
If we impose the summand condition only after base change to
\(\qb\), the conclusion in (ii) fails. Let \(\chi_\ell\) be the
cyclotomic character of \(G_k\). The \(\ell\)-adic logarithm on
\(\Z_\ell^\times\) kills torsion, and \(\log\chi_\ell\ne0\)
since \(\chi_\ell\) has open image. The representation
\[
       V_0\colon \sigma\longmapsto\operatorname{Sym}^2
           \begin{pmatrix}1&\log\chi_\ell(\sigma)\\0&1\end{pmatrix}
\]
is unipotent, nontrivial and preserves the discriminant form of
binary quadratics. Its pullback to \(S\) is geometrically constant
of rank three, thus geometrically the \(R^0\) of three copies
of \(S\) over itself. Yet \(W\otimes V_0\), with \(W=H^1(S)\ne0\),
cannot be semisimple. Otherwise the fixed line in \(V_0\) would
make \(W\) semisimple. Tensoring with \(W^\vee\) and using the
scalar summand of \(W^\vee\otimes W\) would make \(V_0\)
semisimple as well.

\section{Cohomology in class functions}\label{sec:class}

For a profinite group \(\Pi\), let \(R_\ell(\Pi)\) be the
\(\Q_\ell\)-algebra spanned by matrix coefficients of continuous finite-dimensional
\(\Q_\ell\)-representations. Its subalgebra of representative
class functions is \(\mathcal C_\ell(\Pi)=R_\ell(\Pi)^\Pi\) for
the conjugation action. An outer action of \(G_K\) induces a
canonical action on \(\mathcal C_\ell(\Pi)\) by precomposition
with inverse automorphisms.

\begin{thm}\label{th:class}
Let \(K\) be a number field and fix a prime \(\ell\). Take
\(\Pi=\Pi_S\) for any geometrically universal curve \(S/K\),
or \(\Pi=\Delta_N\) for any fixed \(N\ge7\), with the outer
action of \(G_K\) in \eqref{eq:delta}. For every finite family
of smooth projective \(X_i/K\) and integers \(d_i\ge0\) there is
a \(G_K\)-equivariant linear injection
\[
             \bigoplus_i H^{d_i}(X_i)
                    \lhook\joinrel\longrightarrow\mathcal C_\ell(\Pi).
\]
Repetitions are allowed.
\end{thm}

For \(D=\Pone\setminus\B\) with a tangential base point,
Petrov \cite[Theorem~1.2 and \S9.3]{Pet} realizes the
semisimplified cohomology of separated schemes of finite type
as subquotients of the space of representative functions on
\(\Pi_D\) whose Galois translates span a finite-dimensional space.
For smooth projective varieties \thref{th:class} gives an
embedding before semisimplification. Pullback by
\(\Pi_D\twoheadrightarrow\Delta_N\) gives such an embedding
at every rational or tangential base point of \(D\), since
inner automorphisms fix class functions.

We first encode cohomology classes by conjugation-invariant
functions on an affine group. To transfer these functions from a
cover we give their conjugates disjoint supports.

\subsection{An invariant of orthogonal cocycles}

\begin{lem}\label{lem:affine}
Let \(\mathcal L\) on \(C/K\) be as in Lemma~\ref{lem:pencil}
or equal to \(\Q_\ell\). There is a \(G_K\)-equivariant linear
injection \(H^1(C,\mathcal L)\hookrightarrow\mathcal C_\ell(\Pi_C)\)
which remains injective on restricting the functions to any
nonempty open subset of \(\Pi_C\).
\end{lem}

\begin{proof}
Let \(V\) be a geometric fiber of rank \(2a+1\), with arithmetic
monodromy \(\rho:P_C\to\SO(V)\) and invariant volume form
\(\omega\). This includes the constant system of rank one with
\(a=0\). For \(A\in\SO(V)\) let \(B_A\in\bigwedge^2V\) correspond
via the pairing to \(A-A^{-1}\), and put
\[
                        b_A(v)=\omega(v\wedge B_A^{\wedge a}).
\]
Take \(B_A^{\wedge 0}=1\). The regular function
\((v,A)\mapsto b_A(v)\) on \(V\rtimes\SO(V)\) is nonzero.
Over an algebraic closure choose \(A\) with one eigenvalue \(1\)
and \(a\) reciprocal pairs avoiding \(\pm1\). Then \(B_A\) has
rank \(2a\), so \(b_A\ne0\). Equivariance of \(B_A\)
and invariance of \(\omega\) give
\[
              b_{TAT^{-1}}(Tv)=b_A(v),\qquad b_A((A-1)v)=0,
\]
the second identity by taking \(T=A\). These give conjugation
invariance under \(\SO(V)\) and \(V\), respectively.

Identify \(H^1(C,\mathcal L)\) with \(H^1_{\mathrm{cont}}(\Pi_C,V)\)
by classifying torsors for a stable lattice modulo \(\ell^n\),
passing to the inverse limit and inverting \(\ell\). The groups in
degree zero are finite at each finite level, so there is no
derived-limit term. A cocycle \(z\) gives the affine representation
\(g\mapsto(z(g),\rho(g))\). Hence
\begin{equation}\label{eq:cocycle}
                         F_z(g)=b_{\rho(g)}(z(g))
\end{equation}
is a representative class function. It is linear in \(z\). A change
by a coboundary conjugates the affine representation by a
translation, leaving \(F_z\) unchanged. For \(s\in P_C\), the
cocycle \(g\mapsto\rho(s)z(s^{-1}gs)\) gives \(g\mapsto
F_z(s^{-1}gs)\). Thus the construction is \(G_K\)-equivariant and
independent of the lift.

If \([z]\ne0\), let \(D\) be the Zariski closure of the affine
image. Its projection onto \(\SO(V)\) is surjective by geometric
density. The kernel is a vector subgroup stable under \(\SO(V)\),
hence zero or \(V\) by irreducibility. If zero, \(D\simeq\SO(V)\) in
characteristic zero. Complete reducibility applied to the affine
matrices on \(V\oplus\Q_\ell\) gives an invariant lift of \(1\) in
the quotient. This is an affine fixed point, contradicting
\([z]\ne0\). Therefore \(D=V\rtimes\SO(V)\).

The group \(D\) is connected. The image of any open subgroup is
still Zariski dense, since finitely many translates of its closure
cover \(D\). The same holds for every coset. Every nonempty open
subset of \(\Pi_C\) contains such a coset, so the polynomial above
cannot vanish on its entire image. This proves injectivity after
restriction.
\end{proof}

\subsection{Separating conjugates}\label{sub:separation}

In the two cases of \thref{th:class} take
\((P,S_0)=(P_S,S_{\qb})\) or \((P_{N,K},X(N)_{\qb})\), respectively.
Write \(g\mapsto\bar g\) for \(P\twoheadrightarrow G_K\) with
kernel \(\Pi\). In both cases \(S_0\) is universal and
\(\Pi_{S_0}\) is open in \(\Pi\), by \secref{sub:triangle} in
the triangle case.
Characteristic open subgroups are cofinal in \(\Pi\) by finite
generation. Any such \(H\subseteq\Pi_{S_0}\) defines a curve
\(W\) finite étale over \(S_0\), with \(\Pi_W=H\). The group
\(\Pi/H\) acts faithfully by deck transformations over
\(S_{\qb}\) or the line, respectively.

Write \(P_W\) for the arithmetic fundamental group of a model
of the cover over a finite extension \(K_0/K\). It is an open
subgroup of \(P\) with \(P_W\cap\Pi=H\) and
\(P_W/H=G_{K_0}\). In the triangle case take the subgroup above
\(D\) and quotient by \(R_N\) as in \secref{sub:triangle}.
To describe conjugation on \(H\), realize \(P\) as the Galois
group of the extension \(\Omega\) of \(K(S)\) or \(K(z)\) defined
by these covers. In the first case take the maximal extension
unramified on \(S\), in the second the maximal one unramified
off \(\B\) with inertia orders dividing \(3,2,N\). Then
\(\Omega^H=\qb(W)\). Every \(g\in P\) normalizes \(H\) and
restricts to a \(\bar g\)-semilinear automorphism of this field.
It identifies the conjugate cover with \(W\) and induces
conjugation on \(H\) up to inner automorphisms. The identification
extends over the compact curve, and any two lifts of \(\bar g\)
differ on \(W\) by a deck transformation.

\begin{lem}\label{lem:separate}
There is an open subgroup \(P_0\subseteq P_W\) with \(P_0\cap\Pi=H\)
and there are nonempty clopen subsets \(O_b\subset H\) for
\(b=0,1,\ldots\), stable under conjugation by \(P_0\), such that
\[
    gO_b g^{-1}\cap O_c\ne\varnothing
        \quad\Longrightarrow\quad b=c\ \text{and}\ g\in P_0
                  \qquad(g\in P).
\]
\end{lem}

\begin{proof}
\emph{Deck transformations.}
Choose a prime \(p\) and let \(\Lambda=T_p\Jac(W)\), the maximal
abelian pro-\(p\) quotient of \(H\). The group \(\Pi/H\) acts
faithfully on \(\Lambda\). Otherwise the quotient of \(W\) by a
nontrivial cyclic subgroup acting trivially would have genus
\(g(W)\), by taking invariants in rational first cohomology.
This contradicts Riemann--Hurwitz since \(g(W)\ge2\).

In \(\Lambda\otimes\Q_p\) choose a vector outside the fixed
spaces of all nonidentity deck transformations. Clearing denominators
and reducing modulo a sufficiently high power gives \(v\in\Lambda\)
whose class modulo \(p^a\) has trivial stabilizer for some
\(a\ge1\). Take a finite Galois extension
\(L/K\) containing \(K_0\) such that the preimage \(P_0\) of
\(G_L\) in \(P_W\) acts trivially on \(\Lambda/p^a\Lambda\).
This is possible since \(H\) acts trivially on its abelianization.
The full preimage of \(G_L\) in \(P\) is \(\Pi P_0\).

\emph{Field conjugates.}
Apply Lemma~\ref{lem:labels} to \(\Gal(L/K)\) with its left
translation action by \(G_K\), choosing a split place avoiding the
finitely many places of nonintegral \(j\)-invariants of all elliptic
factors of \(\Jac(W)\). This excludes all these isogeny types, since
integrality of \(j\) is invariant under isogeny. Choose a characteristic open subgroup
\(J\subset H\) of \(\Pi\) whose curve \(W'\) dominates all the
resulting elliptic curves. For each elliptic curve, universality
gives a finite étale cover of \(S_0\) dominating it. Take \(J\)
inside the intersection of the corresponding open subgroups
and \(H\), using cofinality. Write
\(A_\tau\) for the full corresponding isotypic quotients of
\(\Jac(W')\), and \(T_\tau=T_pA_\tau\).

Consider the product of the norm and the isotypic quotients
\[
    \Jac(W')\longrightarrow\Jac(W)\times\prod_{\tau\in\Gal(L/K)}A_\tau .
\]
Since each projection is surjective and the factors have disjoint
simple isogeny types, Poincaré reducibility gives surjectivity
onto the product. The induced map on \(p\)-adic Tate modules has
finite cokernel. Thus the image of
\(J\twoheadrightarrow T_p\Jac(W')\to M=\Lambda\oplus\bigoplus_\tau T_\tau\)
contains \(p^uM\) for some \(u\ge0\). The first coordinate is
induced by \(J\subset H\). By functoriality, conjugation by
\(g\in P\) acts on \(\Lambda\) and sends \(T_\tau\) to
\(T_{(\bar g|_L)\tau}\).

For integers \(b\ge0\) let \(O_b\) be the inverse image in \(J\) of
\[
       p^{u+b}\left((v+p^a\Lambda)\times
                   (T_1\setminus pT_1)\times\prod_{\tau\ne1}pT_\tau\right).
\]
These sets are nonempty, clopen and \(P_0\)-stable. The minimum of
the \(p\)-adic valuations of the \(T_\tau\)-coordinates equals
\(u+b\), attained only at \(1\). Here
\(\operatorname{ord}_p(t)=\sup\{n\ge0:t\in p^n T_\tau\}\), with
\(\operatorname{ord}_p(0)=\infty\). Hence \(gO_bg^{-1}\cap
O_c\ne\varnothing\) forces \(b=c\) and \(g\in\Pi P_0\). Write
\(g=\gamma g_0\), \(\gamma\in\Pi,\ g_0\in P_0\). By
\(P_0\)-stability the \(\Lambda\)-coordinate forces the deck class
of \(\gamma\) to fix \(v\bmod p^a\). That class is trivial, so
\(g\in P_0\).
\end{proof}

\subsection{Transfer of class functions}

\begin{proof}[Proof of \thref{th:class}]
After a finite extension, Lemma~\ref{lem:degrees} embeds the
given direct sum \(M\) in a finite sum of tensor products.
Let \(V\) be the product of the curves involved, with a separate
factor for each occurrence. An empty product is a point.

Since \(\Pi_V\) is the product of the geometric curve groups,
Lemma~\ref{lem:affine} embeds each tensor product in
\(\mathcal C_\ell(\Pi_V)\). Restriction to any nonempty open set
remains injective. Such a set contains an open rectangle.
On each factor the evaluations span the dual space, so their
products span the tensor dual.

Over a sufficiently large number field, define \(S_0\), its
modular map in the triangle case and the factors of \(V\).
Proposition~\ref{prop:pi} gives an open subgroup of \(\Pi_{S_0}\)
mapping onto \(\Pi_V\). Choose a characteristic open subgroup
\(H\) of \(\Pi\) inside it. Since surjections of profinite groups
are open, pullback to \(H\) preserves injectivity on every
nonempty open set.

Take a finite extension \(K_0/K\) defining these data and use
\(P_W\) as in \secref{sub:separation}. We obtain a
\(G_{K_0}\)-equivariant injection
\[
 M|_{G_{K_0}}\hookrightarrow\bigoplus_{b=0}^{h-1} V_b,
                 \qquad V_b\subset\mathcal C_\ell(H).
\]
Each tensor product gives a separate summand, even when two
function spaces coincide. Path choices have no effect on class
functions.

Use \(P_0,O_b\) from Lemma~\ref{lem:separate}. For \(m\in M\) set \(f_m\)
equal to its \(b\)-th component on each \(O_b\), \(0\le b<h\),
and zero elsewhere in \(\Pi\). The assignment \(m\mapsto f_m\)
is \(P_0\)-equivariant by stability of the \(O_b\) and injective
because restriction to \(O_b\) detects the entire \(b\)-th
component. It takes values in \(R_\ell(\Pi)\), since extension
by zero from \(H\) preserves representative functions by
finite-index induction, and clopen sets have indicators factoring
through finite quotients.

Finally put
\[
 \Psi(m)(\gamma)=
       \sum_{gP_0\in P/P_0}
                 f_{\bar g^{-1}m}(g^{-1}\gamma g),
                    \qquad \gamma\in\Pi .
\]
Equivariance under \(P_0\) makes each term independent of the
coset representative. Reindexing gives \(P\)-equivariance, hence
\(\Pi\)-invariance since \(\Pi\) acts trivially on \(M\). On
each \(O_b\) only the identity coset contributes, so \(\Psi(m)\)
recovers \(f_m\) and the map is injective.
\end{proof}

\Needspace{16\baselineskip}
\section{Characteristic quotients and the choice of primes}\label{sec:sigma}

Let \(\Sigma\) be any set of primes containing \(2,3\). Write
\(\mathcal D_\Sigma\) for the class of finite groups with
composition factors among \(A_n\) for \(n\ge5\) and \(\Z/p\Z\)
for \(p\in\Sigma\). Thus \(\mathcal D_{\{2,3\}}=\mathcal D\).
For a profinite group \(\Pi\) put
\[
 R_\Sigma=\bigcap_{\substack{J\triangleleft_{\mathrm{open}}\Pi\\
                          \Pi/J\in\mathcal D_\Sigma}}J,\qquad
 Q_\Sigma=\Pi/R_\Sigma .
\]
This is the largest pro-\(\mathcal D_\Sigma\) quotient, by the
subdirect product property of \secref{sub:blocks}. Its kernel
is characteristic, so every outer action on \(\Pi\) induces one
on \(Q_\Sigma\).

\begin{thm}\label{th:sigma}
Let \(K\) be a number field. Take \(\Pi=\Delta_N\) for \(N\ge7\)
or \(\Pi=\Pi_S\) for a curve \(S/K\) such that \(S_{\qb}\)
is isomorphic to \(U\), is hyperelliptic of genus at least two,
or admits a Galois map of signature \((2,3,N)\) for some \(N\ge7\).
Examples include \(C_6\), the principal modular curves \(X(N)\)
for \(N\ge7\), and all Hurwitz curves.
\begin{enumerate}
\item The outer action of \(G_K\) on \(Q_\Sigma\) is faithful.
For each finite continuous \(G_K\)-set \(\Omega\) there is
an index \(d\) such that \(\Omega\) embeds equivariantly in
the set of open normal subgroups of \(Q_\Sigma\) of index \(d\).
\item If \(\ell\in\Sigma\), for every finite family as in
\thref{th:class} there is a \(G_K\)-equivariant linear injection
\[
        \bigoplus_i H^{d_i}(X_i)
              \lhook\joinrel\longrightarrow\mathcal C_\ell(Q_\Sigma).
\]
If \(\ell\notin\Sigma\), every continuous finite-dimensional
\(\Q_\ell\)-representation of \(Q_\Sigma\) has finite image.
\item The maximal pro-\(\ell\) quotient of \(R_\Sigma\) is
trivial for \(\ell\in\Sigma\) and free pro-\(\ell\) of countably
infinite rank for \(\ell\notin\Sigma\).
\end{enumerate}
\end{thm}

Thus \(\ell\in\Sigma\) precisely when some continuous
finite-dimensional \(\Q_\ell\)-representation of \(Q_\Sigma\)
has infinite image. Indeed finite-image coefficients
factor through finite characteristic quotients by finite generation,
so the corresponding class functions have finite Galois orbit.
For \(\ell\in\Sigma\) the line \(H^2(\Pone)=\Q_\ell(-1)\)
in \textup{(ii)} has infinite Galois image.

\subsection{A cover with full indices and restricted monodromy}\label{sub:paths}
In \secref{sub:fixedpoint} we required a marked point but
placed no restriction on the geometric monodromy. We now
modify the initial cover of the line to put the monodromy in
\(\mathcal D\). Using \(X(N)\) directly can introduce other
composition factors, already \(\PSL_2(\F_7)\) for \(N=7\).

\begin{lem}\label{lem:full}
For every \(N\ge7\) there is a Belyi map \(T\to\Pone\) over
\(\qb\) with full indices \(3,2,N\), geometric monodromy in
\(\mathcal D\), and a map \(T\to U\) of degree at most four.
\end{lem}

\begin{proof}
First construct a cover from a line with indices dividing
\(3,2\) over zero and one and exactly \(N\) over infinity.
Let \(u,k\) count the simple points over zero and one,
respectively. The three cases are
\[
     (u=0,\ k\ge5),\qquad (u=1,\ k\ge3),\qquad (u=2,\ k\ge2).
\]
We specify branch permutations, multiplying from right to left.
Existence follows by Riemann existence and the correspondence
with dessins. We check the genus and the group in each case.

\emph{Multiples of three.}
For \(N=3a\), precede the cube map by a polynomial of degree
\(a\) with finite branch values among the cube roots of unity.
For the three permutations color the edges of the path on
\(1,\ldots,a\) alternately with two colors, except for the last
edge, given the third color. Take the product of the disjoint
transpositions of each color. Their product is an \(a\)-cycle
since each new edge joins two cycles of the preceding product.
Riemann--Hurwitz gives genus zero and the full cycle gives a
polynomial. Its composite with the cube map is Belyi, hence
defined over \(\qb\) up to isomorphism. The last transposition
interchanges consecutive
letters of the product cycle, since the first two permutations
fix \(a\). Its translates generate \(S_a\). Composition with
the cube map gives monodromy in \(\mathcal D\), \(u=0\) and
\(k=3a-2(a-1)=a+2\).

\emph{Degrees \(N=3a+u\) with \(u=1,2\) and \(N\ge8\).}
For zero and one take
\[
 \begin{aligned}
 w&=(1,3,2)\prod_{i=2}^{a}(3i-2,3i-1,3i),\\
 b&=(1,3a+1)\prod_{i=1}^{a-1}(3i,3i+1)
     \cdot\begin{cases}1&u=1,\\ (3a,3a+2)&u=2.\end{cases}
 \end{aligned}
\]
The transpositions join the cycles of \(w\), including the
singletons, in a tree. Thus \(x=wb\) is an \(N\)-cycle.
The ramification sum is \(2a+(a-1+u)+N-1=2N-2\), and
\(k=a+2-u\). For \(N=8\) the permutations preserve the
partition into pairs
\(\{1,6\},\{7,8\},\{3,4\},\{5,2\}\), so the group has
\(\{2,3\}\)-order.

For \(a\ge3\), conjugating the transpositions by \(w\) gives
\[
 \begin{aligned}
 wbw^{-1}b&=(1,3,8,4,3a+1)(2,5)
          \prod_{i=2}^{a-2}(3i,3i+5,3i+1)\cdot c,\\
 c&=\begin{cases}
      (3a-3,3a-2)&u=1,\\
      (3a-3,3a+2,3a,3a-2)&u=2 .
    \end{cases}
 \end{aligned}
\]
The twelfth power is a five-cycle whose support contains
\(1,x(1)\). In a nontrivial block system a single prime cycle
must be supported on one block, since permuting that many
blocks would move more letters. A block containing \(1,x(1)\)
is fixed by \(x\) and hence is the whole set. The group is
therefore primitive and contains \(A_N\) by Jordan's theorem
\cite[Theorem~1.1]{Jon}.

\emph{Level seven.}
Use \(28\) sheets, with \(w=\prod_{i=1}^9(3i-2,3i-1,3i)\)
and
\[
 \begin{aligned}
 b={}&(2,4)(3,12)(6,27)(7,28)(8,16)(9,19)\\
     &{}\cdot(10,20)(11,15)(14,25)(17,23)(18,26)(21,22).
 \end{aligned}
\]
The linked cycles of \(w\) give transitivity. With \(x=wb\)
and \(y=w^{-1}b\), the cycle lengths of \(x\) are \(7,7,7,7\)
and those of \(x^2y^2\) are \(1,3,11,13\).
The ramification sum is \(18+12+24=54\), with \(u=1,k=4\).
The power \((x^2y^2)^{33}\) is a thirteen-cycle. The only
possible nontrivial block size is therefore fourteen, but the
odd-order generators \(w,x\) cannot permute two blocks
transitively. Jordan's theorem and parity give \(A_{28}\).

\emph{Completing the indices.}
Apply the completion in \secref{sub:fixedpoint} to the
remaining weights \(3^{[u]},2^{[k]}\). The three bounds on
\(k\) ensure that at least six points of weight two remain
before the parity adjustment.
All steps after the initial cover have monodromy of
\(\{2,3\}\)-order by \secref{sub:seven}. Lemma~\ref{lem:blocks}
therefore gives the required monodromy.
\end{proof}

\subsection{Characteristic covers}\label{sub:charcovers}
Here and below an open subgroup in the triangle case defines
a compact curve \(W\) by filling the punctures as in
\secref{sub:triangle}. For full indices the subgroup is \(\Pi_W\).

\begin{lem}\label{lem:charcovers}
For \(\Pi\) as in \thref{th:sigma} and any curve \(C/\qb\)
there is an open characteristic subgroup \(H\subseteq\Pi\)
with \(\Pi/H\in\mathcal D\) whose curve dominates \(C\).
In the triangle case one can require full indices.
\end{lem}

\begin{proof}
Choose a number field of definition of \(C\) and apply the
first construction of \secref{sub:composita} to \(C\).
Over \(\qb\) this gives \(Y\to U\) with monodromy in
\(\mathcal D\) and a map \(Y\to C\). For \(U\) use this cover
directly. For a hyperelliptic source use \(T\to S\) of Proposition~\ref{prop:hyp},
and for \(\Delta_N\) use Lemma~\ref{lem:full}. In both cases
\(T\to U\) has degree at most four. Each component of
\(T\times_U Y\) dominates \(C\) and is étale over \(T\).
Its composite to \(S\) or to the line has monodromy in
\(\mathcal D\) by \secref{sub:blocks}. For a Galois source \(S\) of
signature \((2,3,N)\), pull the resulting composite to the line
back along \(S\to\Pone\). The restriction of the monodromy action to
\(\Pi_S\triangleleft\Delta_N\) has normal image, so its action
on any orbit still has group in \(\mathcal D\). The resulting
map to \(S\) is étale.

In every case take the normal core of the open subgroup thus
obtained, then intersect all its images under continuous
automorphisms of \(\Pi\). The intersection is open by finite
generation and the quotient belongs to \(\mathcal D\) by
subdirectness. Further covers preserve domination and full indices.
\end{proof}

Any finite collection of such requirements can be imposed by
intersection. We will also use the following consequence of
normality. If \(H\triangleleft\Pi\) is open and \(\Pi/H\)
belongs to \(\mathcal D_\Sigma\), then \(H\) contains \(R_\Sigma\)
and every continuous finite quotient of \(H\) in
\(\mathcal D_\Sigma\) kills \(R_\Sigma\). Indeed,
intersect the kernels of its finitely many conjugates. The
quotient of \(H\) is a subdirect product of those images, so
the quotient of \(\Pi\) is in \(\mathcal D_\Sigma\) by extension.
In particular, maps from \(H\) to pro-\(\ell\) groups kill
\(R_\Sigma\) whenever \(\ell\in\Sigma\).

\begin{proof}[Proof of \thref{th:sigma}\textup{(i)}]
For a nonempty finite continuous \(G_K\)-set \(\Omega\) take
the elliptic curves of Lemma~\ref{lem:labels}. By
Lemma~\ref{lem:charcovers} choose \(H\) so that its curve \(W\)
dominates them all, requiring full indices in the triangle case.
Apply \eqref{eq:types} to \(H=\Pi_W\).
The kernels \(K_\omega\) are distinct of index \(2^b\) in \(H\)
and contain \(R_\Sigma\) since \(2\in\Sigma\). Deck transformations
preserve them, so they are normal in \(\Pi\). The semilinear
action of \secref{sub:separation} permutes them according to
the given \(G_K\)-set, since \(H\) is characteristic. Their images in
\(Q_\Sigma\) give the required injection. Taking the regular
actions of all finite Galois groups over \(K\) proves faithfulness.
\end{proof}

For \(\Pi=\Delta_N\), \(K=\Q\) and \(\Sigma=\{2,3\}\) this
also proves \thref{th:fields} with the full geometric
automorphism groups in \(\mathcal D\). Impose the finite list in
Lemma~\ref{lem:charcovers} and let \(b\) grow. The tangential
section defines \(W\) over \(\Q\) with a rational point above
one as in \secref{sub:triangle}. The descent and the argument
of Lemma~\ref{lem:intrinsic} then apply unchanged.

\subsection{Cohomology and linear representations}
\begin{proof}[Proof of \thref{th:sigma}\textup{(ii)}]
Let \(\ell\in\Sigma\). We explain the choices in the proof
of \thref{th:class} that let all functions descend to
\(Q_\Sigma\). On the product \(V\) of curves in that proof,
choose finitely many representations giving the matrix
coefficients of bases of all the component spaces. Take the
connected finite étale cover \(V'\to V_{\qb}\) defined by
the intersection of the kernels of their reductions modulo
\(\ell\) on stable lattices. The restricted images are
pro-\(\ell\) by the congruence filtration.

Choose a smooth ample complete-intersection curve \(C\) in
\(V'\) surjecting on geometric fundamental groups. If \(V\)
is a point take \(C=\Pone\). Apply Lemma~\ref{lem:charcovers}
to obtain \(H=\Pi_W\) and a map \(W\to C\), again requiring
full indices in the triangle case. Its image on
geometric fundamental groups is open, as one sees by removing
the branch values. Thus the image in \(\Pi_V\) is open, and
the component injections remain injective on every nonempty
open subset of \(H\). The representations on \(H\) kill
\(R_\Sigma\) by \secref{sub:charcovers}. Define the maps and
the cover over a common finite extension of \(K\).

In Lemma~\ref{lem:separate} take \(p=\ell\). For the further
cover intersect \(H\) with a subgroup from
Lemma~\ref{lem:charcovers} realizing the new elliptic isogeny
types required there. Denote the intersection by \(J\). In the
triangle case both covers have full indices. The semilinear
action in \secref{sub:separation} uses only this and stability
under \(P_{N,K}\), so it requires no factorization through
\(X(N)\). Both \(H\) and \(J\) contain \(R_\Sigma\), and
the abelian pro-\(\ell\) coordinates defining all the
\(O_b\) kill \(R_\Sigma\). The sets therefore descend to
clopen sets in \(H/R_\Sigma\), still separating the conjugates.
Extension by zero uses induction from \(H/R_\Sigma\) to
\(Q_\Sigma\). The same sum over \(P/P_0\) recovers the
component functions on the chosen sets. This gives the
injection before semisimplification.

For \(\ell\notin\Sigma\), choose a stable lattice in any
continuous finite-dimensional representation of \(Q_\Sigma\).
The kernel of reduction in its image is a normal pro-\(\ell\)
subgroup of a pro-\(\mathcal D_\Sigma\) group. It is trivial
by closure under normal subgroups. The image is therefore finite.
\end{proof}

\Needspace{9\baselineskip}
\subsection{The pro-\texorpdfstring{\(\ell\)}{ell} quotients of the kernel}
\begin{proof}[Proof of \thref{th:sigma}\textup{(iii)}]
Write \(R=R_\Sigma\). Take decreasing open normal subgroups
\(H_i\) of \(\Pi\) with intersection \(R\) and quotients in
\(\mathcal D_\Sigma\), possible by finite generation. By
Lemma~\ref{lem:charcovers} we may start with a compact surface
group of genus at least two, profinitely completed. A continuous homomorphism from \(R\) to a finite group
factors through the image of \(R\) in some finite quotient
of \(\Pi\). In this quotient the images of the \(H_i\)
eventually coincide with that of \(R\) by compactness.
Hence the homomorphism extends to some \(H_i\). For \(\ell\in\Sigma\)
this proves the assertion by \secref{sub:charcovers}.

Fix \(\ell\notin\Sigma\). For fixed \(i\) we have
\(v_\ell([H_i:H_j])\to\infty\) as \(j\to\infty\). Indeed \(H_i\) surjects onto \(A_t\)
for arbitrarily large odd \(t\). Send two generators of a free
quotient of rank two to a full cycle and a three-cycle on
consecutive letters. The resulting kernel contains \(R\) by
\secref{sub:charcovers}, so contains every sufficiently late
\(H_j\). Thus the genera \(g_i\) tend to infinity. The quotient
of \(H_i^{(\ell)}\) by the image of \(R\) is trivial, since
it is a pro-\(\ell\) quotient of \(H_i/R\triangleleft Q_\Sigma\),
a pro-\(\mathcal D_\Sigma\) group. Hence \(R^{(\ell)}\)
surjects onto the elementary abelian quotients of ranks \(2g_i\)
of the surface groups. Thus \(R^{(\ell)}\) has infinite rank.
It has a countable neighborhood basis at the identity, since
\(\Pi\) is topologically finitely generated.

For a surjection \(B\twoheadrightarrow A\) of finite
\(\ell\)-groups, every map \(R^{(\ell)}\to A\) lifts to \(B\).
It suffices to treat central kernels of order \(\ell\), since
every nontrivial normal subgroup of a finite \(\ell\)-group
meets the center of the ambient group nontrivially. Extend the map on \(R\) to some \(H_i\).
Write \(H_i=\widehat{\Gamma_i}\) for the completion of a
discrete surface group. On \(\Gamma_i\) the obstruction lies in
\(H^2(\Gamma_i,\F_\ell)\), the top cohomology of the surface.
Choose \(j\) with \(\ell\mid[H_i:H_j]\). The subgroup
\(\Gamma_i\cap H_j\) has this index and completion \(H_j\).
Pullback multiplies the top class by the degree, so the lift
exists on this subgroup. It extends to its profinite completion. Restricting back to \(R\) gives the
desired lift through \(R^{(\ell)}\).

Put \(P=R^{(\ell)}\) and \(\Phi(P)=\overline{[P,P]P^\ell}\).
The Frattini quotient \(P/\Phi(P)\) is therefore a countably
infinite product of copies of \(\F_\ell\). Lift its coordinate vectors to a sequence tending
to one in \(P\), using openness of the projection. This gives
a surjection \(f:B\to P\) from the free pro-\(\ell\) group on
a sequence tending to one, inducing an isomorphism on Frattini
quotients. For a decreasing open normal basis \(B_i\) of \(B\),
lift \(P\to P/f(B_i)\) to compatible maps into \(B/B_i\)
using the surjections
\[
 B/B_{i+1}\twoheadrightarrow
          B/B_i\times_{P/f(B_i)}P/f(B_{i+1}) .
\]
Their limit is a section of \(f\). Its image surjects onto
\(B/\Phi(B)\), so it equals \(B\) by the Frattini property.
Hence \(f\) is an isomorphism.
\end{proof}

\clearpage
\part{Open problems}\label{part:problems}

\bookmark[dest=question.1,level=1]{Question 1. The optimal local bound}
\begin{question}[The optimal local bound]\label{q:four}
Does every curve over \(\qb\) admit a Belyi map with all local
indices in \(\{1,2,3,4\}\)?
\end{question}

A bound of four would constrain the degree. For a Belyi map
of degree \(n\) with indices at most four,
\[
     2g(X)-2=n-\#f^{-1}(\B)\ \le\ n-3n/4=n/4 .
\]
Thus \(n\ge8(g(X)-1)\), with equality precisely when every index
over \(\B\) is four. In the equality case \(X\) and the Fermat
quartic \(u^4+v^4=1\) have a common finite étale cover. Indeed
the pencil \(u^4\) on the quartic has the same indices in all
three fibers, so \eqref{eq:local} applies in both directions.

Riemann--Hurwitz excludes a bound of three in genus at least
two. With four branch values allowed, Proposition~\ref{prop:four}
gives the bound four for \(D=\varnothing\). In the passage to
three branch values in \secref{sec:six}, index six can arise
both from the quotient
\(\rho_6\) and from the composition of indices two and three.

\bookmark[dest=question.2,level=1]{Question 2. Universality of every curve of genus at least two}
\begin{question}[Bogomolov--Tschinkel {\cite[Question~1.5]{BT1}}]\label{q:all}
Is every curve \(S/\qb\) of genus at least two universal?
\end{question}

By \thref{th:univ} it suffices to prove \(S\Rightarrow C_6\)
for every such \(S\). Then \(S\Rightarrow T\) and \(T\Rightarrow S\)
for every pair of curves of genus at least two. In particular,
the tests in Theorems~\ref{th:gk} and~\ref{th:ss} could be made
on any one of these curves over any number field of definition.

Equivalently, does some connected finite étale cover of each \(S\)
admit a pencil with \(\kappa>0\)? Sufficiency follows from
\thref{th:weights}. For necessity, compose a map to \(C_6\) with
its hyperelliptic pencil. All six branch fibers then have even
multiplicity.

Postcomposition cannot change a nonpositive \(\kappa\) to a
positive one. For every pencil \(p\) and rational function
\(a\) of degree \(d\ge1\),
\[
                      d\,\kappa(a\circ p)\le\kappa(p).
\]
Indeed the fiber multiplicities \(M_y\) of \(a\circ p\) satisfy
\(M_{a(t)}\mid e_t(a)m_t\). Sum
\(1-1/m_t\ge1-e_t(a)/M_{a(t)}\) over \(t\) and apply
Riemann--Hurwitz to \(a\).

\bookmark[dest=question.3,level=1]{Question 3. A common target}
\begin{question}[A common target]\label{q:target}
Does there exist a curve \(T/\qb\) of genus at least two such that
\(S\Rightarrow T\) for every curve \(S/\qb\) of genus at least two?
\end{question}

Every connected finite étale cover of such a \(T\) would again
be a common target. Already \(\Jac(T)\) would occur up to isogeny
in the Jacobian of some étale cover of each \(S\), by pullback
and norm. A universal common target, in particular one of genus
two, would answer Question~\ref{q:all} affirmatively.

Question~\ref{q:all} also has a positive answer if for each \(S\)
there are pencils
\(p:S\to\Pone\) and \(h:T\to\Pone\) for which the entire normalized
product is étale over \(S\). Indeed every index of \(h\) above
\(t\) then divides \(m_t(p)\), so
\[
  \kappa(p)\ \ge\ -2+\sum_t\left(1-\frac{\#h^{-1}(t)}{\deg h}\right)
       =\frac{2g(T)-2}{\deg h}>0 .
\]
This argument needs the divisibility at every pair over \(t\).
For example, the diagonal component for \(h=p\) is always
étale over the source, even for a simply branched pencil of
degree at least three, for which all \(m_t=1\).

\Needspace{11\baselineskip}
\bookmark[dest=question.4,level=1]{Question 4. Uniformity and effectivity}
\begin{question}[Uniformity and effectivity]\label{q:effective}
For curves \(X/K\) of genus \(g\ge2\) over number fields, can
these constructions bound \(\#X(K)\) in terms of \(g\) and
\([K:\Q]\) alone, or give an algorithm determining \(X(K)\)
from equations for \(X/K\)?
\end{question}

\emph{Uniformity.}
In Proposition~\ref{prop:cyclic}, \(\mu_{12}\) acts on \(Y\)
by deck transformations over \(X\). Uniformity is equivalent to
bounding the number of \(K\)-points above \(u_\infty\) fixed by
all of \(\mu_{12}(\qb)\), in terms of \(g(X)\) and \([K:\Q]\)
alone, for all such diagrams. A fixed point is alone in its
geometric fiber over \(X\) by transitivity of the deck group.
Distinct fixed points therefore have distinct images in \(X(K)\).
Conversely any finite subset of \(X(K)\) can be prescribed,
and its lifts are fixed. The difficulty is to obtain a bound
independent of the degree of \(Y\to U\).

\emph{Effectivity.}
It would suffice to compute the complete list of closed points
of degree at most twelve over a number field \(L\) on any
geometrically connected finite étale cover \(Y\to U_L\) of
geometric gonality greater than \(24\). Here geometric gonality
is the least degree of a pencil over \(\qb\).
These lists are finite by Frey's theorem
\cite[Proposition~2]{Fre}. The following reduction requires
no prior knowledge of \(X(K)\).

Over a finite extension \(L_0/K\) construct a geometrically
connected étale cyclic triple cover \(D\to X_{L_0}\) from a
nonzero class of order three in \(\Jac(X)\). One can find a
degree-zero divisor \(A\) in such a class and a function \(h\)
with \(\divisor h=3A\) by enumeration and Riemann--Roch,
enlarging the field to contain \(\mu_3\). Adjoining a cube
root of the function gives the cover. The curve \(D\) is
nonhyperelliptic. Otherwise the free action of order three
would descend to the hyperelliptic line by uniqueness of the
pencil. A fixed point on the line would have an invariant
fiber of at most two points, which is impossible.

One can compute a finite extension \(L/L_0\) over which every
point of \(X(K)\) lifts to \(D\). Spread out \(X\) and its
\(\mu_3\)-torsor over \(\OO_{L_0,S}\) with \(X\) proper,
enlarging \(S\) to include the places above three and to kill
the ideal class group. By properness every point extends over
this ring. Its pulled-back torsor is given by a unit modulo
cubes by the Kummer sequence. Adjoin cube roots of generators
of the finitely generated group of \(S\)-units.

Apply Proposition~\ref{prop:cyclic} to \(D_L\), marking at
least \(49\) geometric points in a union of closed points.
A generator \(\sigma\) of the geometric deck group of
\(Y\to D_L\) fixes their unique lifts. If \(f\) were a pencil
on \(Y_{\qb}\) of degree \(d\le24\), then \(f\) and
\(f\circ\sigma\) would agree at \(49>2d\) points. They must
coincide, since otherwise the pullback of the diagonal in
\(\Pone\times\Pone\) has degree \(2d\). Thus \(f\) would descend
to a pencil of degree at most two on \(D_{\qb}\), a contradiction.
Every point of \(X(K)\) now lifts to a closed point of degree
at most twelve over \(L\) on \(Y\). Taking the images of the
proposed list and retaining the \(K\)-rational ones recovers
\(X(K)\).

\bookmarksetup{startatroot}
\subsection*{Acknowledgments}
I thank Fedor Bogomolov for many conversations about universal
curves and unramified correspondences.

\Needspace{8\baselineskip}
\bookmarksetup{startatroot}

\end{document}